\documentclass[12pt,a4paper]{article}
\usepackage{latexsym,amssymb,amsfonts,amsmath,amsthm,nccmath,float,enumitem,setspace,bm,authblk,appendix}
\usepackage[dvipsnames]{xcolor}
\usepackage[hidelinks]{hyperref}
\usepackage[margin=1.83cm]{geometry}

\hypersetup{
    colorlinks,
    linkcolor={red!80!black},
    citecolor={blue!80!black},
    urlcolor={blue!80!black}
}

\newtheorem{Theorem}{Theorem}[section]
\newtheorem{Proposition}{Proposition}[section]
\newtheorem{Corollary}{Corollary}[section]

\newtheorem{Lemma}{Lemma}[section]

\newtheorem{Construction}{Construction}[section]

\newcommand{\A}{\mathcal{A}}
\newcommand{\B}{\mathcal{B}}
\newcommand{\E}{\mathcal{E}}
\newcommand{\M}{\mathcal{M}}
\renewcommand{\P}{\mathcal{P}}
\newcommand{\R}{\mathcal{R}}

\numberwithin{equation}{section}

\allowdisplaybreaks

\let\oldproofname=\proofname
\renewcommand{\proofname}{\rm\bf{\oldproofname}}

\newcommand{\gaussm}[3]{\genfrac{[}{]}{0pt}{}{#1}{#2}_{#3}}

\allowdisplaybreaks[4]

\usepackage{mathrsfs,booktabs,needspace}
\newcommand{\GL}{\operatorname{GL}}
\newcommand{\Hom}{\operatorname{Hom}}
\newcommand{\PG}{\operatorname{PG}}
\newcommand{\Tr}{\operatorname{Tr}}
\newcommand{\SSS}{\mathcal{S}}
\newcommand{\bd}{\partial}
\newcommand{\alllines}[1]{\bm{\ell}(#1)}

\newcommand{\qbin}[2]{\gaussm{#1}{#2}{q}}
\newcommand{\tr}{\mathsf{T}}
\newcommand{\st}[1]{S(2,3,#1)_q}
\newcommand{\bt}[1]{S(2,3,#1)_2}

\begin{document}

\title{Existence of $q$-analogs of Steiner triple systems}

\author[a]{Fengzhu Cui}
\author[a,b]{Tao Feng \thanks{Supported by NSFC under Grant 12271023}}
\author[a]{Hengrui Liu}
\author[a]{Lei Xu}
\author[a]{Shikang Yu}
\author[a]{Binwei~Zhao}

\affil[a]{School of Mathematics and Statistics,
Beijing Jiaotong University, Beijing 100044, P. R. China}

\affil[b]{Hebei Provincial Key Laboratory of Mathematical
Theory and Analysis for Network and Data Science,
Beijing Jiaotong University, Beijing 100044, P. R. China}

\affil[ ]
{{fz.cui@bjtu.edu.cn},
{tfeng@bjtu.edu.cn},
{henryleo@bjtu.edu.cn},
{xuxinlei@bjtu.edu.cn},
{healthyu@bjtu.edu.cn},
{binweizhao@qq.com}}

\renewcommand*{\Authfont}{\normalfont\normalsize}
\renewcommand*{\Affilfont}{\small\it}
\date{}
\maketitle

\begin{abstract}
Let $q$ be a prime power. A $q$-Steiner triple system $\st v$ is a collection of $3$-subspaces of a $v$-dimensional vector space over $\mathbb F_q$ such that every $2$-subspace is contained in exactly one member of the collection. Braun, Etzion, \"Osterg{\aa}rd, Vardy and Wassermann [Forum Math. Pi, 4 (2016), e7] constructed such systems for $(q,v)=(2,13)$, the only nontrivial parameter pair for which an explicit construction was previously known. They conjectured that an $\bt v$ exists for every prime $v\ge13$ with $v\equiv1\pmod6$. In this paper, we construct a $q$-Steiner triple system $\st{v}$ for every prime power $q$ and every integer $v\equiv1,3\pmod6$ with $v\ge10(q^2+q+1)$. Moreover, for $q=2$ and $v\equiv1\pmod6$, we improve the bound on $v$ to $43$.
\end{abstract}

\noindent\textit{Keywords.} subspace design; $q$-Steiner triple system; parallelism; trade.

\section{Introduction}\label{intro}

Let $q$ be a prime power and let $V$ be a $v$-dimensional vector space over $\mathbb{F}_q$. For integers $1\le t\le k\le v$, a \emph{$q$-Steiner system}, denoted by $S(t,k,v)_q$, is a pair $(V,\B)$, where $\B$ is a collection of $k$-dimensional subspaces ($k$-subspaces for short) of $V$, called \emph{blocks}, such that every $t$-subspace of $V$ lies in exactly one block. An $\st v$ is called a \emph{$q$-Steiner triple system}. Letting $q\to 1$ formally recovers the classical Steiner triple system of order $v$.

Following~\cite{bkw}, we call the $1$-, $2$- and $3$-subspaces of $V$ \emph{points}, \emph{lines} and \emph{planes}, respectively. In an $\st v$ with block set $\B$, counting the lines through a point and all lines gives $q^2-1\mid q^{v-1}-1$ and $q^3-1\mid(q^v-1)(q^{v-1}-1)$, respectively. These imply that $v$ is odd and $v\not\equiv2\pmod3$. Thus $v\equiv1,3\pmod6$ is necessary, and we call such dimensions \emph{admissible}.

Braun, Etzion, \"Osterg{\aa}rd, Vardy and Wassermann~\cite{braun} constructed an $\bt{13}$ by the Kramer--Mesner method with the normalizer of a Singer subgroup acting on the blocks. This was the first nontrivial $q$-Steiner system with $t\ge2$. More generally, Keevash, Sah and Sawhney~\cite{kss} proved that, for fixed $q,t,k$, the divisibility conditions for $S(t,k,v)_q$ suffice for all sufficiently large $v$. In this paper, we settle the existence problem for $q$-Steiner triple systems in almost all admissible dimensions.

\begin{Theorem}\label{main1}
For every integer $v\equiv1\pmod6$ with $v\ge43$, there exists an $\bt v$.
\end{Theorem}

For general $q$, we prove the following.

\begin{Theorem}\label{main2}\label{main}
Let $q$ be a prime power. For every integer $v\equiv1,3\pmod6$ with $v\ge10(q^2+q+1)$, there exists a $q$-Steiner triple system $\st v$.
\end{Theorem}

\section{Outline of the proof}\label{sec:outline}

We outline the main construction used in the proofs of Theorems~\ref{main1} and~\ref{main2}.

Let $V$ be a $v$-dimensional vector space over $\mathbb{F}_q$ and let $H$ be an $h$-subspace of $V$. An \emph{incomplete $q$-Steiner triple system on $V$ with hole $H$}, denoted by $S(2,3,v;h)_q$, is a set of planes of $V$ covering each line of $V$ not contained in $H$ exactly once and no line of $H$. The following observation allows us to fill the hole.

\begin{Construction}\label{fill}
If an $S(2,3,v;h)_q$ and an $\st{h}$ exist, then an $\st{v}$ exists.
\end{Construction}
\begin{proof}
Let $\B$ be the block set of an incomplete system $S(2,3,v;h)_q$ on $V$ with hole $H$, and let $\B'$ be the block set of an $\st h$ on $H$. Then $(V,\B\cup\B')$ is an $\st v$.
\end{proof}

In view of Construction~\ref{fill}, we focus on constructing incomplete $q$-Steiner triple systems with $h$ odd and $v-h$ a positive multiple of $6$. Write $V=H\oplus Y$ and regard $Y$ as a vector space over $\mathbb{F}_{q^6}$. Let $\pi:V\to Y$ be the projection with kernel $H$. For a line $L=\langle x_1,x_2\rangle_{\mathbb{F}_q}$ of $V$, put
\[
 S(L)=\langle\pi(L)\rangle_{\mathbb{F}_{q^6}}
 =\{a\pi(x_1)+b\pi(x_2):a,b\in\mathbb{F}_{q^6}\}.
\]
To obtain an $S(2,3,v;h)_q$, we seek a set of planes of $V$ covering each line not contained in $H$ exactly once and no line of $H$. For this purpose, we classify the lines $L\nleq H$ into four types. Every line $L\nleq H$ for which $\dim_{\mathbb{F}_{q^2}} \langle\pi(L)\rangle_{\mathbb{F}_{q^2}}=1$ determines a unique $1$-dimensional $\mathbb{F}_{q^2}$-subspace $W=\langle\pi(L)\rangle_{\mathbb{F}_{q^2}}$ of $Y$. For each such subspace $W$, fix a decomposition $H=A\oplus B$, where $A$ is a hyperplane of $H$ and $B$ is a point of $H$. The four types are as follows.

\begin{description}[leftmargin=5.1em,labelwidth=4.6em,style=multiline,font=\normalfont\bfseries]
\item[Type I.] $\dim_{\mathbb{F}_{q^6}}S(L)=2$. Such a line has the form
\[
 L=\langle h_1+x,h_2+y\rangle_{\mathbb{F}_q}, \qquad h_1,h_2\in H,\quad x,y\in Y\text{ independent over }\mathbb{F}_{q^6}.
\]
\item[Type II.] $\dim_{\mathbb{F}_{q^6}}S(L)=1$ and $\dim_{\mathbb{F}_{q^2}}\langle\pi(L)\rangle_{\mathbb{F}_{q^2}}=2$. Such a line has the form
\[
 L=\langle h_1+x,h_2+\alpha x\rangle_{\mathbb{F}_q}, \qquad h_1,h_2\in H,\quad 0\ne x\in Y,\quad \alpha\in\mathbb{F}_{q^6}\setminus\mathbb{F}_{q^2}.
\]
\item[Type III.] $W=\langle\pi(L)\rangle_{\mathbb{F}_{q^2}}$ has dimension $1$ over $\mathbb{F}_{q^2}$ and $L\cap A=\{0\}$. Such a line has the form
\[
 L=\langle a_1+z_1,a_2+z_2\rangle_{\mathbb{F}_q}, \qquad a_1,a_2\in A,\quad z_1,z_2\in B\oplus W\text{ independent over }\mathbb{F}_q.
\]
\item[Type IV.] $W=\langle\pi(L)\rangle_{\mathbb{F}_{q^2}}$ has dimension $1$ over $\mathbb{F}_{q^2}$ and $\dim_{\mathbb{F}_q}(L\cap A)=1$. Such a line has the form
\[
 L=\langle a,h'+x\rangle_{\mathbb{F}_q}, \qquad 0\ne a\in A,\quad h'\in H,\quad 0\ne x\in W.
\]
\end{description}
To verify that every line $L\nleq H$ belongs to exactly one of these four types, observe that
\[
 1\le \dim_{\mathbb{F}_{q^6}}S(L)
 \le \dim_{\mathbb{F}_{q^2}}\langle\pi(L)\rangle_{\mathbb{F}_{q^2}}
 \le \dim_{\mathbb{F}_q}\pi(L)\le 2.
\]
If $\dim_{\mathbb{F}_{q^2}}\langle\pi(L)\rangle_{\mathbb{F}_{q^2}}=2$, then $\dim_{\mathbb{F}_{q^6}}S(L)$ determines whether $L$ is of Type I or II. Otherwise $L$ determines a unique $W=\langle\pi(L)\rangle_{\mathbb{F}_{q^2}}$. Since $A\le H$ and $L\nleq H$, the intersection $L\cap A$ is either zero (Type III) or a point (Type IV). 

We next describe the constructions of sets of planes covering the four types of lines, and explain how these sets are combined to obtain an incomplete $q$-Steiner triple system.

In Section~\ref{sec:direct} we give a direct construction of a set $\B_3$ of planes of $V$ covering each line of $V$ of Type III exactly once and no other line of $V$.

Let $S$ be a $1$- or $2$-dimensional $\mathbb{F}_{q^6}$-subspace of $Y$. We use the same notation $\pi$ for the restriction of $\pi$ to $H\oplus S$, viewed as a projection onto $S$. An \emph{external cover} on $H\oplus S$ is a set $\mathscr C_S$ of planes of $H\oplus S$ covering each line $L$ of $H\oplus S$ satisfying $S(L)=S$ and $\dim_{\mathbb{F}_{q^2}}\langle\pi(L)\rangle_{\mathbb{F}_{q^2}}=2$ exactly once and no other line.

In Section~\ref{sec:local} we construct an external cover on $H\oplus\mathbb{F}_{q^6}$. We first construct in Section~\ref{sec:projected} a multiset of planes of $\mathbb{F}_{q^6}$ covering each line $L$ with $\dim_{\mathbb{F}_{q^2}}\langle L\rangle_{\mathbb{F}_{q^2}}=2$ a prescribed number of times and no other line. In Section~\ref{sec:lineextension} we lift these planes to obtain the required external cover. For each $1$-dimensional $\mathbb{F}_{q^6}$-subspace $S$ of $Y$, identify $S$ with $\mathbb{F}_{q^6}$ and take an external cover $\mathscr C_S$ on $H\oplus S$. Since each line $L$ of Type II determines a unique such subspace $S=S(L)$, the set $\B_2=\bigcup_S\mathscr C_S$ covers each line of Type II exactly once and no other line of $V$.

In Section~\ref{sec:rankone} we construct a set $\B_4$ of planes of $V$ covering each line of $V$ of Type IV exactly once and no line of $V$ of Types I--III. However, each plane in $\B_4$ also covers exactly one line of $H$. In Section~\ref{sec:exchange} we describe how to use trades to remove the planes in $\B_4$ together with certain other planes of $V$ with prescribed properties constructed in Section~\ref{sec:lift}. The new planes of $V$ introduced by these trades cover each line of $V$ of Type IV exactly once and no line of $H$.

In Section~\ref{sec:lift} we construct an external cover on $H\oplus\mathbb{F}_{q^6}^{\,2}$. For each $2$-dimensional $\mathbb{F}_{q^6}$-subspace $S$ of $Y$, take an external cover $\B_S$ on $H\oplus S$. Let $\B_1=\bigcup_S\B_S$. Then $\B_1$ covers each line of $V$ of Type I exactly once and no other line of $V$. Unlike the external covers in Section~\ref{sec:local}, the external covers $\B_S$ here must be chosen so that $\B_1$ contains the planes with prescribed properties mentioned in the preceding paragraph. We denote by $\B_1'$ the set of these planes, which are to be removed together with the planes in $\B_4$ by means of the trades described in Section~\ref{sec:exchange}.

In Section~\ref{sec:single} we perform these trades so that each plane in $\B_1'\cup\B_4$ is used exactly once. Let $\B_{14}$ be the set of all new planes of $V$ introduced by these trades. Then $\B_{14}$ covers exactly once each line of $V$ of Type IV and each line of $V$ of Type I covered by $\B_1'$. It covers no other line of $V$. Consequently, $(\B_1\setminus\B_1')\cup\B_2\cup\B_3\cup\B_{14}$ is an $S(2,3,v;h)_q$.

In Section~\ref{sec:rec} we give a recursive construction. The required input systems are first obtained by filling the holes of the incomplete systems $S(2,3,v;13)_2$ constructed in Section~\ref{sec:single} with copies of the $\bt{13}$ constructed by Braun et al.~\cite{braun}. Repeated application of the recursive construction then yields Theorem~\ref{main1}. Section~\ref{sec:twice} is devoted to the proof of Theorem~\ref{main2}. We first construct the required input systems in Section~\ref{sec:initial}. The proof is completed in Section~\ref{range} by applying the recursive construction of Section~\ref{sec:rec}. We conclude the paper in Section~\ref{sec:con}.

\phantomsection\label{sec:params}It remains to specify the parameters $v$ and $h$ for the incomplete systems $S(2,3,v;h)_q$ constructed in Sections~\ref{sec:direct}--\ref{sec:single}. For each $i\in\{1,3\}$ we consider the dimensions $v\equiv i\pmod6$ and choose the hole dimension $h_i$ as follows. For $q\le5$ take
\begin{equation}\label{table:h}
\begin{array}{c|rrrr}
q&2&3&4&5\\ \midrule
h_1&13&25&49&97\\
h_3&15&27&45&93
\end{array}
\end{equation}
For $q\ge7$ let $h_i$ be the least integer satisfying $h_i\ge3(q^2+q+1)+6$, $h_i\equiv1\pmod4$ and $h_i\equiv i\pmod6$. For all $q$ let $w_i$ be the least integer $v\ge10(q^2+q+1)$ with $v\equiv i\pmod6$ and put
\begin{equation}\label{eq:h}
m_i=\left\lfloor\frac{w_i-h_i}{12}\right\rfloor.
\end{equation}
Fix $i\in\{1,3\}$ and put $(h,m)=(h_i,m_i)$. Take $H=\mathbb{F}_q^h$. For each integer $d$ with $m\le d<2m$ we construct an $S(2,3,h+6d;h)_q$ on $H\oplus\mathbb{F}_{q^{6d}}$ with hole $H$ in Sections~\ref{sec:direct}--\ref{sec:single}.

\section{Covering lines of Type III}\label{sec:direct}

In this section, we construct the set $\B_3$ of planes covering each line of Type III exactly once and no other line. More precisely, for each one-dimensional $\mathbb{F}_{q^2}$-subspace $W$ of $Y$, we construct an explicit family of $q^{2(h-1)}$ planes in $H\oplus W$ that covers exactly those lines $L$ of Type III for which $\langle\pi(L)\rangle_{\mathbb{F}_{q^2}}=W$.

For fixed $W$, let $H=A\oplus B$ be the decomposition chosen in Section~\ref{sec:outline}, and fix $0\ne e\in B$. The lines of Type III associated with $W$ are precisely the lines of $H\oplus W$ disjoint from $A$. Indeed, every line contained in $H$ meets the hyperplane $A$ in at least a point. We write $(u,x)$ for $u+x$ with $u\in H$ and $x\in W$.

The planes in the following lemma form a lifted maximum rank distance (MRD) code. The general covering property of such codes is given in Etzion and Silberstein~\cite[Lemma~4]{es}. We include a direct proof for completeness.

\begin{Lemma}\label{direct}
Let $h\ge5$ and let $p_1,p_2$ be an $\mathbb{F}_q$-basis of $W$. Identify $A$ with $\mathbb{F}_{q^{h-1}}$ as an $\mathbb{F}_q$-space and take $\eta\in\mathbb{F}_{q^{h-1}}$ of degree $h-1$ over $\mathbb{F}_q$. As $u,t$ range independently over $\mathbb{F}_{q^{h-1}}$, the planes

\begin{equation}\label{small}
 \left\langle(e+u,0),\ (t,p_1),
                       (\eta t+\eta^2u,p_2)\right\rangle_{\mathbb{F}_q}
\end{equation}
cover every line of $H\oplus W$ disjoint from $A$ exactly once and no other line.
\end{Lemma}
\begin{proof}
Each plane in~\eqref{small} projects isomorphically onto $B\oplus W$ along $A$. A line disjoint from $A$ either projects onto $W$ under $\pi$ or meets $H$ in a point outside $A$.

For a line projecting onto $W$, write the first coordinates of the lifts of $p_1,p_2$ as $ie+\alpha,je+\beta$ with $i,j\in \mathbb{F}_q$ and $\alpha,\beta\in A$. The equations
\[
 t+iu=\alpha,\qquad \eta t+(\eta^2+j)u=\beta
\]
determine $u,t$ uniquely since $\eta^2-i\eta+j\ne0$. If the line meets $H$ in a point outside $A$, this point has a unique generator of the form $(e+u,0)$. If its other generator is $(ie+\alpha,c_1p_1+c_2p_2)$ with $i,c_1,c_2\in \mathbb{F}_q$ and $\alpha\in A$, then
\[
             (c_1+c_2\eta)t=\alpha-(c_2\eta^2+i)u
\]
determines $t$, since $(c_1,c_2)\ne(0,0)$.
\end{proof}

By Lemma~\ref{direct} the planes in~\eqref{small} taken over all $W$ form $\B_3$, since each line $L$ of Type III determines $W=\langle\pi(L)\rangle_{\mathbb{F}_{q^2}}$ uniquely.

\section{External covers on \texorpdfstring{$H\oplus\mathbb{F}_{q^6}$}{H direct sum F\string_(q\string^6)}}\label{sec:local}

In this section, we construct an external cover on $H\oplus\mathbb{F}_{q^6}$ for the lines of Type II. We first construct a multiset of planes of $\mathbb{F}_{q^6}$ covering each line $L$ with $\dim_{\mathbb{F}_{q^2}}\langle L\rangle_{\mathbb{F}_{q^2}}=2$ a prescribed number of times and no other line. We then lift these planes to $H\oplus\mathbb{F}_{q^6}$ so that each line of Type II is covered exactly once.

\begin{Proposition}\label{typeII}
For $h\in\{h_1,h_3\}$ as in Section~\ref{sec:params} there exists an external cover on $H\oplus \mathbb{F}_{q^6}$.
\end{Proposition}

\subsection{Multisets of planes in \texorpdfstring{$\mathbb{F}_{q^6}$}{F\string_(q\string^6)}}\label{sec:projected}

We specify the projected lines for both types since the lifting criterion applies to both spaces. Put
\begin{equation}\label{eligible}
\begin{aligned}
\E(\mathbb{F}_{q^6})&=\{L\in\qbin{\mathbb{F}_{q^6}}{2}:\dim_{\mathbb{F}_{q^2}}\langle L\rangle_{\mathbb{F}_{q^2}}=2\},\\
\E(\mathbb{F}_{q^6}^{\,2})&=\{L\in\qbin{\mathbb{F}_{q^6}^{\,2}}2:\dim_{\mathbb{F}_{q^6}}\langle L\rangle_{\mathbb{F}_{q^6}}=2\}.
\end{aligned}
\end{equation}
For either space $X$ in~\eqref{eligible} a multiset of planes of $X$ has \emph{index} $\lambda$ if it covers each line of $\E(X)$ exactly $\lambda$ times and no other line. Such multisets are $q$-analogs of group-divisible designs~\cite{gdd}. For Proposition~\ref{typeII} we need index $2$ when $q=2$, $q^2$ when $q=3,4$ and $q^3$ when $q\ge5$.

A \emph{spread} of $k$-subspaces of a vector space is a set of $k$-subspaces that partitions its points. In the six-dimensional $\mathbb{F}_q$-space $\mathbb{F}_{q^6}$ we use the Desarguesian line spread $\mathscr S_2$ and plane spread $\mathscr S_3$ given by
\[
\mathscr S_2=\{x\mathbb{F}_{q^2}:x\in \mathbb{F}_{q^6}^*\},\qquad
\mathscr S_3=\{x\mathbb{F}_{q^3}:x\in \mathbb{F}_{q^6}^*\}.
\]

We call a subspace $X\le \mathbb{F}_{q^6}$ \emph{independent over $\mathbb{F}_{q^2}$} if $\dim_{\mathbb{F}_{q^2}}\langle X\rangle_{\mathbb{F}_{q^2}}=\dim_{\mathbb{F}_q} X$. Such subspaces are called \emph{fat subspaces} by Buratti et al.~\cite{gdd}. In particular, the lines independent over $\mathbb{F}_{q^2}$ are the members of $\E(\mathbb{F}_{q^6})$. Every plane in $\mathscr S_3$ is independent over $\mathbb{F}_{q^2}$ since $\mathbb{F}_{q^2}\cap \mathbb{F}_{q^3}=\mathbb{F}_q$ and the two extension degrees are coprime. Fix an $\mathbb{F}_{q^2}$-basis of $\mathbb{F}_{q^6}$. For a plane $P$ independent over $\mathbb{F}_{q^2}$ let $\delta(P)\in \mathbb{F}_{q^2}^*/\mathbb{F}_q^*$ be the determinant of the coordinate matrix of an ordered $\mathbb{F}_q$-basis of $P$, taken modulo $\mathbb{F}_q^*$. This determinant class is independent of the ordered $\mathbb{F}_q$-basis of $P$.

Taking $g=2$, $k=s=3$ and $\alpha=1$ in~\cite[Theorem~4]{gdd} gives the following lemma. We include a short proof for completeness.

\begin{Lemma}\label{weight}
For every $\delta\in \mathbb{F}_{q^2}^*/\mathbb{F}_q^*$ the planes independent over $\mathbb{F}_{q^2}$ with determinant class $\delta$ cover each line of $\E(\mathbb{F}_{q^6})$ exactly $q^2$ times and no other line.
\end{Lemma}
\begin{proof}
Extend an ordered basis of a line independent over $\mathbb{F}_{q^2}$ by a vector $z$. The determinant is a nonzero $\mathbb{F}_{q^2}$-linear form in $z$ on a space of dimension three over $\mathbb{F}_{q^2}$. Hence for each nonzero determinant there are $q^4$ choices of $z$. A determinant class contains $q-1$ values and each plane is counted $q^3-q^2$ times. The assertion follows.
\end{proof}

We shall also use determinants to choose rows in the ternary case and to construct covers for Type I. For related determinant maps over $\mathbb{F}_{q^4}$ and $\mathbb{F}_{2^n}$, see Honold and Kiermaier~\cite[Lemma~5]{hk} and Ai, Honold and Liu~\cite[Lemma~3.3]{ahl}. For a line $L=\langle x,y\rangle_{\mathbb{F}_q}$ in $\mathbb{F}_{q^6}$, put $\Delta(L)=\langle xy^q-x^qy\rangle_{\mathbb{F}_q}$. This is a nonzero $1$-subspace of $\mathbb{F}_{q^6}$ and does not depend on the choice of the basis $x,y$ of $L$. For a plane $P=\langle x,y,z\rangle_{\mathbb{F}_q}$, put
\[
\Delta(P)=\langle\Delta(L):L\le P,\ \dim_{\mathbb{F}_q} L=2\rangle_{\mathbb{F}_q}.
\]
Distinct lines in $P$ have distinct images. Indeed, write the two lines as $\langle x,y\rangle_{\mathbb{F}_q}$ and $\langle x,z\rangle_{\mathbb{F}_q}$. Equality of their images would give $xy^q-x^qy=c(xz^q-x^qz)$ for some $c\in \mathbb{F}_q^*$, forcing $(y-cz)/x\in \mathbb{F}_q$. On the other hand every image is contained in the span of $xy^q-x^qy$, $xz^q-x^qz$ and $yz^q-y^qz$ by bilinearity. Since $P$ has $q^2+q+1$ lines, these three elements are independent over $\mathbb{F}_q$ and $L\mapsto\Delta(L)$ is a bijection onto the points of the plane $\Delta(P)$.

For $q\ge5$ we obtain index $q^3$ by taking $q$ copies of any one determinant class in Lemma~\ref{weight}. For $q=3,4$ this does not give the required index, so we use the next lemma. We also include $q=5$, since the construction for Type I in Section~\ref{shear} requires additional multiplicity conditions on $\mathscr S_3$.

\begin{Lemma}\label{lowindex}
Let $q\in\{3,4,5\}$. Put $\mu=1$ for $q=3,4$ and $\mu=5$ for $q=5$. There is a multiset of planes of $\mathbb{F}_{q^6}$ covering each line of $\E(\mathbb{F}_{q^6})$ exactly $\mu q^2$ times and no other line. Each plane in $\mathscr S_3$ occurs at least $3\mu$ times. In each coset of $\mathbb{F}_{q^2}^*\mathbb{F}_{q^3}^*$ in $\mathbb{F}_{q^6}^*$ at least one of the $q+1$ planes of $\mathscr S_3$ with nonzero vectors in that coset occurs more than $3\mu$ times.
\end{Lemma}
\begin{proof}
Choose a primitive element $\xi$ of $\mathbb{F}_{q^6}$ and integers $a_0,\sigma$ as follows.

\[
\begin{array}{c|c|cc}
q&\text{defining relation}&a_0&\sigma\\\hline
3&\xi^6=\xi+1&2&9\\
4&\xi^{12}=\xi^6+\xi^4+\xi+1&5&2\\
5&\xi^6=\xi+3&1&5
\end{array}
\]
The defining relations are over the prime field. An entry $(a,b,c,w)$ specifies $w$ copies of the orbit of $\langle\xi^a,\xi^b,\xi^c\rangle_{\mathbb{F}_q}$ under the group generated by $x\mapsto\xi^{a_0} x$ and $x\mapsto x^\sigma$. For $q=3$, use the following list.
\[
\begin{array}{cccc}
(0,1,2,1) & (0,1,27,1) & (0,1,30,1) & (0,1,37,1)\\
(0,1,38,1) & (0,1,40,2) & (0,1,88,1) & (0,2,5,1)\\
(0,2,31,1) & (0,2,32,1) & (0,4,26,1) & (0,4,38,1)\\
(0,4,48,1) & (0,5,24,1) & (0,13,23,1) & (0,15,19,2)\\
(0,16,39,1) & (0,28,56,3) & (1,29,57,4)
\end{array}
\]
For $q=4$, use the following list.
\[
\begin{array}{cccc}
(0,1,13,1) & (0,1,15,1) & (0,1,17,1) & (0,1,22,1)\\
(0,1,54,3) & (0,1,92,1) & (0,1,102,1) & (0,1,104,1)\\
(0,1,164,1) & (0,1,200,1) & (0,3,6,2) & (0,3,18,1)\\
(0,3,60,1) & (0,3,138,1) & (0,3,242,3) & (0,5,34,1)\\
(0,5,57,1) & (0,5,148,1) & (0,11,31,1) & (0,11,38,1)\\
(0,19,25,1) & (0,21,41,2) & (0,27,174,4) & (0,65,130,4)\\
(1,3,36,1) & (1,66,131,15)
\end{array}
\]

For $q=5$ we need index $125$ and at least $15$ copies of every plane $s\mathbb{F}_{q^3}$. We reserve $25$ units of the index for a determinant class. This leaves the problem of finding a multiset of index $100$ with the required multiplicities. Since both the lines of $\E(\mathbb{F}_{q^6})$ and the set $\mathscr S_3$ are invariant under scalars and the Frobenius map, we can search for this multiset by assigning integer weights to orbits of planes. The following table gives the $49$ entries for the multiset of index $100$. The row indexed by $b,w$ gives all $c$ for which $(0,b,c,w)$ is used.
\[
\begin{array}{ccl}
b&w&c\\\midrule
1&1&3,4,9,10,14,34,57,72,97,105\\
1&2&15,17,23,27\\
2&1&4,16,19,20,22,24,41,45,52,91,115,134,165\\
2&2&9,15,51,69,71,76,78,79,96,108,113,141\\
2&3&82,104\\
3&1&22,461\\
3&2&16\\
3&3&136\\
8&1&106\\
8&2&95\\
9&2&183\\
126&42&252\\
\end{array}
\]

We give the details of the verification. Represent each point $\langle\xi^a\rangle_{\mathbb{F}_q}$ by $a$ modulo $(q^6-1)/(q-1)$. For each entry, form the $q^2+q+1$ points of its plane by taking linear combinations of the three vectors with first nonzero coefficient one. Apply the permutations $a\mapsto\sigma^i a+a_0j$ modulo $(q^6-1)/(q-1)$, where $0\le j<(q^6-1)/(a_0(q-1))$ and $0\le i<o$ with $(q,o)\in\{(3,3),(4,12),(5,6)\}$. Discard repeated images of the same plane. For each remaining plane, form all distinct lines determined by pairs of its points and add the prescribed multiplicity to the counter of each line. A line belongs to $\mathscr S_2$ precisely when its points have exponents congruent modulo $(q^6-1)/(q^2-1)$. The counters for the lines of $\mathscr S_2$ are all zero. The table gives the counts before the addition of the determinant class for $q=5$.
\[
\begin{array}{c|r|r|r|r}
q&\text{distinct planes}&\text{total weight}&|\E(\mathbb{F}_{q^6})|&\text{index}\\ \midrule
3&7\,126&7\,560&10\,920&9\\
4&58\,760&70\,720&92\,820&16\\
5&1\,062\,558&1\,638\,000&507\,780&100
\end{array}
\]

For $q=5$ the computation can be carried out modulo scalar multiplication since $a_0=1$. Each line of $\E(\mathbb{F}_{q^6})$ has a scalar orbit of length $(5^6-1)/(5-1)=3\,906$ since a larger stabilizer than $\mathbb{F}_q^*$ would make it a member of $\mathscr S_2$. There are $507\,780/3\,906=130$ such orbits. For a full scalar orbit of planes choose one representative and count its lines in each of these $130$ orbits. If $j$ lines belong to a given orbit, each line in that orbit belongs to exactly $j$ of the translated planes, by double counting incidences. The scalar orbit $\mathscr S_3$ contributes its multiplicity once to the orbit of lines lying in its planes. All other plane orbits have length $3\,906$ since the scalar stabilizer of a plane together with zero is a field of degree dividing three over $\mathbb{F}_q$. For the data and programs used in the finite verifications, see~\cite{zenodo}.

The multiplicity of $\xi^a \mathbb{F}_{q^3}$ is $3$ for even $a$ and $4$ for odd $a$ when $q=3$. Multiplication by $\xi^{91}\in \mathbb{F}_{q^2}^*$ interchanges the two types. For $q=4$ the multiplicity is $4$ if $5\mid a$ and $15$ otherwise. For $q=5$ each such plane has multiplicity $42$. In this last case add all planes in one determinant class of Lemma~\ref{weight}. This increases the index from $100$ to $100+25=125$ without decreasing any multiplicity. Thus the six-dimensional multisets have all the required properties.
\end{proof}

Buratti et al.~\cite[Example~2]{gdd} constructed a $(6,2,3,2)_2$-GDD with $180$ blocks. For the lifting construction in Section~\ref{sec:lineextension}, we give another such design. Write $\mathbb{F}_{2^6}=\mathbb{F}_2[\xi]$ with $\xi^6=\xi+1$ and represent $\sum_{i=0}^5 a_i\xi^i$ by the integer $\sum_{i=0}^5 a_i2^i$ with $a_i\in\{0,1\}$. Take the eight planes spanned over $\mathbb{F}_2$ by the following triples.
\[
\begin{array}{cccc}
(1,2,8)&(1,2,36)&(1,4,8)&(1,6,42)\\
(1,14,22)&(1,14,50)&(2,8,33)&(2,13,32)
\end{array}
\]
Apply the maps $x\mapsto\xi^{7i}x^{4^j}$ with $0\le i<9$ and $0\le j<3$ to these planes and retain each distinct image once. The resulting $180$ planes cover each of the $630$ lines of $\E(\mathbb{F}_{2^6})$ twice and no other line (see~\cite{zenodo}).

\subsection{Lifting the planes and proof of Proposition~\ref{typeII}}\label{sec:lineextension}\label{sec:base25}\label{sec:binarybase}

Let $X$ be either space in~\eqref{eligible}. In a multiset of planes of index $\lambda$ in $X$ we distinguish the occurrences of each plane. For each occurrence $T$ choose a set $\A_T$ of linear maps $T\to H$ and lift $T$ to the planes $\{(g(x),x):x\in T\}$ with $g\in\A_T$.

Each line of $H\oplus X$ projecting onto $L\in\E(X)$ is the graph of a unique linear map $\psi:L\to H$. The graph of $g$ contains this line if and only if $L\le T$ and $g|_L=\psi$. Since every line of $T$ belongs to $\E(X)$, the lifted planes form an external cover without repetitions if and only if the map
\begin{equation}\label{eq:restriction}
 \{(T,g):L\le T,\ g\in\A_T\}\longrightarrow\Hom_{\mathbb{F}_q}(L,H),\qquad (T,g)\longmapsto g|_L
\end{equation}
is bijective for every $L\in\E(X)$.

Assume first that $q\ge3$. Put $\nu=2$ for $q=3,4$ and $\nu=3$ for $q\ge5$. The multiset in $\mathbb{F}_{q^6}$ has index $q^\nu$.

Given $\psi:L\to H$, we must select one occurrence $T$ containing $L$ and extend $\psi$ uniquely to a map in $\A_T$. To treat both spaces in~\eqref{eligible}, allow a label on each incidence $(L,T)$ and suppose that each $L$ occurs $q^\nu$ times with each allowed label. For $X=\mathbb{F}_{q^6}$ the only label is zero. When there is more than one label, we require a separate component of $\psi$ to select the label and to extend uniquely on each occurrence with that label.

For $q\ge4$ take $H_1=\mathbb{F}_{q^\nu}^{q^2+q+1}$. For $q=3$ identify $H_1=H$ with $\mathbb{F}_{3^2}^{(h-1)/2}\oplus \mathbb{F}_3$, where $h=25$ or $27$. For the cover on $H\oplus \mathbb{F}_{q^6}$ write $H=H_1\oplus \mathbb{F}_q^s$. By~\eqref{table:h} and the choice of $h$ for $q\ge7$, we have $s=0$ for $q=3$, $s\in\{3,7\}$ for $q=4$, $s\in\{0,4\}$ for $q=5$ and $s\ge6$ for $q\ge7$.

For a map $\rho$ with values in an extension of $\mathbb{F}_q$ write $\rho^q(x)=\rho(x)^q$. When $s>0$ identify $\mathbb{F}_q^s$ with $\mathbb{F}_{q^s}$. We use the standard construction of Gabidulin codes~\cite{gab}. For this summand choose on each occurrence $T$ a linear injection $\rho:T\to\mathbb{F}_{q^s}$ and take all maps $u\rho+w\rho^q$ with $u,w\in\mathbb{F}_{q^s}$. For a basis $x,y$ of a line in $T$ the determinant $\rho(x)\rho(y)^q-\rho(y)\rho(x)^q$ is nonzero. Hence any given map on that line determines $u,w$ uniquely.

For each line $L\in\E(X)$ and each allowed label $c$ at $L$, index the $q^\nu$ occurrences with this label bijectively by $i_{L,c}(T)\in\mathbb{F}_{q^\nu}$. Fix an ordered basis $x_L,y_L$ of $L$ and a linear injection $p_L:L\to\mathbb{F}_{q^\nu}$. Assign to $(L,c)$ a row $v_{L,c}\in\Hom_{\mathbb{F}_q}(H_1,\mathbb{F}_{q^\nu})$ common to these occurrences. In the row equations $g:T\to H_1$ denotes the $H_1$-component of a lift. If $(L,T)$ has label $c$, put $g_L=v_{L,c}\circ g$. For each line $L$ of $T$ impose the equation
\begin{equation}\label{rselect}
 p_L(x_L)g_L(y_L)-p_L(y_L)g_L(x_L)=i_{L,c}(T).
\end{equation}

Once the label at $L$ is known, the restriction to $L$ determines the left hand side of~\eqref{rselect} and hence the occurrence $T$. We choose the rows so that the remaining equations on $T$ can be solved simultaneously.

For $h\ne25$ let $v_{L,c}$ act by a row over $\mathbb{F}_{q^\nu}$ on $\mathbb{F}_{q^\nu}^{q^2+q+1}$, ignoring the final $\mathbb{F}_q$-coordinate when $h=27$. We choose the rows so that the $q^2+q+1$ rows on each occurrence form a basis over $\mathbb{F}_{q^\nu}$. Some rows may be prescribed provided that the prescribed rows on each occurrence are independent. Choose the remaining rows successively. For a pair $(L,c)$ avoid the span of the earlier rows on each of its $q^\nu$ occurrences. Since all these spans contain zero, their union has size at most $1+q^\nu(q^{\nu(q^2+q)}-1)<q^{\nu(q^2+q+1)}$.

When $h=25$ the restrictions of the thirteen rows to $\mathbb{F}_{q^2}^{12}$ cannot be independent over $\mathbb{F}_{q^2}$. In this case we require that the rows on each occurrence can be scaled by nonzero elements of $\mathbb{F}_{q^2}$ to give a linear isomorphism from $H_1$ onto
\[
 \{(y_1,\ldots,y_{13})\in \mathbb{F}_{q^2}^{13}:\textstyle\sum_i y_i\in \mathbb{F}_q\}.
\]
The unscaled row selects $T$. Once $T$ is fixed, multiply both sides of~\eqref{rselect} by the corresponding scalar. For $h=25$ we then use $g_L$ for the scaled coordinate on $T$.

\begin{Lemma}\label{lem:rowlift}
Let $q\ge3$ and let $T$ be a plane occurrence with the row coordinates specified above. There is a supplementary linear equation on $g:T\to H_1$ such that for every line $L_0$ of $T$, each linear map $L_0\to H_1$ satisfying~\eqref{rselect} at $L_0$ extends uniquely to a solution of all the row equations and the supplementary equation.
\end{Lemma}
\begin{proof}
For each line $L$ of $T$ choose a linear form $\ell_L:T\to\mathbb{F}_q$ with kernel $L$. Let $L_0$ be the line on which the restriction is given and put $\ell_0=\ell_{L_0}$. Fix any linear extension $g_0:T\to H_1$ of the given map. Every extension is of the form $g_0+\ell_0 u$ with $u\in H_1$, where $(\ell_0 u)(x)=\ell_0(x)u$. In the equation at $L\ne L_0$ the coefficient of the row coordinate of $u$ at $L$ is
\[
 p_L(x_L)\ell_0(y_L)-p_L(y_L)\ell_0(x_L).
\]
Since $\ell_0|_L$ has kernel $L\cap L_0$ and $p_L$ is injective, the two maps are independent over $\mathbb{F}_{q^\nu}$ and the coefficient is nonzero. The equations therefore determine all row coordinates of $u$ except the one at $L_0$.

For $q\ge4$ the remaining changes in $g$ consist of adding $a\ell_0$ to $g_{L_0}$ with $a\in\mathbb{F}_{q^\nu}$. For $h=25$ the last undetermined row coordinate of $u$ must make the sum of the thirteen coordinates lie in $\mathbb{F}_3$. Its possible values form a coset of $\mathbb{F}_3$ in $\mathbb{F}_{3^2}$, so the changes in $g_{L_0}$ are $a\ell_0$ with $a\in\mathbb{F}_3$. For $h=27$ we may add $a\ell_0$ to $g_{L_0}$ and $b\ell_0$ to the last coordinate $g_*:T\to\mathbb{F}_3$ independently, where $a\in\mathbb{F}_{3^2}$ and $b\in\mathbb{F}_3$.

Choose $u_L\in T$ with $\ell_L(u_L)=1$ for each line $L$ of $T$. For $q\ge4$ impose $\sum_{L\le T}g_L(u_L)=0$. For $h=25$ choose an $\mathbb{F}_3$-linear functional $\varphi:\mathbb{F}_{3^2}\to\mathbb{F}_3$ with $\varphi(1)=1$ and impose $\varphi(\sum_{L\le T}g_L(u_L))=0$. In both cases the left hand side changes by $a$, so the equation determines $a$ uniquely.

For $h=27$ fix an $\mathbb{F}_3$-linear isomorphism $\iota:\mathbb{F}_{3^2}\oplus\mathbb{F}_3\to\mathbb{F}_{3^3}$. Choose bases $w_1,w_2,w_3$ of $T$ and $\tau_1,\tau_2,\tau_3$ of $\mathbb{F}_{3^3}$ over $\mathbb{F}_3$. Impose
\[
 \sum_{i=1}^3\tau_i\iota\Big(\sum_{L\le T}g_L(w_i),g_*(w_i)\Big)=0,
\]
where the inner sum runs over the lines of $T$. The left hand side changes by $\iota(a,b)\sum_i\tau_i\ell_0(w_i)$. Since $\ell_0$ is nonzero and the $\tau_i$ are independent over $\mathbb{F}_3$, the second factor is nonzero. The equation determines $(a,b)$ uniquely.
\end{proof}

In the construction for Type I we will prescribe some of the lifts. For this purpose any supplementary equation that determines $a$ uniquely, or $(a,b)$ when $h=27$, for each prescribed restriction satisfying~\eqref{rselect} also suffices.

It remains to choose the rows for $(q,h)=(3,25)$. Each line must have the same row on every occurrence containing it before the rows are scaled. Write $(y,a)\in H$ with $y\in \mathbb{F}_{3^2}^{12}$ a column and $a\in\mathbb{F}_3$. Let $\xi$ be as in the proof of Lemma~\ref{lowindex}. For $L\in\E(\mathbb{F}_{3^6})$ choose $0\ne\zeta_L\in\Delta(L)$ and take the row
\[
 (y,a)\longmapsto \mathbf v(\zeta_L)y+a,
\]
where for $\zeta\in\mathbb{F}_{3^6}$ the row $\mathbf v(\zeta)\in\mathbb{F}_{3^2}^{1\times12}$ is obtained by expanding each entry of $(\zeta^{20},\zeta^{22},\zeta^{56},\zeta^{58})$ in the $\mathbb{F}_{3^2}$-basis $1,\xi,\xi^2$ of $\mathbb{F}_{3^6}$ and concatenating the four coordinate rows. The even exponents make $\mathbf v(\zeta_L)$ independent of the choice of $\zeta_L$.

\begin{Lemma}\label{lem:ternaryrows}
Let $\mathbf v_i\in\mathbb{F}_{3^2}^{1\times12}$ and $\kappa_i\in\mathbb{F}_{3^2}$ for $1\le i\le13$. Suppose the $\mathbf v_i$ have rank twelve and admit a relation $\sum_i c_i \mathbf v_i=0$ over $\mathbb{F}_{3^2}$ with all $c_i\ne0$ and $\sum_i c_i\kappa_i\ne0$. Normalize the relation by $\sum_i c_i\kappa_i=1$. Then the map $(y,a)\mapsto(c_i(\mathbf v_i y+\kappa_i a))_{i=1}^{13}$ is an $\mathbb{F}_3$-linear isomorphism from $H$ onto

\[
 \{(y_1,\ldots,y_{13})\in\mathbb{F}_{3^2}^{13}:\textstyle\sum_i y_i\in\mathbb{F}_3\}.
\]

For every plane occurrence $T$ in the ternary multiset of Lemma~\ref{lowindex}, the thirteen rows $\mathbf v(\zeta_L)$ on its lines have rank twelve and sum to zero. In this case we may take $\kappa_i=c_i=1$ for all $i$.
\end{Lemma}
\begin{proof}
With the indicated normalization the sum of the thirteen coordinates is $a$. If every coordinate is zero, then $a=0$. As each $c_i$ is nonzero and the rows $\mathbf v_i$ have rank twelve, we also have $y=0$. Both spaces have dimension $25$ over $\mathbb{F}_3$, which proves the first assertion.

For the second assertion it suffices to check the nineteen ternary entries $(a,b,c,w)$ in the proof of Lemma~\ref{lowindex}. Indeed $\Delta(tL)=t^4\Delta(L)$ and $\Delta(\{x^9:x\in L\})=\{x^9:x\in\Delta(L)\}$. Before expansion in the basis $1,\xi,\xi^2$, replacing $\zeta_L$ by $c\zeta_L$ for a fixed $c\in\mathbb{F}_{3^6}^*$ multiplies each component $\zeta_L^e$ by $c^e$ for $e\in\{20,22,56,58\}$. Replacing $\zeta_L$ by $\zeta_L^9$ raises each of these four components to the ninth power. Both operations induce invertible $\mathbb{F}_{3^2}$-linear transformations on the twelve coordinates of the expanded rows and hence preserve rank and all linear relations.

For each of the nineteen planes we form the thirteen points $\Delta(L)$ and expand the corresponding rows $\mathbf v(\zeta_L)$ in the basis $1,\xi,\xi^2$. In each case the rows sum to zero and have rank twelve (see~\cite{zenodo}). Since $13=1$ in $\mathbb{F}_3$, the relation with all $c_i=1$ is already normalized when all $\kappa_i=1$.
\end{proof}

We now consider $q=2$. For a multiset of index two in either space $X$ of~\eqref{eligible}, a single binary equation at a line selects one of the two plane occurrences containing it. We first construct the component of the lift in $H_1=\mathbb{F}_2^7$.

Write $H_1^\vee=\Hom_{\mathbb{F}_2}(H_1,\mathbb{F}_2)$. For each $L\in\E(X)$ index the two occurrences $B$ containing $L$ by $i_L(B)=0,1$ and fix a linear map $\phi_L:L\to H_1^\vee$ common to both. For a line $R$ of $B$ let $\ell_R$ be the nonzero linear form on $B$ with kernel $R$. For each other line $L$ of $B$ let $u_{L,R}$ be the nonzero vector of $L\cap R$.

\begin{Lemma}\label{lem:binarylift}
Suppose that for every plane occurrence $B$ and every line $R\le B$ the six covectors $\phi_L(u_{L,R})$ with $L\le B$ and $L\ne R$ are independent. Let $d_{B,R}$ be the unique nonzero vector in their common kernel. For each $B$ suppose that a linear form $T_B$ on $\Hom_{\mathbb{F}_2}(B,H_1)$ satisfies $T_B(\ell_R d_{B,R})=1$ for all seven lines $R$ of $B$.

Then for every $R\in\E(X)$ and every linear map $u:R\to H_1$ there is a unique pair $(B,g)$ such that $B$ is an occurrence containing $R$ and $g:B\to H_1$ is a linear extension of $u$ satisfying $T_B(g)=0$ and
\[
 \phi_L(x)(g(y))+\phi_L(y)(g(x))=i_L(B)
 \qquad(L=\langle x,y\rangle_{\mathbb{F}_2}\le B).
\]
\end{Lemma}
\begin{proof}
The left hand side is independent of the basis of $L$ since it is alternating and bilinear over $\mathbb{F}_2$. At $R$ the map $u$ determines this value and therefore selects exactly one of the two occurrences $B$. Fix a linear extension $g_0:B\to H_1$ of $u$. All extensions have the form $g_0+\ell_R a$ with $a\in H_1$. For $L\ne R$ the change in the left hand side is
\[
 \phi_L\big(\ell_R(y)x+\ell_R(x)y\big)(a)=\phi_L(u_{L,R})(a),
\]
since $\ell_R(y)x+\ell_R(x)y$ is the nonzero vector of $L\cap R$. The six equations have rank six and determine a coset of $\mathbb{F}_2 d_{B,R}$ in $H_1$. The two choices of $a$ in this coset give distinct values of $T_B(g_0+\ell_R a)$ because $T_B(\ell_R d_{B,R})=1$. Exactly one choice gives zero.
\end{proof}

For the $180$ planes in Section~\ref{sec:projected} we verify the hypotheses of Lemma~\ref{lem:binarylift} as follows. Take the maps $\phi_L$ on representatives of the $70$ line orbits under multiplication by $\xi^7$ as in~\cite{zenodo}. Identify $H_1^\vee$ with $\mathbb{F}_{2^6}\oplus\mathbb{F}_2$ using the polynomial basis of Section~\ref{sec:projected} for the first six coordinates. If $\phi_L(x)=(u,b)$, put $\phi_{aL}(ax)=(au,b)$ for $a\in\langle\xi^7\rangle$. This defines $\phi_L$ on all $630$ lines. For each of the $180\cdot7=1\,260$ pairs $(B,R)$ the six covectors are independent. For each $B$ the seven equations for $T_B$ have a common solution.

Finally write $H=H_1\oplus \mathbb{F}_{2^{h-7}}$ for $h=13,15$. Fix a row $p\in \mathbb{F}_{2^{h-7}}^3$ with entries independent over $\mathbb{F}_2$. Write $\tr$ for transpose. In a fixed basis of each $B$ use all rows in $p^\perp=\{w\in \mathbb{F}_{2^{h-7}}^3:wp^{\tr}=0\}$ for the $\mathbb{F}_{2^{h-7}}$-component. Given a map on $R$, its extensions have rows $w_0+a\ell_R$ with $a\in\mathbb{F}_{2^{h-7}}$. Since the entries of $p$ are independent over $\mathbb{F}_2$, we have $\ell_R p^{\tr}\ne0$. Exactly one of these rows belongs to $p^\perp$.

\begin{proof}[Proof of Proposition~\ref{typeII}]
For $q\ge3$ take the multiset of index $q^\nu$ in $\mathbb{F}_{q^6}$ from Section~\ref{sec:projected}. Choose the rows successively if $h\ne25$ and by Lemma~\ref{lem:ternaryrows} if $h=25$. Since every incidence has label zero, a given map $L\to H$ with $L\in\E(\mathbb{F}_{q^6})$ selects a unique occurrence by~\eqref{rselect}. Lemma~\ref{lem:rowlift} gives the unique extension in $H_1$. When $s>0$ the restriction to $L$ also determines the two coefficients of $u\rho+w\rho^q$ uniquely.

For $q=2$ apply Lemma~\ref{lem:binarylift} to the $180$ planes in Section~\ref{sec:projected}. This determines both the occurrence and the extension in $H_1$. The condition $w\in p^\perp$ determines the remaining component. In both cases the map in~\eqref{eq:restriction} is bijective for every $L\in\E(\mathbb{F}_{q^6})$, so the lifted planes form the required external cover.
\end{proof}

Applying Proposition~\ref{typeII} to each one-dimensional $\mathbb{F}_{q^6}$-subspace $S$ of $Y$ gives the external covers $\mathscr C_S$ whose union is $\B_2$. Each line $L$ of Type II is covered only by $\mathscr C_{S(L)}$.

\section{Covering lines of Type IV by spreads and trades}\label{sec:trade}

In this section, we take $Y=\mathbb{F}_{q^{6d}}$ with $m\le d<2m$ and use spreads to cover each line of Type IV exactly once and no line of Types I--III. Each plane used in this construction also covers exactly one line of $H$. We give sufficient conditions for removing all these incidences in $H$ by trades on hyperbolic quadrics while preserving the multiplicity of every line not contained in $H$.

\subsection{Spreads and lines of Type IV}\label{sec:rankone}

For $0\ne p\in\mathbb{F}_{q^{6d}}$, a line $U\le H$ and a coset $a+U\in H/U$ put
\[
 O(p,U,a+U)=(U\oplus0)+\langle(a,p)\rangle_{\mathbb{F}_q}.
\]
For fixed $U$ these are precisely the planes of $H\oplus \mathbb{F}_{q^{6d}}$ meeting $H$ in $U$. For $c\in\mathbb{F}_q^*$ we have $O(cp,U,ca+U)=O(p,U,a+U)$. We use the same notation in $H\oplus Y$ for $0\ne p\in Y$.

From now on, an unqualified spread is a line spread. A partition of all lines into spreads is a $1$-parallelism of the associated projective space $\PG(u-1,q)$. For each point $\mathbb{F}_q p$ of $\mathbb{F}_{q^{6d}}$ write $A_p$ for the hyperplane $A$ of $H$ chosen for $W=\mathbb{F}_{q^2} p$. Since $h-1$ is even, $A_p$ admits a spread. For example, its one-dimensional $\mathbb{F}_{q^2}$-subspaces form a spread after identifying $A_p$ with $\mathbb{F}_{q^2}^{(h-1)/2}$. Only for $(q,h)=(3,27)$ or $(2,15)$ will we need to vary $A_p$ with $\mathbb{F}_{q^2} p$.

For each point $\mathbb{F}_q p$ choose a representative $p$ and a spread $\SSS_p$ of $A_p$. Write $\SSS_{cp}=\SSS_p$ for $c\in \mathbb{F}_q^*$. Let $\B_4$ consist of the planes
\begin{equation}\label{initial}
       O(p,U,a+U),\qquad U\in\SSS_p,\quad a+U\in H/U.
\end{equation}
Here $p$ runs through the chosen representatives. Changing the representative of $\mathbb{F}_q p$ merely permutes the cosets.

\begin{Proposition}\label{prop:typeIV}
The set $\B_4$ covers each line of $V$ of Type IV exactly once and no line of $V$ of Types I--III. Each line $U$ of $H$ is covered $q^{h-2}$ times for each point $\mathbb{F}_q p$ with $U\in\SSS_p$.
\end{Proposition}
\begin{proof}
A line of Type IV generated by $(a_0,0),(a,p)$ with $0\ne a_0\in A_p$ determines the unique $U\in\SSS_p$ containing $a_0$ and then the coset $a+U$. Conversely, every line of $O(p,U,a+U)$ other than $U$ meets $H$ in a point of $U$ and projects onto $\mathbb{F}_q p$. For each point $\mathbb{F}_q p$ with $U\in\SSS_p$ there are $|H/U|=q^{h-2}$ choices of the coset $a+U$.
\end{proof}

For a subspace $X$ of an ambient $v$-dimensional space $V$ let $\alllines X$ denote the incidence vector of $\qbin X2$ with coordinates indexed by the lines of $V$. We extend incidence vectors by zero when passing to a larger ambient space. For a plane $T$ of $V$ put $\bd T=\alllines T$. For a multiset $\B$ of planes of $V$ define
\[
\bd\B=\sum_{T\in\B}\bd T=\sum_{T\in\B}\alllines T,
\]
where each occurrence of a plane is counted. A multiset $\B$ of planes of $V$ satisfying $\bd\B=\alllines V$ is necessarily a set and gives an $\st v$. An incomplete system on $V$ with hole $H$ is characterized by
\[
\bd\B=\alllines V-\alllines H.
\]

\subsection{A trade on a hyperbolic quadric}\label{sec:exchange}\label{sec:criterion}

To remove the incidences in $H$ contributed by the planes in $\B_4$, we use the trade formed by the two families of generators of $Q^+(5,q)$ (see Krotov et al.~\cite[proof of Theorem~5]{kmp}). We describe both families in coordinates to identify the planes used in each exchange.

Put $Z=\mathbb{F}_q^3$ and write $e_1,e_2,e_3$ for its standard basis. Let $\mathcal Z$ be the ordered set of nonzero columns in $Z$ normalized to have first nonzero coordinate one, with $e_1$ first. For $z\in Z$ put $z^\perp=\{x\in Z:z^{\tr}x=0\}$. As $z$ runs through $\mathcal Z$, the lines $z^\perp$ run through all lines of $Z$ exactly once. Let $\M$ be the space of alternating $3\times3$ matrices over $\mathbb{F}_q$, that is, matrices $M$ with $M^{\tr}=-M$ and zero diagonal. These are the maps $z\mapsto \mathbf t\times z$ for $\mathbf t=(t_1,t_2,t_3)^{\tr}\in Z$, where $\times$ denotes the usual cross product. For $z\ne0$ the map $\mathbf t\mapsto \mathbf t\times z$ has kernel $\mathbb{F}_q z$ and image contained in $z^\perp$. Hence $\{Mz:M\in\M\}=z^\perp$, also in characteristic two.

\begin{Lemma}\label{trade}
In $Z\oplus Z$ the planes
\[
       z^\perp\oplus\langle z\rangle_{\mathbb{F}_q}\quad(z\in\mathcal Z),
\]
\[
       \{(My,y):y\in Z\}\quad(M\in\M)
\]
have the same line incidence vector as $Z\oplus0$ together with all the planes
\[
 D(U,\beta)=\{(x,y):y\in U,\quad w^{\tr}x=\beta(w,y)
                         \text{ for all }w\in U\},
\]
where $U$ runs through the lines of $Z$ and $\beta$ through the alternating bilinear forms $U\times U\to \mathbb{F}_q$. All covered lines occur once on each side.
\end{Lemma}
\begin{proof}
On both sides every vector satisfies $x^{\tr}y=0$. Consider a line on which this equation holds. If its projection to the second component has dimension zero, it lies in a unique $z^\perp\oplus\langle z\rangle_{\mathbb{F}_q}$ and in $Z\oplus0$. If the projection is $\langle z\rangle_{\mathbb{F}_q}$, take generators $(u,0),(a,z)$. Then $u,a\in z^\perp$. Its plane on the left is determined by $z$, and on the right $U=u^\perp$ and $\beta(w,z)=w^{\tr}a$ for $w\in U$. This determines a unique alternating form on $U$.

For projection dimension two the line has the form $\{(g(y),y):y\in U\}$ for some $g:U\to Z$. The form $\beta(w,y)=w^{\tr}g(y)$ on $U$ is alternating and gives the unique plane on the right. To obtain the plane on the left, extend to an alternating form on $Z$ whose values on $Z\times U$ are $w^{\tr}g(y)$. The extension is unique, since $U$ has codimension one and the diagonal is zero. Its matrix $M$ determines the required plane.
\end{proof}

Let $j:Z\to H$ and $f:Z\to Y$ be linear injections, where $Y$ is a vector space over $\mathbb{F}_{q^6}$. We call $\langle f(Z)\rangle_{\mathbb{F}_{q^6}}$ the \emph{support} of $f$. Suppose that the support has dimension two over $\mathbb{F}_{q^6}$ and that each line of $f(Z)$ spans the support over $\mathbb{F}_{q^6}$. For $\lambda\in \mathbb{F}_q^{h-2}$ let $b_\lambda:Z\to H$ be linear. We call $b_\lambda$ the \emph{offset}. Apply the injection
\[
      (x,y)\longmapsto (j(x)+b_\lambda(y),f(y))
\]
to the two families of Lemma~\ref{trade}. On the first side we obtain the $q^3$ planes
\begin{equation}\label{eq:tradegraphs}
 \{(b_\lambda(y)+j(My),f(y)):y\in Z\},\qquad M\in\M,
\end{equation}
whose lines are all of Type I, together with the $q^2+q+1$ planes
\begin{equation}\label{old}
             O(f(z),U_z,b_\lambda(z)+U_z)
                      \qquad(z\in\mathcal Z),
\end{equation}
where $U_z=j(z^\perp)$. Replace these $q^3+q^2+q+1$ planes by the $q(q^2+q+1)$ images of $D(U,\beta)$ on the other side. Each new plane meets $H$ in a point. Since we omit the image $j(Z)\oplus0$ of $Z\oplus0$, Lemma~\ref{trade} shows that the line incidence vector decreases by $\alllines{j(Z)}$. Each line of $j(Z)$ loses one incidence and the multiplicity of every other line is unchanged.

We next give conditions on the pairs $(j,f)$ under which the exchanges use each plane in $\B_4$ exactly once and each plane of an external cover at most once.

\begin{Lemma}\label{criterion}
Take $Y=\mathbb{F}_{q^{6d}}$ with $(h,m)$ as in Section~\ref{sec:params} and $m\le d<2m$. For each point $\langle p\rangle_{\mathbb{F}_q}$ of $\mathbb{F}_{q^{6d}}$ let $\SSS_p$ be the spread used in~\eqref{initial}. Suppose that there is a collection of pairs of linear injections $j:Z\to H$, $f:Z\to \mathbb{F}_{q^{6d}}$ satisfying the following conditions.
\begin{enumerate}
\item[\normalfont (i)] As $(j,f)$ and $z\in\mathcal Z$ vary,
the pairs
\[
                 \big(\langle f(z)\rangle_{\mathbb{F}_q},j(z^\perp)\big)
\]
run exactly once through the set of all $(\langle p\rangle_{\mathbb{F}_q},U)$ with $U\in\SSS_p$.
\item[\normalfont (ii)] Each $f$ has a two-dimensional support $S$ over $\mathbb{F}_{q^6}$. For every two-dimensional $\mathbb{F}_{q^6}$-subspace $S$ of $\mathbb{F}_{q^{6d}}$ there is an external cover on $H\oplus S$ with the following property. For every pair $(j,f)$ with support $S$ it contains the pairwise distinct planes

\[
    \{(b_\lambda(y)+j(My),f(y)):y\in Z\}
          \qquad(M\in\M,\ \lambda\in \mathbb{F}_q^{h-2}),
\]
where $b_\lambda:Z\to H$ is linear and, for each $z\in\mathcal Z$, $\lambda\mapsto b_\lambda(z)+j(z^\perp)$ is a bijection from $\mathbb{F}_q^{h-2}$ to $H/j(z^\perp)$. The families for different pairs are disjoint.
\end{enumerate}
Then there is an incomplete system on $H\oplus \mathbb{F}_{q^{6d}}$ with hole $H$. If one value of $\lambda$ is omitted from the exchanges for a specified pair $(j,f)$, the resulting multiset has line incidence vector $\alllines{H\oplus Y}-\alllines H+\alllines{j(Z)}$.
\end{Lemma}
\begin{proof}
Take $\B_3$ from Lemma~\ref{direct}, $\B_2$ from Proposition~\ref{typeII} and $\B_4$ from Proposition~\ref{prop:typeIV}. Let $\B_1$ be the union of the external covers $\B_S$ in \textup{(ii)}. By the partition in Section~\ref{sec:outline} the four sets together cover each line of $V=H\oplus Y$ not contained in $H$ exactly once. Only $\B_4$ covers lines of $H$.

Fix a pair $(j,f)$ with support $S$. Each plane in~\eqref{eq:tradegraphs} projects isomorphically onto $f(Z)$ and belongs to the external cover $\B_S$ by \textup{(ii)}. Hence every line of $f(Z)$ spans $S$ over $\mathbb{F}_{q^6}$. For each $\lambda\in \mathbb{F}_q^{h-2}$ we may therefore apply the exchange described above to the planes in~\eqref{eq:tradegraphs} and~\eqref{old}. For fixed $(j,f)$ and $z$ the coset bijection in \textup{(ii)} gives every plane of~\eqref{initial} at $(\langle f(z)\rangle_{\mathbb{F}_q},j(z^\perp))$ exactly once in~\eqref{old} as $\lambda$ varies. By \textup{(i)} these exchanges use each plane in $\B_4$ exactly once. By \textup{(ii)} the planes in~\eqref{eq:tradegraphs} are distinct over all the exchanges and form the set $\B_1'\subseteq\B_1$.

Let $\B_{14}$ consist of the images of the planes $D(U,\beta)$ in Lemma~\ref{trade} over all these exchanges. Each exchange preserves the multiplicity of every line not contained in $H$ and removes exactly the incidences in $H$ contributed by the planes in~\eqref{old}. It follows that
\[
 \B=(\B_1\setminus\B_1')\cup\B_2\cup\B_3\cup\B_{14}
 \qquad\text{satisfies}\qquad
 \bd\B=\alllines V-\alllines H.
\]
Omitting one exchange adds $\alllines{j(Z)}$ to this incidence vector.
\end{proof}

The offsets may depend on $(j,f)$. When we omit an exchange in Section~\ref{sec:perform}, we need its offset to be zero so that all retained planes in~\eqref{old} have zero cosets. We next construct an external cover satisfying this requirement for a single pair and its scalar copies. In Section~\ref{sec:single} we choose the pairs and make the prescriptions on each support compatible.

\section{External covers on \texorpdfstring{$H\oplus\mathbb{F}_{q^6}^{\,2}$}{H direct sum F\string_(q\string^6)\string^2} with prescribed planes}\label{sec:lift}

In this section, we construct an external cover on $H\oplus S$ for each two-dimensional $\mathbb{F}_{q^6}$-subspace $S$ of $Y$. Given a prescribable plane in $S$, we choose the lifts over all its distinct nonzero scalar multiples so that the same cover contains the families of planes needed for the trades involving lines of Type I.

We call a plane in $S$ \emph{prescribable} if some $\mathbb{F}_{q^6}$-linear isomorphism from $\mathbb{F}_{q^6}^{\,2}$ onto $S$ maps $\{(x,x^q):x\in\mathbb{F}_{q^3}\}$ onto it. Identify $S$ with $\mathbb{F}_{q^6}^{\,2}$ and recall that $Z=\mathbb{F}_q^3$ and $\M$ is the space of alternating $3\times3$ matrices over $\mathbb{F}_q$.

\begin{Proposition}\label{externalexist}
Let $h\in\{h_1,h_3\}$ be as in Section~\ref{sec:params}. Fix linear injections $j:Z\to H$ and $f:Z\to\mathbb{F}_{q^6}^{\,2}$ with $f(Z)$ prescribable. Let $t$ run through representatives of $\mathbb{F}_{q^6}^*/\mathbb{F}_q^*$ including~$1$. Then there is an external cover on $H\oplus\mathbb{F}_{q^6}^{\,2}$ containing the pairwise distinct planes
\begin{equation}\label{prescription}
 \{(b_{t,\lambda}(z)+j(Mz),tf(z)):z\in Z\},\qquad M\in\M,\quad \lambda\in \mathbb{F}_q^{h-2},
\end{equation}
for all $t$, where the maps $b_{t,\lambda}:Z\to H$ are linear and $b_{1,0}=0$. For each $t$ and each $0\ne z\in Z$ the map $\lambda\mapsto b_{t,\lambda}(z)+j(z^\perp)$ is a bijection from $\mathbb{F}_q^{h-2}$ onto $H/j(z^\perp)$. In particular, the $q^3$ planes in~\eqref{prescription} with $t=1$ and $\lambda=0$ are prescribed by $j$ and $f$ alone.
\end{Proposition}

We call the family at $t=1$ the \emph{principal copy}. On this copy the zero offset $b_{1,0}$ gives the zero cosets in~\eqref{old}. For an external cover without any prescription we may take any injection $j$ and any linear parametrization $f$ of $\{(x,x^q):x\in\mathbb{F}_{q^3}\}$.

Choose coordinates on $\mathbb{F}_{q^6}^{\,2}$ such that $f(Z)=\{(x,x^q):x\in \mathbb{F}_{q^3}\}$. Any two $\mathbb{F}_q$-independent vectors of $f(Z)$ are independent over $\mathbb{F}_{q^6}$ since $xy^q-x^qy\ne0$ for $\mathbb{F}_q$-independent $x,y$. Thus $tf(Z)\cap t'f(Z)\ne0$ implies $t/t'\in\mathbb{F}_q^*$. The planes $T_t=tf(Z)$ for the chosen representatives meet pairwise only in zero. We may also replace $(f,j)$ by $(f\mathsf P,j\mathsf P^{-\tr})$ for $\mathsf P\in\GL(3,\mathbb{F}_q)$, where $\GL(3,\mathbb{F}_q)$ is the group of invertible $3\times3$ matrices over $\mathbb{F}_q$ and $\mathsf P^{-\tr}=(\mathsf P^{-1})^{\tr}$. In fact, on changing the variable from $z$ to $\mathsf P z$ in~\eqref{prescription}, the matrix ${\mathsf P}^{-\tr}M{\mathsf P}^{-1}$ ranges over $\M$ and $\mathsf P^{-\tr}z^\perp=(\mathsf P z)^\perp$.

For $q\ge3$ we first construct multisets of projected planes containing all the $T_t$. We then lift these multisets by the method of Section~\ref{sec:lineextension}, choosing the supplementary equations on the $T_t$ to obtain~\eqref{prescription}. For $q=2$ we construct the projected planes and their lifts together in Section~\ref{sec:binlift}.

\subsection{Two families of planes and the cases \texorpdfstring{$q=3,4,5$}{q = 3, 4, 5}}\label{shear}

For $q\ge3$ we use two families of planes according to the dimension of their projection onto the first coordinate. Every line in $\E(\mathbb{F}_{q^6}^{\,2})$ has one of the following forms. A line projecting onto a line $W$ in the first coordinate is
\[
\{(x,\alpha x^q+bx):x\in W\},\qquad \alpha\in \mathbb{F}_{q^6}^*,\quad b\in \mathbb{F}_{q^6} .
\]
Indeed interpolation on a basis $x,y$ of $W$ is unique since $xy^q-x^qy\ne0$. A line in $\E(\mathbb{F}_{q^6}^{\,2})$ projecting onto a point $\langle x\rangle_{\mathbb{F}_q}$ has projection kernel $0\oplus p$ for some point $p$ of $\mathbb{F}_{q^6}$. We call this a vertical line.

For a plane $P\le \mathbb{F}_{q^6}$ and a fixed $\alpha\ne0$, the first family consists of the planes $\{(x,\alpha x^q+bx):x\in P\}$ for all $b\in \mathbb{F}_{q^6}$. It covers once the lines of the displayed form with $W\le P$ and the specified $\alpha$.

For the second family fix a line $W=\langle x,y\rangle_{\mathbb{F}_q}$, a point $p=\langle p_1\rangle_{\mathbb{F}_q}$ and a coset $\alpha_0+U_p(W)$ not containing zero, where $U_p(W)=p_1W/(xy^q-x^qy)$. Take
\begin{equation}\label{eq:shearplanes}
\{(x,\alpha_0x^q+bx+z):x\in W,\ z\in p\},\qquad b\in \mathbb{F}_{q^6} .
\end{equation}
We call the planes in~\eqref{eq:shearplanes} \emph{shear planes}. For a related construction using cosets of spaces of linear maps, see Honold and Kiermaier~\cite[Lemma~4]{hk}. They cover once the lines projecting onto $W$ with coefficient $\alpha\in\alpha_0+U_p(W)$. In fact the coefficient of $x^q$ of a linear map $g:W\to p$ is $(xg(y)-yg(x))/(xy^q-x^qy)$. These coefficients run once through $U_p(W)$, after which $b$ is determined. A vertical line with kernel $0\oplus p$ projecting onto $\mathbb{F}_q x\le W$ has a generator $(x,v)$ with $v$ determined modulo $p$. It belongs to~\eqref{eq:shearplanes} precisely when $bx\in v-\alpha_0x^q+p$, giving $q$ choices of $b$. There are no other lines.

We shall use the following choice of cosets for $W=x\mathbb{F}_{q^2}$. In this case $U=U_p(W)=p_1x^{-q}\mathbb{F}_{q^2}$. As $D=p_1\mathbb{F}_{q^2}$ ranges over $\mathscr S_2$, $U$ runs once through the points of $\mathbb{F}_{q^6}$ over $\mathbb{F}_{q^2}$. Choose a primitive element $\xi$ of $\mathbb{F}_{q^6}$ and take $Y_U=U+\xi U$. These $2$-subspaces over $\mathbb{F}_{q^2}$ are distinct. Indeed a scalar stabilizing $\langle1,\xi\rangle_{\mathbb{F}_{q^2}}$ belongs to $\mathbb{F}_{q^2}^*$, since the stabilizer together with zero is a subfield of $\mathbb{F}_{q^6}$ whose degree over $\mathbb{F}_{q^2}$ divides both two and three. The numbers of points and lines of $\PG(2,q^2)$ are equal, so the $Y_U$ give every $2$-subspace once. Every $\alpha\ne0$ belongs to exactly $q^2$ of the sets $Y_U\setminus U$, since $q^2+1$ of the spaces $Y_U$ contain it and precisely one $U$ does.

\begin{Lemma}\label{lowindex2}
Let $q\in\{3,4,5\}$. Put $\mu=1$ for $q=3,4$ and $\mu=5$ for $q=5$. There is a multiset of planes in $\mathbb{F}_{q^6}^{\,2}$ covering each line of $\E(\mathbb{F}_{q^6}^{\,2})$ exactly $\mu q^2$ times and no other line. The multiset contains $c\{(x,x^q):x\in \mathbb{F}_{q^3}\}$ for every $c\in \mathbb{F}_{q^6}^*$.
\end{Lemma}
\begin{proof}
Take the multiset of planes of $\mathbb{F}_{q^6}$ in Lemma~\ref{lowindex} with the primitive element $\xi$ specified there. The high multiplicities on $\mathscr S_3$ allow us to replace some planes of the first family by planes of the second family while retaining the prescribed planes.

\smallskip
\noindent\emph{Covering the vertical lines.}
Each pair of points $(\langle x\rangle_{\mathbb{F}_q},p)$ requires $\mu q$ choices of a line $W$ through $\langle x\rangle_{\mathbb{F}_q}$ and a coset in~\eqref{eq:shearplanes}. Each choice contributes $q$ incidences to every vertical line with this projection and kernel $0\oplus p$.

We construct a set $\mathscr P$ containing exactly one point from each line of $\mathscr S_2$. In each coset $s\mathbb{F}_{q^2}^*\mathbb{F}_{q^3}^*$, write the planes of $\mathscr S_3$ as $s\beta \mathbb{F}_{q^3}$, where $\beta$ ranges over representatives of $\mathbb{F}_{q^2}^*/\mathbb{F}_q^*$. Partition the projective points of $\mathbb{F}_{q^3}$ into $q+1$ sets by using the lines through $\langle1\rangle_{\mathbb{F}_q}$ and assigning their common point to just one line. Label these sets by the same $\beta$, assigning the set of size $q+1$ to a plane of $\mathscr S_3$ with multiplicity greater than $3\mu$. For every $\langle u\rangle_{\mathbb{F}_q}$ in the set labelled by $\beta$, put $\langle s\beta/u\rangle_{\mathbb{F}_q}$ in $\mathscr P$. Since $\mathbb{F}_{q^2}^*\cap \mathbb{F}_{q^3}^*=\mathbb{F}_q^*$, the resulting set meets every line of $\mathscr S_2$ in exactly one point.

In each plane of $\mathscr S_3$ the inverses of the selected points lie on a line, where the inverse of $\mathbb{F}_q a$ is $\mathbb{F}_q a^{-1}$. Consequently, $\mathscr P$ contains no line of that plane. Indeed, if $v\in \mathbb{F}_{q^3}\setminus \mathbb{F}_q$, then $1,1/v,1/(1+v)$ are also independent over $\mathbb{F}_q$, as follows by clearing denominators and using the fact that $v\notin \mathbb{F}_q$ has degree three over $\mathbb{F}_q$.

Fix a line $W_0$ of $\mathbb{F}_{q^3}$ and a nonzero vector $\Delta_0$ of $\Delta(W_0)$. In each coset of $\mathbb{F}_{q^2}^*\mathbb{F}_{q^3}^*$ use the same representatives of the planes as for $\mathscr P$. Thus if $s$ represents $T=s\mathbb{F}_{q^3}$ and $c\in \mathbb{F}_{q^2}^*$, the representative of $cT$ belongs to $cs\mathbb{F}_q^*$. For each $T=s\mathbb{F}_{q^3}$ and each $p_0=\langle a\rangle_{\mathbb{F}_q}\in\mathscr P$, take $\mu$ copies of one choice of~\eqref{eq:shearplanes} on each line $W=swW_0$ of $T$, where $w$ ranges over representatives of $\mathbb{F}_{q^3}^*/\mathbb{F}_q^*$. Use
\[
p=\langle w^qa\rangle_{\mathbb{F}_q},
\qquad
U_p(W)=\frac{a s^{-q}}{\Delta_0}W_0.
\]
The direction $U_p(W)$ is independent of $w$, so the same translate can be used for every line of $T$. The lines are distinct because no element of $\mathbb{F}_{q^3}\setminus \mathbb{F}_q$ stabilizes $W_0$.

Fix a point $\langle x\rangle_{\mathbb{F}_q}\le T$ and a line $D\in\mathscr S_2$ in the vertical coordinate. For each of the $q+1$ lines $W$ of $T$ through $\langle x\rangle_{\mathbb{F}_q}$, exactly one $p_0$ gives $p\le D$. Counting the $\mu$ copies gives $\mu(q+1)$ choices in $D$. The lines through $\langle x\rangle_{\mathbb{F}_q}$ are given by $w=x/(sz)$ as $\langle z\rangle_{\mathbb{F}_q}$ runs through the points of $W_0$. No point $p=\langle b\rangle_{\mathbb{F}_q}$ occurs for all $q+1$ lines. Otherwise, $\mathscr P$ would contain all points $\langle b(sz/x)^q\rangle_{\mathbb{F}_q}$ for $z\in W_0\setminus\{0\}$, which form a line in a plane of $\mathscr S_3$. Thus the number of choices at any given point $p$ is at most $\mu q$. The counts at $p$ depend on $x$ only through the line $x\mathbb{F}_{q^2}$. Indeed, replacing $x$ by $cx$ with $c\in \mathbb{F}_{q^2}^*$ changes the representative of $cx\mathbb{F}_{q^3}$ to $cs$ up to a factor in $\mathbb{F}_q^*$, leaving the allowed values of $w$ unchanged.

To complete these counts, take $W=x\mathbb{F}_{q^2}$. For each direction $U=U_p(W)$ use $\mu$ copies of each nonzero coset of $U$ in its matched two-dimensional $\mathbb{F}_{q^2}$-subspace $Y_U$. Distribute these cosets among the points $p$ of the corresponding line $D\in\mathscr S_2$. This is possible because the remaining demand in $D$ is $(q+1)\mu q-\mu(q+1)=\mu(q^2-1)$, exactly the number of available cosets counted with multiplicity. At each $p$ the resulting $\mu q$ choices cover each vertical line in question $\mu q^2$ times. Each coefficient $\alpha\ne0$ belongs to exactly $q^2$ of the sets $Y_U\setminus U$, giving the required multiplicity $\mu q^2$ for the lines
\[
\{(x,\alpha x^q+bx):x\in W\}.
\]

\smallskip
\noindent\emph{Choosing translates.}
Fix $T=s\mathbb{F}_{q^3}$ and group the points $p_0$ according to the unique plane $\Pi$ of $\mathscr S_3$ containing them. The corresponding directions $U_p(W)$ are lines of $s^{-q}\Pi$, since $\Delta_0\in \mathbb{F}_{q^3}^*$. Write $\Pi=\tau \mathbb{F}_{q^3}$ with $\tau\in \mathbb{F}_{q^6}^*$. These directions share a common point. Indeed the inverses $a^{-1}$ span a line in $\tau^{-1}\mathbb{F}_{q^3}$. Since $\mathbb{F}_{q^3}^*$ acts transitively on the lines of $\mathbb{F}_{q^3}$, multiplication by a suitable scalar maps this line to $W_0$. Thus a common nonzero vector belongs to every $aW_0$ in this group.

After quotienting by the common point, we obtain $q$ or $q+1$ distinct directions in a two-dimensional space. For $q$ of these directions, choose coordinates in which they have all finite slopes. Take the lines $y=ax+a^2$ for $a\in \mathbb{F}_q$. No point belongs to three of these lines, since the corresponding equation in $a$ is quadratic. Their union has size $q^2-\binom q2$, so a translation makes all these lines avoid zero. If one more direction is needed, take any line in that direction that avoids zero. Lifting these lines back gives translates of the corresponding subspaces $U_p(W)$. Thus no vector occurs in more than three translates, or more than twice when the group has size $q$. Different groups lie in distinct planes of $\mathscr S_3$ and all the chosen translates avoid zero.

For each $\alpha\ne0$, start with the multiset of planes in $\mathbb{F}_{q^6}$ from Lemma~\ref{lowindex}. For each $T=s\mathbb{F}_{q^3}$, delete $\mu$ copies of $T$ for each chosen translate associated with $T$ that contains $\alpha$. At most $3\mu$ copies of any plane are deleted. On every remaining plane $P$, take the plane
\[
\{(x,\alpha x^q+bx):x\in P\}
\]
for every $b\in \mathbb{F}_{q^6}$. Each deletion is exactly compensated by the corresponding shear planes on the lines of $T$, so the resulting covering has index $\mu q^2$.

Finally, consider the prescribed plane $c\{(x,x^q):x\in \mathbb{F}_{q^3}\}$. It corresponds to $T=c\mathbb{F}_{q^3}$ and $\alpha=c^{1-q}$. For $T=s\mathbb{F}_{q^3}$ the translates for a group $\Pi$ lie in $s^{-q}\Pi$. Since $\alpha\in s^{-q}T$, only the group with $\Pi=T$ can contribute at this coefficient. If $T$ has multiplicity $3\mu$, the corresponding group has size $q$ and at most $2\mu$ copies of $T$ are deleted. Otherwise its multiplicity exceeds $3\mu$. In either case at least one copy of $T$ remains. Hence all the prescribed planes are retained.
\end{proof}

\subsection{A labelled cover for \texorpdfstring{$q\ge7$}{q at least seven}}\label{sec:baer}

For $q\ge7$ we assign a label in $\mathbb{F}_q$ to each incidence of a line with a plane occurrence. Each line of $\E(\mathbb{F}_{q^6}^{\,2})$ must occur $q^3$ times with each label. We first choose planes $P$ in distinct scalar orbits in $\mathbb{F}_{q^6}$. The intersections of the lines of $\mathscr S_2$ with scalar multiples of $\Delta(P)$ determine how often the shear planes cover each vertical line.

For a finite field extension $\mathbb{F}_{q^a}/\mathbb{F}_{q^b}$ with $b\mid a$, define the \emph{trace} and \emph{norm} of $x\in\mathbb{F}_{q^a}$ by
\[
\Tr_{\mathbb{F}_{q^a}/\mathbb{F}_{q^b}}(x)
=\sum_{i=0}^{a/b-1}x^{q^{bi}}
\qquad \text{and} \qquad
\operatorname{N}_{\mathbb{F}_{q^a}/\mathbb{F}_{q^b}}(x)
=\prod_{i=0}^{a/b-1}x^{q^{bi}},
\]
where both values belong to $\mathbb{F}_{q^b}$.

\Needspace{7\baselineskip}
\begin{Lemma}\label{baer}
For $q\ge7$ there exist $q^2-q+1$ planes $P_1,\ldots,P_{q^2-q+1}$ in $\mathbb{F}_{q^6}$, independent over $\mathbb{F}_{q^2}$, such that
\[
P_i\ne cP_j\qquad\text{for all }i\ne j\text{ and }c\in \mathbb{F}_{q^6}^*,
\]
and none of the $P_i$ belongs to $\mathscr S_3$. Moreover, there exist nonzero scalars $c_1,\ldots,c_{q^2-q+1}\in \mathbb{F}_{q^6}$ such that, putting $B_i=c_i\Delta(P_i)$, every line of $\mathscr S_2$ contains exactly one point belonging to the planes $B_1,\ldots,B_{q^2-q+1}$.
\end{Lemma}

\begin{proof}
Choose $\gamma\in \mathbb{F}_{q^6}^*$ such that $\operatorname{N}_{\mathbb{F}_{q^6}/\mathbb{F}_{q^2}}(\gamma)\notin \mathbb{F}_q$. The $\mathbb{F}_{q^2}$-linear map $G:\mathbb{F}_{q^6}\to \mathbb{F}_{q^6}$ defined by $G(x)=x+\gamma x^{q^2}$ is invertible, since a nonzero kernel vector would imply $\operatorname{N}_{\mathbb{F}_{q^6}/\mathbb{F}_{q^2}}(\gamma)=-1$. Let $s_1,\ldots,s_{q^2-q+1}$ represent the cosets of $\mathbb{F}_{q^2}^*\mathbb{F}_{q^3}^*$ in $\mathbb{F}_{q^6}^*$. These cosets give the classical partition of $\PG(2,q^2)$ into Baer subplanes (see~\cite[Example~14.3.55]{mp}). Every line of $\mathscr S_2$ meets exactly one of the planes $s_i\mathbb{F}_{q^3}$ in a point, since $\mathbb{F}_{q^2}^*\cap \mathbb{F}_{q^3}^*=\mathbb{F}_q^*$. As $G$ maps every member of $\mathscr S_2$ to another member, the same property holds for the planes $B_i=G(s_i\mathbb{F}_{q^3})$.

Multiplying $B_i$ by $s_i^{-1}$ gives a plane of the form $B(u)=\{X+uX^{q^2}:X\in \mathbb{F}_{q^3}\}$, where $u=\gamma s_i^{q^2-1}$. Since $\operatorname{N}_{\mathbb{F}_{q^6}/\mathbb{F}_{q^2}}(u)=\operatorname{N}_{\mathbb{F}_{q^6}/\mathbb{F}_{q^2}}(\gamma)\notin \mathbb{F}_q$, we have $u\notin \mathbb{F}_{q^3}$. Hence $B(u)$ does not belong to $\mathscr S_3$. Otherwise the pairs $(X,X^{q^2})$ for $X\in \mathbb{F}_{q^3}$ would lie in a common one-dimensional $\mathbb{F}_{q^3}$-subspace of $\mathbb{F}_{q^3}^2$, contrary to the fact that they span $\mathbb{F}_{q^3}^2$. Let $u'=\gamma s_j^{q^2-1}$. Suppose that $\mu B(u)=B(u')$ for some $\mu\in \mathbb{F}_{q^6}^*$. Then there is an invertible $\mathbb{F}_q$-linear map $Y=aX+bX^q+cX^{q^2}$ on $\mathbb{F}_{q^3}$, with $a,b,c\in \mathbb{F}_{q^3}$, such that $\mu(X+uX^{q^2})=Y+u'Y^{q^2}$. Comparing the coefficients of $X^q$ gives $b+u'c^{q^2}=0$. Since $u'\notin \mathbb{F}_{q^3}$, we obtain $b=c=0$. Consequently, $\mu=a$ and $u/u'=a^{q^2-1}$. The definition of $u$ and $u'$ then gives $s_i/s_j\in \mathbb{F}_{q^2}^*\mathbb{F}_{q^3}^*$, so $i=j$.

We next construct a plane $P_i$ with $\Delta(P_i)$ a scalar multiple of $B_i$. Write powers of vectors entrywise and use the usual cross product on $\mathbb{F}_{q^6}^3$. Let the entries of $v\in \mathbb{F}_{q^3}^3$ form an $\mathbb{F}_q$-basis of $\mathbb{F}_{q^3}$ and put $d=v+uv^{q^2}$ and $x=d^{q^5}\times d$. The entries of $d$ form an $\mathbb{F}_q$-basis of $B(u)$. The vectors $d^{q^5},d,d^q$ are independent over $\mathbb{F}_{q^6}$. Otherwise a nonzero polynomial $aX+bX^q+cX^{q^2}$ would vanish on the $q^3$ elements spanned over $\mathbb{F}_q$ by the entries of $d^{q^5}$. The vector triple product gives
\[
       x\times x^q=(d^{q^5}\times d)\times(d\times d^q)
                     =\det(d^{q^5},d,d^q)d .
\]
The coordinates on the left are precisely the three signed determinants used to define $\Delta$ on the span of the entries of $x$. It remains to show that the entries of $x$ are linearly independent over $\mathbb{F}_{q^2}$.

Put $w=v^q\times v^{q^2}$. The three vectors $w,w^q,w^{q^2}$ are independent since they are the cofactor rows of the nonsingular matrix with rows $v,v^q,v^{q^2}$. Let $t=u^{q^5}$ and $t_i=t^{q^i}$, where indices are read modulo six. We have $d^{q^5}=v^{q^2}+t v^q$ and $d=v+t_1v^{q^2}$, whence
\[
                 x=t_0t_1 w+w^q-t_0w^{q^2}.
\]
Since $w^{q^3}=w$, applying the $q^2$- and $q^4$-power maps to this identity gives the following coefficient matrix of $x,x^{q^2},x^{q^4}$ with respect to $w,w^q,w^{q^2}$.
\[
                \begin{pmatrix}
                 t_0t_1&1&-t_0\\
                 1&-t_2&t_2t_3\\
                 -t_4&t_4t_5&1
                \end{pmatrix}
\]
Write $N=\operatorname{N}_{\mathbb{F}_{q^6}/\mathbb{F}_{q^2}}(t)$ and $S=t_0t_1t_2=t^{q^2+q+1}$. Expanding the determinant gives
\[
 D=t_0t_2t_4-1-\prod_{i=0}^5 t_i-\sum_{i=0}^2 t_{2i}t_{2i+1}t_{2i+2}
   =N-1-N^{q+1}-\Tr_{\mathbb{F}_{q^6}/\mathbb{F}_{q^2}}(S).
\]
We can test whether $D$ vanishes by taking the norm of $1+S$. Indeed $S^{q^3+1}=N^{q+1}$ and $\operatorname{N}_{\mathbb{F}_{q^6}/\mathbb{F}_{q^2}}(S)=N^{q+2}$. Thus the sum of the pairwise products of the three conjugates of $S$ over $\mathbb{F}_{q^2}$ is
\[
 N^{q+2}\Tr_{\mathbb{F}_{q^6}/\mathbb{F}_{q^2}}(S^{-1})=N\big(\Tr_{\mathbb{F}_{q^6}/\mathbb{F}_{q^2}}(S)\big)^q .
\]
Expansion of the norm now gives
\[
 \operatorname{N}_{\mathbb{F}_{q^6}/\mathbb{F}_{q^2}}(1+S)
   =1+\Tr_{\mathbb{F}_{q^6}/\mathbb{F}_{q^2}}(S)+N\big(\Tr_{\mathbb{F}_{q^6}/\mathbb{F}_{q^2}}(S)\big)^q+N^{q+2}
   =-D-ND^q .
\]
If $D=0$, then $S=-1$ and $N=S^{q^2-q+1}=-1$, since $(q^2+q+1)(q^2-q+1)=q^4+q^2+1$. This contradicts $N=\operatorname{N}_{\mathbb{F}_{q^6}/\mathbb{F}_{q^2}}(\gamma)^q\notin \mathbb{F}_q$. Hence $x,x^{q^2},x^{q^4}$ are independent. An $\mathbb{F}_{q^2}$-linear relation among the entries of $x$ would hold for all three rows, so these entries are independent over $\mathbb{F}_{q^2}$.

Let $P_i$ be the $\mathbb{F}_q$-span of the entries of $x$. Then $P_i$ is a plane independent over $\mathbb{F}_{q^2}$. Since $x\times x^q$ is a nonzero scalar multiple of $d$, the definition of $\Delta(P_i)$ gives $B_i=c_i\Delta(P_i)$ for some $c_i\in \mathbb{F}_{q^6}^*$. Moreover, $\Delta(cP)=c^{q+1}\Delta(P)$ for every $c\in \mathbb{F}_{q^6}^*$. The fact that no two $B_i$ are scalar multiples of one another therefore implies $P_i\ne cP_j$ for all $i\ne j$ and $c\in \mathbb{F}_{q^6}^*$. Finally, since none of the $B_i$ belongs to $\mathscr S_3$, none of the $P_i$ belongs to $\mathscr S_3$.
\end{proof}

We now replace some planes of the first family by shear planes. Take $P=sP_i$ with $P_i$ from Lemma~\ref{baer} and $s$ ranging over representatives of $\mathbb{F}_{q^6}^*/\mathbb{F}_q^*$. These planes are distinct. Indeed, the scalar stabilizer of a plane together with zero is a subfield whose degree over $\mathbb{F}_q$ divides three. Degree three would make the plane a member of $\mathscr S_3$, contrary to Lemma~\ref{baer}. For each representative $\beta$ of a class in $\mathbb{F}_{q^2}^*/\mathbb{F}_q^*$ put
\[
 b_\beta=\beta c_i s^{-q-1},\qquad U_\beta=b_\beta P.
\]
Fix a coset $\mathcal C_\beta$ of $U_\beta$ not containing zero. For every line $W\le P$ put $p=b_\beta\Delta(W)$ and use~\eqref{eq:shearplanes} for the $q$ cosets of $U_p(W)=b_\beta W$ in $\mathcal C_\beta$. These shear planes can replace the first family on $P$ for every $\alpha\in \mathcal C_\beta$, preserving its coverage on lines projecting onto lines.

To count the additional vertical lines, fix $\langle x\rangle_{\mathbb{F}_q}$ and $D\in\mathscr S_2$. Lemma~\ref{baer} gives a unique $i$ and a unique line $W_i\le P_i$ with $c_i\Delta(W_i)\le D$. The $q+1$ choices $s=x/u$ modulo $\mathbb{F}_q^*$ for $\langle u\rangle_{\mathbb{F}_q}\le W_i$ give all the lines $W=sW_i$ used here through $\langle x\rangle_{\mathbb{F}_q}$ with $p\le D$. For any one choice of $\beta$ the point $p=\beta c_i\Delta(W_i)$ is independent of $s$. For each fixed pair $(s,\beta)$ the $q$ cosets contribute $q$ occurrences each, giving $q^2$ occurrences of every corresponding vertical line.

We now assign labels to the incidences. Let $\pi_1,\pi_2:\mathbb{F}_{q^6}^{\,2}\to \mathbb{F}_{q^6}$ be the coordinate projections. To each plane occurrence we assign a pair $(c,A)\in \mathbb{F}_q\times \mathbb{F}_{q^6}$. For a line $L$ in this plane the label of the incidence is
\begin{equation}\label{eq:digit}
  \begin{cases}
      c & \text{if $\dim_{\mathbb{F}_q}\pi_1(L)=1$},\\
      c+\Tr_{\mathbb{F}_{q^6}/\mathbb{F}_q}(A/\alpha)
        & \text{if $\dim_{\mathbb{F}_q}\pi_1(L)=2$}.
  \end{cases}
\end{equation}
Here $\alpha\in \mathbb{F}_{q^6}^*$ and $b_0\in \mathbb{F}_{q^6}$ are determined by $\pi_2=\alpha\pi_1^q+b_0\pi_1$ on $L$ in the second case. The next lemma explains how one extra coordinate over $\mathbb{F}_{q^6}$ distinguishes the labels in the lift.

\begin{Lemma}\label{digit_selector}
On a plane $P$ with pair $(c,A)$ consider the maps
\begin{equation}\label{eq:digitmaps}
 g=a\pi_1+b\pi_2+A\pi_1^q,\qquad a,b\in \mathbb{F}_{q^6},\quad\Tr_{\mathbb{F}_{q^6}/\mathbb{F}_q}(b)=c.
\end{equation}
For $L\le P$ in $\E(\mathbb{F}_{q^6}^{\,2})$ their restrictions give once each map $u\pi_1+v\pi_2:L\to \mathbb{F}_{q^6}$ with $u,v\in \mathbb{F}_{q^6}$ for which $\Tr_{\mathbb{F}_{q^6}/\mathbb{F}_q}(v)$ is the label in~\eqref{eq:digit}.
\end{Lemma}
\begin{proof}
The space $\Hom_{\mathbb{F}_q}(L,\mathbb{F}_{q^6})$ has dimension two over $\mathbb{F}_{q^6}$. A relation over $\mathbb{F}_{q^6}$ between the restricted projections $\pi_1,\pi_2$ would put $L$ in a point over $\mathbb{F}_{q^6}$, contrary to $L\in\E(\mathbb{F}_{q^6}^{\,2})$. Thus they form a basis and every map on $L$ has unique coefficients $u,v$. If $\pi_1(L)=\mathbb{F}_q x$, then $\pi_1^q=x^{q-1}\pi_1$ on $L$, so $u=a+Ax^{q-1}$ and $v=b$. Otherwise $\pi_1^q=(\pi_2-b_0\pi_1)/\alpha$ on $L$, giving $u=a-Ab_0/\alpha$ and $v=b+A/\alpha$. In either case $u,v$ determine $a,b$ uniquely and the equation $\Tr_{\mathbb{F}_{q^6}/\mathbb{F}_q}(b)=c$ is equivalent to the required label condition.
\end{proof}

The replacements on the planes $sP_i$ must preserve the number of occurrences of each label. For pairwise complementary directions $U_\beta$ we shall choose cosets through a common nonzero vector. To avoid using a plane occurrence twice we need distinct labels at this vector. We first arrange that the trace terms vanish at every nonzero vector of a fixed line.

\begin{Lemma}\label{digit}
Let $q\ge7$. There are a one-dimensional $\mathbb{F}_{q^2}$-subspace $D_0$ of $\mathbb{F}_{q^6}$ and elements $A_z\in \mathbb{F}_{q^6}$ for $z\in \mathbb{F}_q$ such that, writing
\[
 \sigma_\alpha(z)=z+\Tr_{\mathbb{F}_{q^6}/\mathbb{F}_q}(A_z/\alpha),\qquad
 X=\{\alpha\in \mathbb{F}_{q^6}^*:\sigma_\alpha\text{ is a permutation of }\mathbb{F}_q\},
\]
we have $\sigma_\alpha=\mathrm{id}$ on $\mathbb{F}_q$ for $\alpha\in D_0\setminus\{0\}$, $|X|+1<q^3$ and
\[
 |X_1|\le q-2,\qquad X_1=\{\alpha\in X:\operatorname{N}_{\mathbb{F}_{q^6}/\mathbb{F}_{q^2}}(\alpha)=1\}.
\]
\end{Lemma}

\begin{proof}
We first choose linear forms $a_z:\mathbb{F}_q^4\to \mathbb{F}_q$ for $z\in \mathbb{F}_q$ so that $z\mapsto z+a_z(u)$ is a permutation for exactly six vectors $u=(u_1,u_2,u_3,t)$, including zero. We force $t=0$ and allow three elements to be permuted arbitrarily.

For $q\ge8$ choose a primitive element $\omega$ of $\mathbb{F}_q$ and put $S=\{0,1,\omega,\omega^3,\omega^5\}$. Fix every element outside $S$. Send $1,\omega$ to $1+t,\omega(1+t)$ and add $u_1,u_2,u_3$ to $0,\omega^3,\omega^5$ in this order. In a permutation the first two images are distinct members of $S$ and hence nonzero. Since $q-1\ge7$, the only $i\in\{0,1,3,5\}$ for which $i+1$ belongs to this set modulo $q-1$ is zero. Thus $1+t=1$.

For $q=7$ fix $6$, add $u_1,u_2,u_3$ to $0,1,2$ and send $3,4,5$ to $3+t,4+4t,5+3t$. For $t=1,2,6$ two of the last three images coincide. For $t=3,4,5$ one equals $6$. Again $t=0$. In both cases each of the $3!$ permutations of the remaining three elements gives a unique $u$.

Choose $a\in \mathbb{F}_{q^6}^*$ such that the number $e$ of elements of norm one over $\mathbb{F}_{q^2}$ in $a\mathbb{F}_{q^2}$ is zero if $3\nmid q$ and one otherwise. Indeed the norm is onto $\mathbb{F}_{q^2}^*$ and its values on $a\mathbb{F}_{q^2}^*$ are $\operatorname{N}_{\mathbb{F}_{q^6}/\mathbb{F}_{q^2}}(a)$ times the cubes in $\mathbb{F}_{q^2}^*$. When $3\nmid q$ we have $3\mid q^2-1$ and can choose the norm of $a$ to be a noncube. When $3\mid q$ cubing permutes $\mathbb{F}_{q^2}^*$.

Set $D_0=a^{-1}\mathbb{F}_{q^2}$. Compose the quotient map $\mathbb{F}_{q^6}\to \mathbb{F}_{q^6}/(a\mathbb{F}_{q^2})$ with a uniformly chosen $\mathbb{F}_q$-linear isomorphism $\mathbb{F}_{q^6}/(a\mathbb{F}_{q^2})\to \mathbb{F}_q^4$ and denote the resulting map by $\psi$. By nondegeneracy of the trace pairing there is an $A_z\in \mathbb{F}_{q^6}$ with $\Tr_{\mathbb{F}_{q^6}/\mathbb{F}_q}(A_z x)=a_z(\psi(x))$ for every $x\in \mathbb{F}_{q^6}$. Thus $\sigma_\alpha$ is the identity for $\alpha\in D_0\setminus\{0\}$. Since each parameter vector has $q^2$ preimages and inversion permutes $\mathbb{F}_{q^6}^*$, we have $|X|+1=6q^2<q^3$.

Inversion also permutes the $q^4+q^2+1$ elements of norm one. For each norm-one element $x$ outside $a\mathbb{F}_{q^2}$ the random vector $\psi(x)$ is uniform on $\mathbb{F}_q^4\setminus\{0\}$. Exactly five nonzero parameter vectors give permutations. Hence
\[
                 \mathbb E|X_1|=e+5\frac{q^4+q^2+1-e}{q^4-1}<q-1.
\]
Indeed $5(q^2+2)/(q^4-1)<1$ for $q\ge7$ and $e=1$ is possible only for $q\ge9$ in this range. Some choice of the isomorphism therefore gives $|X_1|\le q-2$.
\end{proof}

\begin{Lemma}\label{packets}
For $q\ge7$ there is a multiset of planes covering only the lines of $\E(\mathbb{F}_{q^6}^{\,2})$, with each label in~\eqref{eq:digit} occurring exactly $q^3$ times at each such line. For every $t\in \mathbb{F}_{q^6}^*$ the plane $T_t=t\{(x,x^q):x\in \mathbb{F}_{q^3}\}$ has an occurrence with pair $(c,0)$ for some $c\in \mathbb{F}_q$. For $T_1$ we may take $(0,0)$.
\end{Lemma}
\begin{proof}
Put $\delta_*=\delta(\mathbb{F}_{q^3})$ and fix a bijection $\tau:(\mathbb{F}_{q^2}^*/\mathbb{F}_q^*)\setminus\{\delta_*\}\to \mathbb{F}_q$. Use Lemma~\ref{digit}. For each $\alpha\in \mathbb{F}_{q^6}^*$ and $j\in \mathbb{F}_q$ omit one determinant class by the following rule.
\begin{enumerate}
\item If $\alpha\notin X$, choose $h_\alpha\in \mathbb{F}_q\setminus \sigma_\alpha(\mathbb{F}_q)$ and omit $\tau^{-1}(j-h_\alpha)$.
\item If $\alpha\in X$, omit $\delta_*$, except that for $\alpha\in X_1$ and $j=0$ omit $\tau^{-1}(0)$.
\end{enumerate}
For every plane $P$ independent over $\mathbb{F}_{q^2}$ outside the omitted class take the first family of Section~\ref{shear} with coefficient $\alpha$ and pair $(j,0)$. By Lemma~\ref{weight} this gives index $q^3$ for each label on lines whose first projection belongs to $\E(\mathbb{F}_{q^6})$.

We next apply the replacements described after Lemma~\ref{baer}. Fix representatives $\beta$ of $q$ distinct classes in $\mathbb{F}_{q^2}^*/\mathbb{F}_q^*$ and index them by $e_\beta\in \mathbb{F}_q$. For each $i$ choose $\varphi_i:\mathbb{F}_{q^6}^*/\mathbb{F}_{q^2}^*\to \mathbb{F}_q$ nonconstant on every set
\[
\{xu^{-1}\mathbb{F}_{q^2}^*:u\in W_i\setminus\{0\}\},\qquad x\in \mathbb{F}_{q^6}^*,\quad W_i\text{ a line of }P_i .
\]
Each set has $q+1$ elements by independence over $\mathbb{F}_{q^2}$. Choose the values of $\varphi_i$ independently and uniformly in $\mathbb{F}_q$. For each such set the probability of a constant value is $q^{-q}$. There are $q^2+q+1$ choices for $W_i$ and at most $q^4+q^2+1$ for $x\mathbb{F}_{q^2}^*$. The probability of failure is therefore at most $(q^2+q+1)(q^4+q^2+1)q^{-q}<1$ for $q\ge7$.

For $P=sP_i$ set $c_\beta=e_\beta+\varphi_i(s\mathbb{F}_{q^2}^*)$. Give the second family used for $\beta$ the pair $(c_\beta,A'_\beta)$, where $A'_\beta=0$ if $\delta(P)=\delta_*$ and $A'_\beta=A_{c_\beta-\tau(\delta(P))}$ otherwise. At coefficient $\alpha$ the label to be replaced is
\[
 j_\beta(\alpha)=c_\beta+\Tr_{\mathbb{F}_{q^6}/\mathbb{F}_q}(A'_\beta/\alpha).
\]
We choose a coset $\mathcal C_\beta$ of $U_\beta$ for each $\beta$ so that every requested copy is available and no copy is used twice.

If $\delta(P)=\delta_*$, for each $\beta$ take any coset avoiding $X\cup\{0\}$. There are $q^3$ cosets and $|X|+1<q^3$. The class $\delta_*$ is retained outside $X$ and the labels $c_\beta$ are distinct.

Suppose $\delta(P)\ne\delta_*$ and write $\ell=\tau(\delta(P))$. The planes $U_\beta$ are pairwise complementary. Indeed $P$ is spanned over $\mathbb{F}_q$ by an $\mathbb{F}_{q^2}$-basis of $\mathbb{F}_{q^6}$, so $P\cap bP=0$ for $b\in \mathbb{F}_{q^2}\setminus \mathbb{F}_q$. The same observation shows that each $U_\beta$ meets $D_0$ in at most one point. Choose a point $R$ of $D_0$ lying in none of the $q$ planes $U_\beta$. For $\alpha\in X_1$ there is a unique $\beta$ with $j_\beta(\alpha)=0$, since
\[
                  j_\beta(\alpha)=\ell+\sigma_\alpha(c_\beta-\ell).
\]
For this $\beta$ forbid the elements of $R\cap(\alpha+U_\beta)$, at most one element. As $|X_1|\le q-2$, some $y\in R\setminus\{0\}$ remains. Take $\mathcal C_\beta=y+U_\beta$ for all $\beta$.

These cosets avoid zero and any two meet only in $y$. At $y$ the labels are the distinct $c_\beta$. For $\alpha\in \mathcal C_\beta\setminus X$ we have $j_\beta(\alpha)-\ell\ne h_\alpha$, so $P$ is available. For $\alpha\in \mathcal C_\beta\cap X$ the omitted class is $\delta_*$ unless $\alpha\in X_1$ and $j_\beta(\alpha)=0$, which our choice of $y$ excludes. This proves both requirements. Performing the replacements preserves all label counts on lines projecting onto members of $\E(\mathbb{F}_{q^6})$.

No plane $t\mathbb{F}_{q^3}$ was used for a replacement. Its coefficient in $T_t$ is $\alpha=t^{1-q}$. Multiplication by $t$ on $\mathbb{F}_{q^6}$ over $\mathbb{F}_{q^2}$ has determinant $\operatorname{N}_{\mathbb{F}_{q^6}/\mathbb{F}_{q^2}}(t)$. Hence $\delta(t\mathbb{F}_{q^3})=\delta_*$ precisely when $\operatorname{N}_{\mathbb{F}_{q^6}/\mathbb{F}_{q^2}}(\alpha)=1$. For $\alpha\notin X$ at most one label omits $\delta(t\mathbb{F}_{q^3})$. For $\alpha\in X$ the label zero retains it if $\alpha\in X_1$ and every nonzero label retains it otherwise. In particular $T_1$ has pair $(0,0)$.

Finally fix $\langle x\rangle_{\mathbb{F}_q}$, $D\in\mathscr S_2$ and $j\in \mathbb{F}_q$. For each of the $q+1$ choices of $s$ counted after Lemma~\ref{baer} exactly one $\beta$ gives $c_\beta=j$. Each contributes $q$ cosets at $p=\beta c_i\Delta(W_i)$. If all $q+1$ choices gave the same $p$, then $\beta$ would be fixed and $\varphi_i(s\mathbb{F}_{q^2}^*)=j-e_\beta$ would be constant on the forbidden set. Thus no $p$ receives more than $q^2$ cosets. Replacing $x$ by $ax$ with $a\in\mathbb{F}_{q^2}^*$ multiplies each $s$ by $a$ modulo $\mathbb{F}_q^*$ and leaves $\varphi_i(s\mathbb{F}_{q^2}^*)$ unchanged. The counts therefore depend only on $x\mathbb{F}_{q^2}$. As in Lemma~\ref{lowindex2}, on $W=x\mathbb{F}_{q^2}$ distribute $q$ copies of each nonzero coset of $U$ in $Y_U$ to bring the counts to $q^2$ at every $p$, assigning the pair $(j,0)$ to the corresponding planes. The remaining demand in $D$ is $(q+1)q^2-q(q+1)=q(q^2-1)$, exactly the number of cosets counted with multiplicity. This supplies index $q^3$ at label $j$ both for the vertical lines and for the lines projecting onto $x\mathbb{F}_{q^2}$.
\end{proof}

\subsection{A lifting criterion and the case \texorpdfstring{$q\ge5$}{q at least five}}\label{sec:specialeq}

For $q=3,4,5$ take the multiset of Lemma~\ref{lowindex2} and label each incidence zero. For $q\ge7$ take the labelled multiset of Lemma~\ref{packets}. With $\nu$ and $H_1$ as in Section~\ref{sec:lineextension}, each line of $\E(\mathbb{F}_{q^6}^{\,2})$ occurs $q^\nu$ times with each allowed label.

For $q=3,4,5$ retain the decomposition of $H$ from Section~\ref{sec:lineextension}. For $q\ge7$ split off a summand for the label and write $H=H_1\oplus \mathbb{F}_{q^6}\oplus \mathbb{F}_q^s$. In this case $3(q^2+q+1)\equiv3\pmod6$, so $s=h-3(q^2+q+1)-6$ is nonnegative and even. It cannot equal two since $3(q^2+q+1)+8\equiv5\pmod6$. Whenever $s>0$ we therefore have $s\ge3$ and use the maps $u\rho+w\rho^q$ of Section~\ref{sec:lineextension}. The component in $\mathbb{F}_{q^6}$, when present, uses the maps in~\eqref{eq:digitmaps}. By Lemma~\ref{digit_selector} the restriction to a line determines its label and extends uniquely on every occurrence with that label.

Lemmas~\ref{lowindex2} and~\ref{packets} give an occurrence of each plane
\[
 T_t=\{(x,t^{1-q}x^q):x\in t\mathbb{F}_{q^3}\}.
\]
Distinguish one such occurrence for each $t$. In Lemma~\ref{packets} use a pair $(c,0)$, taking $(0,0)$ for $t=1$. Assign the indices $i_{L,c}(T)$ as in Section~\ref{sec:lineextension}, giving each distinguished occurrence index zero on all its lines.

Identify $T_t$ with $Z$ via $tf$. For $h\ne25$ index the coordinate rows by the lines of $Z$. For each line $L\le T_t$ and each allowed label $c$, assign to $(L,c)$ the coordinate row indexed by $(tf)^{-1}L$. The assigned rows form a basis on every occurrence of $T_t$. A plane different from all the $T_t$ contains at most one assigned line, since two such lines would meet in a point and span one of the $T_t$. Choose the remaining rows as in Section~\ref{sec:lineextension}.

For $h=25$ we first work in the scaled coordinates of Section~\ref{sec:lineextension}, assuming that the unscaled row at each line is common to all its occurrences. We verify this assumption in Section~\ref{sec:row25}. In every case we use the supplementary equation of Lemma~\ref{lem:rowlift} on the occurrences that are not distinguished. Since distinct $T_t$ have no common line, we may choose the injections $p_L$ separately on their lines and use the same $p_L$ on every occurrence containing $L$.

\begin{Lemma}\label{lem:prescribedcriterion}
Let $q\ge3$ and assume the row conditions of Lemma~\ref{lem:rowlift}. Suppose that for some fixed linear injection $J:Z\to H_1$ each distinguished occurrence admits a supplementary homogeneous linear equation with the following properties.
\begin{enumerate}[label=\textup{(\roman*)},itemsep=0pt,topsep=3pt]
\item For every line $L$ of $Z$, each linear map $L\to H_1$ satisfying~\eqref{rselect} at $L$ extends uniquely to a solution of the row equations and the supplementary equation.
\item All maps $JM$ with $M\in\M$ are solutions.
\item The solutions contain an $\mathbb{F}_q$-space of maps $B:Z\to H_1$ such that for each $0\ne z\in Z$ the values $B(z)$ represent the cosets of $J(z^\perp)$ in $H_1$ exactly once.
\end{enumerate}
Then the multiset lifts to an external cover as in Proposition~\ref{externalexist}.
\end{Lemma}
\begin{proof}
Fix $L\in\E(\mathbb{F}_{q^6}^{\,2})$ and a linear map $L\to H$. Its component in $\mathbb{F}_{q^6}$ determines the label by Lemma~\ref{digit_selector} when $q\ge7$. Otherwise the only label is zero. Equation~\eqref{rselect} selects one occurrence containing $L$. The $H_1$-component extends uniquely by \textup{(i)} on a distinguished occurrence and by Lemma~\ref{lem:rowlift} on any other occurrence. The remaining components extend uniquely by the choices above. The restriction map in~\eqref{eq:restriction} is therefore bijective.

On the distinguished occurrence of $T_t$ the right hand sides of~\eqref{rselect} are zero. By linearity, \textup{(ii)} and \textup{(iii)} give all the solutions $B+JM$ required in the $H_1$-component.

When the $\mathbb{F}_{q^6}$ summand is present, fix $b$ with $\Tr_{\mathbb{F}_{q^6}/\mathbb{F}_q}(b)=c$ in~\eqref{eq:digitmaps} and vary $a$ over $\mathbb{F}_{q^6}$, choosing $b=0$ for $t=1$. The first coordinate of $tf(z)$ is nonzero at each $z\ne0$, so the values fill $\mathbb{F}_{q^6}$ once. If $s>0$, take $w=0$ and vary $u$ in $u\rho$. This gives each value in the remaining summand once. Taking the product with the coset representatives in $H_1$ gives $q^{h-2}$ maps on each $T_t$. Index them by $\lambda\in \mathbb{F}_q^{h-2}$, with the zero map at $\lambda=0$ for $t=1$. A change of coordinates on $H$ carries $J$ to $j$. At each nonzero $z$ the coset determines $\lambda$. For a fixed $\lambda$, two distinct matrices $M$ give distinct maps since $j$ is injective. The maps give distinct planes since projection onto $T_t$ is bijective on each plane, and different $t$ give different projections.
\end{proof}

To verify condition \textup{(i)} we use the following form of the row equations. For each line $L$ of $Z$ fix a linear form $\ell_L$ with kernel $L$. For a linear form $\ell$ on $Z$ we also write $\ell$ for its coefficient column, so $\ell(z)=\ell^{\tr}z$. Since $i_{L,c}(T_t)=0$ on the distinguished occurrence, equation~\eqref{rselect} says that $g_L|_L$ is a scalar multiple of $p_L$. For any fixed linear extension $p$ of $p_L$ to $Z$ we can therefore write $g_L=a_Lp+b_L\ell_L$ uniquely with $a_L,b_L\in \mathbb{F}_{q^\nu}$. By the proof of Lemma~\ref{lem:rowlift}, once the restriction to $L$ and the other row equations are imposed, the possible changes in $b_L$ range over $\mathbb{F}_{q^\nu}$ for $h\ne25$ and over $\mathbb{F}_3$ for $h=25$. For $h=27$ the last coordinate $g_*:Z\to\mathbb{F}_3$ may also change by a multiple of $\ell_L$ over $\mathbb{F}_3$.

\noindent\phantomsection\label{sec:cubic}\emph{The case $q\ge5$.}
Here $H_1=\mathbb{F}_{q^3}^{q^2+q+1}$. We first construct the coset representatives in a quotient of $H_1$ isomorphic to $\mathbb{F}_{q^3}^3$. Rows $1$ to $7$ lift these maps to $H_1$, and row $8$ enforces the supplementary equation.

\begin{Lemma}\label{tinyb}
Let $\varphi:Z\to \mathbb{F}_{q^3}$ be an $\mathbb{F}_q$-linear isomorphism and put $J_0(z)=(\varphi(z),0,0)$. There is a $7$-dimensional $\mathbb{F}_q$-space of linear maps $B:Z\to \mathbb{F}_{q^3}^3$ such that for each $z\ne0$ the values $B(z)$ represent the cosets of $J_0(z^\perp)$ exactly once.
\end{Lemma}
\begin{proof}
Write $\varphi_i=\varphi(e_i)$ and let $\beta_1,\beta_2,\beta_3$ be the basis of $\mathbb{F}_{q^3}$ dual to $\varphi_1,\varphi_2,\varphi_3$ with respect to the trace form. For $z=(z_1,z_2,z_3)^{\tr}$ put $w=\sum_i\beta_i z_i$, $x=w^q$ and $y=w^{q^2}$. Then $\Tr_{\mathbb{F}_{q^3}/\mathbb{F}_q}(\varphi_i w)=z_i$ for each $i$. Thus for $u\in Z$ we have $\Tr_{\mathbb{F}_{q^3}/\mathbb{F}_q}(w\varphi(u))=z^{\tr}u$. In particular $J_0(z^\perp)$ consists of the triples $(a,0,0)$ with $\Tr_{\mathbb{F}_{q^3}/\mathbb{F}_q}(wa)=0$.

For $1\le i\le3$ put $u_i=\Tr_{\mathbb{F}_{q^3}/\mathbb{F}_q}(\varphi_i xy)$. If $z\ne0$ then $xy\ne0$, so the three $u_i$ do not all vanish by the nondegeneracy of the trace form. Choose $\vartheta$ of degree four over $\mathbb{F}_q$ and put
\[
 Q=\operatorname{N}_{\mathbb{F}_{q^4}/\mathbb{F}_q}(u_1+\vartheta u_2+\vartheta^2u_3).
\]
Since $1,\vartheta,\vartheta^2$ are independent over $\mathbb{F}_q$, we have $Q\ne0$ at each $z\ne0$. We claim that for suitable $c_1,\ldots,c_5\in \mathbb{F}_{q^3}$,
\[
 Q=\Tr_{\mathbb{F}_{q^3}/\mathbb{F}_q}\big(c_1x^3y^2w^3+c_2x^4yw^3+c_3x^2y^2w^4+c_4x^4w^4+c_5x^4y^3w\big).
\]
To see this, expand the norm as a homogeneous quartic over $\mathbb{F}_q$ in $u_1,u_2,u_3$ and substitute $u_i=\varphi_i xy+\varphi_i^q yw+\varphi_i^{q^2}wx$. Regard $x,y,w$ for the moment as indeterminates. Each monomial has total degree eight and each exponent is at most four. The five displayed monomials represent the five orbits of such monomials under cyclic permutation of $x,y,w$. Each orbit has length three. Raising the coefficients to the $q$th power and replacing $(x,y,w)$ by $(y,w,x)$ fixes each $u_i$ and hence the quartic. Thus the coefficients in each orbit are $c_i,c_i^q,c_i^{q^2}$ in cyclic order. On evaluation we have $x^q=y$, $y^q=w$ and $w^q=x$, proving the claim.

For $\ell\in \mathbb{F}_q$ and $a,b\in \mathbb{F}_{q^3}$ define
\[
 W=c_1\ell+c_2a+c_3a^{q^2}+c_4b^q+c_5b^{q^2},\qquad
 B(z)=(xW,ya-x\ell,xb-ya^{q^2}).
\]
These maps are $\mathbb{F}_q$-linear in $z$ and depend $\mathbb{F}_q$-linearly on $(\ell,a,b)$. Suppose $B(z)\in J_0(z^\perp)$ for some $z\ne0$. The last two entries give $a=\ell x/y$ and $b=\ell yw/x^2$. Substituting these values gives
\[
 x^3y^2w^3W=\ell\big(c_1x^3y^2w^3+c_2x^4yw^3+c_3x^2y^2w^4+c_4x^4w^4+c_5x^4y^3w\big).
\]
Since $xyw=\operatorname{N}_{\mathbb{F}_{q^3}/\mathbb{F}_q}(w)\in \mathbb{F}_q^*$, taking traces gives $(xyw)^2\Tr_{\mathbb{F}_{q^3}/\mathbb{F}_q}(wxW)=\ell Q$. The trace on the left is zero and $Q\ne0$. Thus $\ell=0$ and hence $a=b=0$. The $q^7$ parameter triples therefore give distinct cosets at each $z\ne0$. As $J_0(z^\perp)$ has dimension two over $\mathbb{F}_q$, these are all the cosets in $\mathbb{F}_{q^3}^3$.
\end{proof}

\begin{Lemma}\label{lem:cubicprescription}
For $q\ge5$ the maps $p_L$ and the supplementary equation can be chosen so that \textup{(i)}--\textup{(iii)} of Lemma~\ref{lem:prescribedcriterion} hold with the same $J$ and the same space of coset representatives on every distinguished occurrence.
\end{Lemma}
\begin{proof}
Write the lines of $Z$ as $L_i=\ker\ell_i$ in an order for which $\ell_i(z)=z_i$ for $1\le i\le3$. Choose an $\mathbb{F}_q$-linear isomorphism $p:Z\to \mathbb{F}_{q^3}$ and put $\mathbf p=(p_1,p_2,p_3)^{\tr}$ with $p_i=p(e_i)$. Take $p_{L_i}=p|_{L_i}$ and write $g_i=g_{L_i}$. The row equations and the supplementary equation are
\begin{equation}\label{eq:cubicrows}
 g_i=a_i p+b_i\ell_i\quad(a_i,b_i\in \mathbb{F}_{q^3}),\qquad \sum_{i=1}^{q^2+q+1} \omega_i b_i=0,
\end{equation}
where $\omega_1=\omega_2=1$, $\omega_3=-(p_1+p_2)/p_3$ and $\omega_i=1$ for $i\ge4$. All weights are nonzero since the $p_i$ form a basis of $\mathbb{F}_{q^3}$ over $\mathbb{F}_q$. Thus the supplementary equation determines the remaining coefficient at every line.

Define $J:Z\to \mathbb{F}_{q^3}^{q^2+q+1}$ by $J(z)_i=p_i(\mathbf p\times z)_i$ for $1\le i\le3$ and zeros elsewhere. For $Mz=\mathbf t\times z$ the vector triple product identity gives
\[
 J(Mz)_i=p_i\big(t_i p(z)-p(\mathbf t)z_i\big)\qquad(1\le i\le3).
\]
Thus $JM$ satisfies the row equations. Its supplementary sum is $-p(\mathbf t)\sum_{i=1}^3 \omega_i p_i=0$ by the choice of $\omega_3$.

Consider the $\mathbb{F}_{q^3}$-linear surjection $\Phi:\mathbb{F}_{q^3}^{q^2+q+1}\to \mathbb{F}_{q^3}^3$ given by
\[
 \Phi(u)=\left(\sum_{i=1}^3 p_i^{q-1}u_i,\ u_4+u_5,\ u_6+u_7\right).
\]
Then $\Phi J(z)=(\varphi(z),0,0)$ with $\varphi(z)=(\mathbf p^q\times\mathbf p)^{\tr}z$, where the power is taken entrywise. We show that $\varphi$ is an isomorphism. For $z\ne0$ take a basis $u,v$ of $z^\perp$. Then $u\times v$ is a nonzero $\mathbb{F}_q$-multiple of $z$. If $\varphi(z)=0$, we obtain
\[
 0=(\mathbf p^q\times\mathbf p)^{\tr}(u\times v)=p(u)^qp(v)-p(v)^qp(u).
\]
This would give $p(u)/p(v)\in \mathbb{F}_q$, contradicting the injectivity of $p$. In particular $J$ is injective, and $\Phi$ maps $J(Z)$ isomorphically onto $\mathbb{F}_{q^3}\oplus0\oplus0$ over $\mathbb{F}_q$.

We now lift an arbitrary linear map $B:Z\to \mathbb{F}_{q^3}^3$ to a solution $g_B$ of~\eqref{eq:cubicrows} such that $\Phi g_B=B$. For $i\ne j$ the forms $p,\ell_i,\ell_j$ form a basis of $\Hom_{\mathbb{F}_q}(Z,\mathbb{F}_{q^3})$ over $\mathbb{F}_{q^3}$. Indeed the two lines meet in a point on which $p$ does not vanish. Thus every form is the sum of a form in $\langle p,\ell_i\rangle_{\mathbb{F}_{q^3}}$ and one in $\langle p,\ell_j\rangle_{\mathbb{F}_{q^3}}$. Use rows $1,2$ for the first component of $B$, dividing by the corresponding nonzero weights $p_i^{q-1}$ in $\Phi$. Use rows $4,5$ for the second component and rows $6,7$ for the third. Set $g_3=0$. The eighth row does not enter $\Phi$, so we may take
\[
 g_8=-\Big(\sum_{i=1}^7\omega_i b_i\Big)\ell_8
\]
and set the remaining rows to zero. All choices can be made linearly in $B$ by decomposing each component in the indicated basis and assigning its $p$ term to the first row of the pair.

Let $\B_0$ consist of the maps $g_B+pu$ with $B$ as in Lemma~\ref{tinyb} for this $\varphi$ and $u\in\ker\Phi$. The term $pu$ leaves all $b_i$ unchanged. The dimension of $\B_0$ over $\mathbb{F}_q$ is $7+3(q^2+q-2)=3(q^2+q+1)-2$ since applying $\Phi$ recovers $B$ and $p$ is nonzero. Fix $z\ne0$ and a coset $v+J(z^\perp)$ in $\mathbb{F}_{q^3}^{q^2+q+1}$. Its image under $\Phi$ determines a unique $B$ by Lemma~\ref{tinyb}. There is a unique $v'$ in this coset with $\Phi(v')=B(z)$ since $\Phi$ is injective on $J(Z)$. Now $u=(v'-g_B(z))/p(z)$ is the unique element of $\ker\Phi$ giving the desired coset. The choices in the coordinates of $Z$ are independent of $t$.
\end{proof}

\subsection{Prescribed lifts for \texorpdfstring{$q=3,4$}{q = 3, 4}}\label{sec:quad}

For $q=3,4$ we have $\nu=2$ and $\dim H_1=2(q^2+q+1)+e$, where $e=-1$ for $h=25$, $e=1$ for $h=27$ and $e=0$ for $q=4$. We work in the row coordinates of a single distinguished occurrence. When $h=25$ the sum of the thirteen coordinates must lie in $\mathbb{F}_3$.

\begin{Lemma}\label{lem:quadraticprescription}
For $q=3,4$ the maps $p_L$ and a supplementary equation can be chosen to satisfy \textup{(i)}--\textup{(iii)} of Lemma~\ref{lem:prescribedcriterion} in these coordinates. The first three coordinates of $J$ sum to zero and all other coordinates of $J$ vanish.
\end{Lemma}
\begin{proof}
Number the lines of $Z$ as $L_i=\ker\ell_i$ and write $g_i=g_{L_i}$. We first construct the coset representatives on the first four rows, including the last $\mathbb{F}_q$-coordinate when $h=27$. We then complete the remaining rows.

Let $H_*\le H_1$ consist of the vectors with all $\mathbb{F}_{q^2}$-coordinates after the first four zero. For $e=-1$ the first four entries must sum to an element of $\mathbb{F}_q$. For $e=1$ we include the last $\mathbb{F}_q$-coordinate in $H_*$. Thus $\dim H_*=8+e$. For $q=3$ choose $\omega\in \mathbb{F}_{q^2}$ with $\omega^2=-1$. For $q=4$ choose $\eta\in \mathbb{F}_q$ with $\eta^2=\eta+1$ and $\omega\in \mathbb{F}_{q^2}$ with $\omega^2=\omega+\eta$. Set $\mathbf p=(p_1,p_2,p_3)^{\tr}=(1,\omega,1+\omega)^{\tr}$ and $p(z)=\mathbf p^{\tr}z$. Use $\ell_i(z)=z_i$ for $1\le i\le3$ and $\ell_4(z)=z_1+z_2+c z_3$ with $c=1$ for $q=3$ and $c=\eta$ for $q=4$. The kernel of $p$ is spanned by $(-1,-1,1)^{\tr}$, which lies on none of the four lines. Hence we may use $p_L=p|_L$ on these lines, giving the rows $g_i=a_i p+b_i\ell_i$ with $a_i,b_i\in \mathbb{F}_{q^2}$.

Use $J(z)_i=p_i(\mathbf p\times z)_i$ for $i\le3$ and zeros elsewhere as in Section~\ref{sec:cubic}. The sum of its entries is zero since $\mathbf p^{\tr}(\mathbf p\times z)=0$, so $J$ takes values in $H_*$. It is injective since all $p_i$ are nonzero and $\mathbf p$ is not proportional to an $\mathbb{F}_q$-vector.

Put $v=b_1+b_2-b_3$ and write $w=[w]_0+\omega[w]_1$ with $[w]_0,[w]_1\in \mathbb{F}_q$ for $w\in \mathbb{F}_{q^2}$. For $e=0$ the supplementary equation on the first four rows is $v-b_4+a_4=0$. For $e=-1$ impose $[v-b_4+a_4]_0=0$ in addition to the condition that the sum of the rows takes values in $\mathbb{F}_q$. Since each coefficient of $b_i$ is $1$ or $-1$, the equation determines the remaining freedom in $\mathbb{F}_{q^2}$ for $e=0$ and in $\mathbb{F}_q$ for $e=-1$.

For $e=1$ write $x=[v]_0$ and $y=[v]_1$ and require the coefficient column of the final form $g_*:Z\to \mathbb{F}_q$ to equal
\[
 (x,y,-x-y)^{\tr}+(0,[b_4]_0,[b_4]_1+[a_4]_0)^{\tr}.
\]
For $i\le3$ the variation in $b_i$ maps $\mathbb{F}_{q^2}$ bijectively onto the $2$-subspace of $\mathbb{F}_q^3$ with coordinate sum zero. For $i=4$ it maps $\mathbb{F}_{q^2}$ bijectively onto the $2$-subspace with first coordinate zero. In each case the coefficient column of $\ell_i$ lies outside this $2$-subspace. Since the variation in $g_*$ is an $\mathbb{F}_q$-multiple of $\ell_i$, the displayed equation determines both remaining parameters. For $JM$ with $Mz=\mathbf t\times z$ we have $b_i=-p_i p(\mathbf t)$ for $i\le3$ and $a_4=b_4=0$. Thus $v=0$ since $p_3=p_1+p_2$. All three choices of supplementary equation admit the maps $JM$.

We specify the other maps into $H_*$ by the following strings. Each consecutive pair of digits $a,b$ represents $a+b\omega$, using $2,3$ for $\eta,\eta+1$ when $q=4$. The eight entries of each string give $a_1,\ldots,a_4,b_1,\ldots,b_4$ in order. For $e=1$ the displayed equation determines $g_*$. Take the $\mathbb{F}_q$-span of the $6+e$ maps in the corresponding part of the table.
\[
\begin{array}{c|ccc}
(q,e)&\multicolumn{3}{c}{\text{Coefficients}}\\\midrule
(3,-1)&\mathtt{2112021020112221}&\mathtt{0211120221000221}&\mathtt{0011020200111201}\\
&\mathtt{1110011011000120}&\mathtt{1222100212012121}\\
(4,0)&\mathtt{1133031031131022}&\mathtt{0210202003310210}&\mathtt{2323210202022022}\\
&\mathtt{1332303110133301}&\mathtt{0311132001133200}&\mathtt{2031202323333300}\\
(3,1)&\mathtt{0110221221000020}&\mathtt{2010100102000121}&\mathtt{0101202100110210}\\
&\mathtt{2002001020011110}&\mathtt{0100022012022120}&\mathtt{2102000001111112}\\
&\mathtt{0121111122122000}\\
\end{array}
\]
Substitution verifies the supplementary equations. For $e=-1$ one also checks on $e_1,e_2,e_3$ that the sums of the four entries lie in $\mathbb{F}_q$. For each $z\in\mathcal Z$ evaluate the listed maps and append the three vectors $J(e_i\times z)$, $1\le i\le3$. Expand the entries in the basis $1,\omega$ of $\mathbb{F}_{q^2}$ over $\mathbb{F}_q$. For $e=-1$ record the first three entries and the sum of all four, which determine the fourth. For $e=1$ append the value $g_*(z)$. The resulting vectors have rank $8+e$ over $\mathbb{F}_q$ in each of the $13+21+13$ tests (see~\cite{zenodo}). The last three vectors span $J(z^\perp)$, which has dimension two. The listed maps therefore give a basis modulo $J(z^\perp)$ at each $z\in\mathcal Z$ and hence at every $z\ne0$ by scaling.

\smallskip
\noindent\emph{The remaining rows for $e=-1,0$.}
There are nine further rows for $q=3$ and seventeen for $q=4$. Partition them into pairs and one triple. For each group choose an $\mathbb{F}_q$-linear surjection $\chi:Z\to \mathbb{F}_{q^2}$ whose kernel $\mathbb{F}_q o$ lies off all its lines. Such a point exists since three lines contain at most $3q+1<q^2+q+1$ points. Number the forms locally in each group and choose $\epsilon\in \mathbb{F}_{q^2}$ as specified below. For each pair and each triple use the following matrices applied to arbitrary columns of parameters over $\mathbb{F}_{q^2}$.
\[
 \begin{pmatrix}\chi&\ell_1\\ \epsilon\ell_2&\chi^q\end{pmatrix},
 \qquad
 \begin{pmatrix}\chi&\ell_1&0\\0&\chi&\ell_2\\ \epsilon\ell_3&0&\chi^q\end{pmatrix}.
\]
For each row take $p_L$ to be the diagonal entry restricted to the corresponding line. This restriction is injective by the choice of $o$. The only off-diagonal term in each row is a multiple of its defining form, so the row equations hold.

For a pair choose $\epsilon\in \mathbb{F}_{q^2}\setminus \mathbb{F}_q$. A zero of the determinant would imply $\chi(z)^{q+1}=\epsilon\ell_1(z)\ell_2(z)$. Since the left side lies in $\mathbb{F}_q$, both sides would vanish, which is impossible for $z\ne0$ since $\ell_1(o)\ell_2(o)\ne0$.

For a triple take $u$ on the first line off the second. The function $t\mapsto\prod_{i=1}^3\ell_i(u+to)$ on $\mathbb{F}_q$ has a zero at $t=0$ and another at $t=-\ell_2(u)/\ell_2(o)\ne0$. Thus it misses some $b\in \mathbb{F}_q^*$. Take $\epsilon=-\chi(u)^{q+2}/b$. A zero of the determinant at $z\ne0$ would give
\[
 \chi(z)^{q+2}=\chi(u)^{q+2}\prod_{i=1}^3\ell_i(z)/b.
\]
Neither side can vanish since all $\ell_i(o)$ are nonzero. Dividing $\big(\chi(z)/\chi(u)\big)^{q+2}\in \mathbb{F}_q^*$ by the norm of $\chi(z)/\chi(u)$ gives $\chi(z)/\chi(u)\in \mathbb{F}_q^*$. Rescale $z$ by $\chi(u)/\chi(z)$ so that $\chi(z)=\chi(u)$. The determinant still vanishes since the matrix entries are $\mathbb{F}_q$-linear in $z$. Now $z=u+to$ for some $t\in \mathbb{F}_q$, contrary to the choice of $b$. Hence both matrices are invertible at every $z\ne0$.

Return to the original numbering and write the new rows as $g_i=a_i\chi_i+b_i\ell_i$ with $\chi_i$ the diagonal form. Replace $v-b_4+a_4$ in the supplementary equation by $v-b_4+a_4+\sum_{i>4}b_i$. Each new coefficient is one, so the equation still determines the remaining freedom at every line. The equations on maps supported in $H_*$ are unchanged.

For each choice of the new rows we give an $\mathbb{F}_q$-linear correction in the first four rows. When $e=-1$, write $\sum_{i>4}g_i(z)=\sum_{i=1}^3 u_i z_i$ with $u_i\in \mathbb{F}_{q^2}$. Starting with zero in the first four rows, put $-u_i z_i$ in row $i$ for $1\le i\le3$ to make the total row sum zero. We may now add an $\mathbb{F}_q$-multiple of $(z_1,z_2,z_3,-\ell_4(z))$ to these four rows. This does not change their sum since $\ell_4(z)=z_1+z_2+z_3$. It changes the left hand side of the supplementary equation by twice the multiplier. Since $q=3$, a unique choice gives zero. When $e=0$ there is no row sum condition. A multiple of $z_1$ in the first row suffices to satisfy the equation over $\mathbb{F}_{q^2}$.

Add to these corrected maps the space of maps into $H_*$ from the table. Given a coset of $J(z^\perp)$ at $z\ne0$, the entries after the first four are fixed since $J(Z)\le H_*$. The invertible matrices determine their parameters uniquely. Subtract the corrected map with these parameters. The resulting coset lies in $H_*$ and determines a unique linear combination of the maps from the table. This gives the required representatives in $H_1$.

\smallskip
\noindent\emph{The nine remaining rows for $h=27$.}
Here $H_1=H_*\oplus \mathbb{F}_{3^2}^9$. We construct two families of maps on the last nine rows. The first supplies the coset representatives. The second will allow several embeddings to use the same projected planes.

Group the rows in triples indexed by $g\in \mathbb{F}_3$. Take the form $\chi_g$ with coefficient column $(\omega,1,g)^{\tr}$. The following array gives the three line forms $\ell_{gi}$, $1\le i\le3$, in each triple and the corresponding constants $c_{gi}$. A string $abc$ denotes the form $az_1+bz_2+cz_3$.
\[
\begin{array}{c|ccc|ccc}
g&\ell_{g1}&\ell_{g2}&\ell_{g3}&c_{g1}&c_{g2}&c_{g3}\\ \midrule
0&011&021&101&-1&\omega&-1\\
1&201&112&212&1&1&\omega\\
2&110&210&122&1&\omega&-\omega
\end{array}
\]
These nine forms together with the first four define all thirteen lines. Put $o_g=(0,-g,1)^{\tr}$. Since $\ker \chi_g=\mathbb{F}_3 o_g$ and $\ell_{gi}(o_g)=1$, we take $p_L=\chi_g|_L$ on each line $L=\ker\ell_{gi}$ of the triple. Put $D_g(b)=\Tr_{\mathbb{F}_{3^2}/\mathbb{F}_3}(b\chi_g)$ for $b\in \mathbb{F}_{3^2}$, taking the trace entrywise. Write $b_{gi}$ for the coefficient of $\ell_{gi}$ in row $(g,i)$. Add $\sum_{g,i}D_g(b_{gi})$ to the prescribed coefficient column of $g_*$ in the equation for the first four rows. The map $D_g$ is injective since $1,\omega$ are a basis and the trace form is nondegenerate. Its image is $o_g^\perp$ since $\chi_g(o_g)=0$. Since $\ell_{gi}(o_g)=1$, the coefficient column of $\ell_{gi}$ lies outside this $2$-subspace. As for the first four rows, the supplementary equation therefore determines the remaining freedom at every new line.

Put $h_{gi}=\ell_{gi}+c_{gi}\chi_g$ and $d_{gi}=\chi_g\times\ell_{gi}$, identifying forms with their coefficient columns. Use the following two linear families of maps from $Z$ to $\mathbb{F}_{3^2}^9$, with parameters $a_{gi},b_g,x_{gi},y_g\in \mathbb{F}_{3^2}$. Write $x=(x_{gi})_{g,i}$ and $y=(y_g)_g$.
\begin{align*}
 &\big(a_{gi} h_{gi}(z)+b_g \chi_g(z)\big)_{g,i},\qquad
       \sum_i a_{gi}\text{ independent of }g,\quad \sum_g b_g=0,\\*
 &\big(x_{gi} d_{gi}(z)+y_g h_{gi}(z)\big)_{g,i},\qquad
       \sum_i x_{gi}=0\text{ for each }g,\quad y\in \mathbb{F}_{3^2}^3 .
\end{align*}
At each $z\ne0$ both families take every value in $\mathbb{F}_{3^2}^9$ once. To verify this, use in the first family the common sum, the first two $a_{gi}$ of each triple and $b_0,b_1$ as independent coordinates. In the second use the first two $x_{gi}$ of each triple and $y_0,y_1,y_2$. As $z$ ranges over $\mathcal Z$, all $26$ evaluation matrices in these coordinates have rank nine over $\mathbb{F}_{3^2}$ (see~\cite{zenodo}).

In the first family the coefficient of $\ell_{gi}$ is $a_{gi}$. Its contribution to the supplementary equation, summed over the nine rows, is
\[
 \Tr_{\mathbb{F}_{3^2}/\mathbb{F}_3}\Big(\sum_g \chi_g\sum_i a_{gi}\Big)=0
\]
since $\sum_g \chi_g=0$ and the sums $\sum_i a_{gi}$ are equal. Thus we may take the direct product of the seven-dimensional space from the table and the first family. At $z\ne0$ the nine final entries determine the parameters of the first family and the coset in $H_*$ determines the seven remaining parameters. This gives the required coset representatives for $h=27$.
\end{proof}

For $h=27$ we record a further property of the second family in the proof of Lemma~\ref{lem:quadraticprescription}. Write $J_x(z)=(x_{gi}d_{gi}(z))_{g,i}$ for the part of the second family with $y=0$. If $Mz=\mathbf t\times z$, then
\[
 (J_x(Mz))_{gi}=x_{gi}\big(\chi_g(\mathbf t)\ell_{gi}(z)-\ell_{gi}(\mathbf t)\chi_g(z)\big).
\]
Hence $J_xM$ satisfies the homogeneous row equations. Its supplementary contribution vanishes because $\sum_i x_{gi}=0$ for every $g$. Thus the maps $(J,J_x)M$ also satisfy all the equations.

\subsection{Proof of Proposition~\ref{externalexist}}\label{sec:row25}

It remains to choose the common rows for $(q,h)=(3,25)$ and to construct the binary cover. In the first case the rows in Lemma~\ref{lem:quadraticprescription} are scaled separately on each occurrence. To apply Lemma~\ref{lem:prescribedcriterion} we must realize $J$ by a single injection into $H$ before scaling.

\Needspace{8\baselineskip}
\begin{Lemma}\label{lem:commonrows}
Let $(q,h)=(3,25)$. For the multiset of Lemma~\ref{lowindex2} one can choose a basis of $Z$ and assign a row to each $L\in\E(\mathbb{F}_{3^6}^{\,2})$ so that the row is common to all occurrences containing $L$ and the following conditions hold.
\begin{enumerate}[label=\textup{(\roman*)},itemsep=0pt,topsep=3pt]
\item On each occurrence the scaled rows identify $H$ with $\{y\in\mathbb{F}_{3^2}^{13}:\sum_i y_i\in\mathbb{F}_3\}$.
\item There is a single linear injection $Z\to H$ whose scaled coordinates on every distinguished occurrence are those of $J$ in Lemma~\ref{lem:quadraticprescription}.
\end{enumerate}
\end{Lemma}
\begin{proof}

Use the primitive element $\xi$ of Lemma~\ref{lowindex} and take $\omega=\xi^{182}$ in the proof of Lemma~\ref{lem:quadraticprescription}, so $\omega^2=-1$. For $L\in\E(\mathbb{F}_{3^6}^{\,2})$ with basis $(x_1,x_2),(y_1,y_2)$ put $D_L=\mathbb{F}_3(x_1y_2-x_2y_1)$. For $0\ne \zeta\in D_L$ use the initial row $(y,a)\mapsto \mathbf v(\zeta)y+a$ defined just before Lemma~\ref{lem:ternaryrows}. We use the rank and relation test in that lemma. For a plane of the first family with first projection $P$ and coefficient $\alpha$ the determinants of its lines are the points of $\alpha\Delta(P)$. The initial rows pass the test by the computation on $\mathbb{F}_{3^6}$ and invariance under common scaling.

For a plane in the second family~\eqref{eq:shearplanes} with vertical point $p=\mathbb{F}_3 p_1$ write $W=\langle x,y\rangle_{\mathbb{F}_3}$ and take $\Delta_0=xy^3-x^3y$. The determinants of the three pairs of basis vectors obtained from $x,y$ and $(0,p_1)$ span
\[
 \langle p_1W,\alpha_0\Delta_0\rangle_{\mathbb{F}_3}=\Delta_0\langle U_p(W),\alpha_0\rangle_{\mathbb{F}_3} .
\]
This space has dimension three because $\alpha_0\notin U_p(W)$. The thirteen line determinants are exactly its thirteen points. Indeed the determinant is alternating and bilinear, so in the basis of the three pairwise determinants the coordinates of a line determinant are the signed minors of a basis of the line. These coordinates give a normal to the line and thus separate all thirteen lines.

If $W\le s\mathbb{F}_{3^3}$, the translates in Lemma~\ref{lowindex2} lie in a plane of $\mathscr S_3$ containing $U_p(W)$. The determinant space is therefore also a plane of $\mathscr S_3$, whose rows satisfy the test of Lemma~\ref{lem:ternaryrows}. If $W\in\mathscr S_2$, use the matching $Y_U=U+\xi U$ for $U=U_p(W)$ in Section~\ref{shear}. For $U=u\mathbb{F}_{3^2}$ a representative of a nonzero coset of $U$ in $Y_U$ has the form $u(b+c\xi)$ with $b,c\in \mathbb{F}_{3^2}$ and $c\ne0$. The determinant space is then $\Delta_0 uc(\mathbb{F}_{3^2}+\mathbb{F}_3\xi)$. For the thirteen points of $\mathbb{F}_{3^2}+\mathbb{F}_3\xi$ the rows again sum to zero and have rank twelve.

We now modify the rows on the lines of the prescribed planes $T_t$.
By the change of basis preceding Section~\ref{shear} we may take
\[
 f(z)=(x,x^3),\qquad x=z_1+\xi^{28}z_2+\xi^{56}z_3 .
\]
Indeed $\xi^{28}$ has order $26$ and generates $\mathbb{F}_{3^3}$ over $\mathbb{F}_3$. Order the thirteen lines of $Z$ by their normalized defining forms, with the first four as in Section~\ref{sec:quad} and the others in increasing lexicographic order. Write $W_i$ for the image of the $i$th line under $z\mapsto x$.

Write $t\mathbb{F}_3^*=\xi^s \mathbb{F}_3^*$ with $0\le s<364$. Number the entries in the table of replacement rows in~\cite{zenodo} from $0$ to $181$. For the lines of $T_t$ use the rows $\mathbf v_i y+\kappa_i a$ given by entry $s\bmod182$. Each entry consists of thirteen consecutive strings of thirteen digits. The first twelve digits give $\mathbf v_i$ and the last gives $\kappa_i$, encoding $u+v\omega$ by $u+3v$ for $u,v\in \mathbb{F}_3$. The following two checks suffice.

\begin{enumerate}
\item The thirteen new rows pass the rank and relation test. The first two entries of $\mathbf v_i$ are $(1,0)$ for $i=1$, $(0,1)$ for $i=2$, $(-1,-1)$ for $i=3$ and $(0,0)$ otherwise. In the normalized relation $c_1=c_2=c_3=1$. Thus for any $(u_1,u_2)\in \mathbb{F}_{3^2}^2$ the vector with first two entries $u_1,u_2$ in $y$ and zeros elsewhere gives the scaled coordinates $(u_1,u_2,-u_1-u_2,0,\ldots,0)$. Since the three nonzero coordinate forms of $J$ sum to zero, placing its first two rows in the first two positions of $y$ realizes the same $J$ for every $t$.
\item For each $i$ take every plane $P$ of the multiset on $\mathbb{F}_{3^6}$ from Lemma~\ref{lowindex} that contains $tW_i$. Form the set of points
\[
 \{t^{-2}\Delta(L):L\le P,\ \dim L=2\}.
\]
In the corresponding initial rows replace only the row at $t^2\Delta(W_i)$ by the new row $i$. Each resulting set of thirteen rows passes the same test.
\end{enumerate}

To see that the second check covers all remaining cases, recall that a plane different from all $T_t$ has at most one replaced row. If it is in the first family and contains the specified line, its coefficient must be $t^{-2}$ by interpolation on $tW_i$. This gives the indicated set since $t^{-2}\Delta(tW_i)=t^2\Delta(W_i)$. If it is in the second family then $W=tW_i\le t\mathbb{F}_{3^3}$. Its determinant space belongs to $\mathscr S_3$ and contains the point $t^2\Delta(W_i)$, so it is $t^2 \mathbb{F}_{3^3}$. This is the set already tested with $P=t\mathbb{F}_{3^3}$ since $\Delta(\mathbb{F}_{3^3})=\mathbb{F}_{3^3}$.

Multiplication by $\xi^{182}=(\xi^2)^{91}$ preserves the multiset on $\mathbb{F}_{3^6}$ in Lemma~\ref{lowindex}. It scales the displayed determinant set by $\xi^{364}\in \mathbb{F}_3^*$, so the tests repeat after $182$ entries. In each of the $182$ cases the number of distinct sets per line is seven for even $s$ and six for odd $s$. The initial rows, the $182$ full replacements and the $91\cdot13(7+6)=15\,379$ single replacements all pass the rank and relation test.
\end{proof}

\noindent\phantomsection\label{sec:binlift}We now treat $q=2$. Write $H_1=Z\oplus\mathbb{F}_2^4$ and put $J(z)=(z,0)$. We use the binary lifting equations of Lemma~\ref{lem:binarylift}.

\begin{Lemma}\label{lem:binaryprescription}
There exist a linear injection $f_0:Z\to\mathbb{F}_{2^6}^{\,2}$ with prescribable image and a multiset of planes of index two in $\mathbb{F}_{2^6}^{\,2}$ satisfying the hypotheses of Lemma~\ref{lem:binarylift}. For each $t\in\mathbb{F}_{2^6}^*$ the multiset contains $tf_0(Z)$ with a distinguished occurrence on which the solutions in the coordinates $tf_0$ include all maps
\[
 B_{\lambda'}+JM,\qquad \lambda'\in\mathbb{F}_2^5,\quad M\in\M .
\]
Here $B_0=0$ and for each $0\ne z\in Z$ the values $B_{\lambda'}(z)$ represent the cosets of $J(z^\perp)$ in $H_1$ exactly once.
\end{Lemma}
\begin{proof}
Use the encoding of $\mathbb{F}_{2^6}$ from Section~\ref{sec:projected} and encode $(x,y)$ as $x+64y$. Develop the $33$ triples given in~\cite{zenodo} by $(x,y)\mapsto c(ax+by,y)$ for $a\in \mathbb{F}_{2^3}^*$, $b\in \mathbb{F}_{2^6}$ and $c\in \mathbb{F}_{2^6}^*$. Retain each distinct image once. The resulting $786\,240$ planes cover each line of $\E(\mathbb{F}_{2^6}^{\,2})$ twice and no other line.

Encode columns of $H_1$ by seven bits with the first coordinate least significant. Let $f_0:Z\to \mathbb{F}_{2^6}^{\,2}$ have columns $66,946,1438$. They correspond under an $\mathbb{F}_{2^6}$-linear change of coordinates to $(x,x^2)$ for $x=1,25,15$ in $\mathbb{F}_{2^3}$ in that order. All $63$ planes $tf_0(Z)$ with $t\in \mathbb{F}_{2^6}^*$ occur and are disjoint off zero. Choose index zero on all their lines. In the coordinates $tf_0$ the homogeneous equations, including $T_B$, vanish on the three maps $JM$ for a basis of $\M$ and on the five maps $Z\to H_1$ with column triples
\[
 (1,8,16),\ (8,16,32),\ (16,32,64),\ (32,64,20),\ (64,18,40).
\]
At every $z\ne0$ the values of these five maps give a basis modulo $J(z^\perp)$. Write $B_{\lambda'}:Z\to H_1$ for their linear combination with coefficient vector $\lambda'\in \mathbb{F}_2^5$.

To verify the covering property, we count incidences on the $43\,680$ line orbits of $\E(\mathbb{F}_{2^6}^{\,2})$ under $\mathbb{F}_{2^6}^*$. The action is free on the lines and planes in use. Indeed a scalar stabilizing one of them must send each nonzero vector to itself, since any two distinct nonzero vectors there are independent over $\mathbb{F}_{2^6}$. For each line orbit take the covectors specified in~\cite{zenodo} on a representative. Use the prescribed replacements on the seven orbits containing the lines of $f_0(Z)$. Put $\phi_{cL}(cx)=\phi_L(x)$ for $c\in\mathbb{F}_{2^6}^*$. This transport preserves the equations for the supplementary form. On the distinguished planes use the transported form. For the $12\,480$ plane orbit representatives the six covectors in Lemma~\ref{lem:binarylift} are independent in all $12\,480\cdot7=87\,360$ cases. For each representative $B$ the seven equations for $T_B$ have a common solution, with the eight additional vanishing conditions imposed when $B=f_0(Z)$.
\end{proof}

\begin{proof}[Proof of Proposition~\ref{externalexist}]
For $q\ge3$ use the multiset of Lemma~\ref{lowindex2} if $q\le5$ and that of Lemma~\ref{packets} if $q\ge7$. For $q\ge5$ apply Lemma~\ref{lem:cubicprescription}. For $q=3,4$ use Lemma~\ref{lem:quadraticprescription}, with the rows of Lemma~\ref{lem:commonrows} when $h=25$. In all cases a single injection $J$ works on every distinguished occurrence. Lemma~\ref{lem:prescribedcriterion} now gives the required cover.

For $q=2$ take the multiset in Lemma~\ref{lem:binaryprescription} and write $H=H_1\oplus\mathbb{F}_{2^{h-7}}$. Lemma~\ref{lem:binarylift} gives a unique occurrence and a unique extension of the $H_1$-component for each prescribed restriction.

For the last component take all rows in $p^\perp$ as in Section~\ref{sec:lineextension}, using the basis induced by $tf_0$ on each distinguished occurrence. Each restriction extends uniquely in this component, so~\eqref{eq:restriction} gives an external cover.

Choose $w\in p^\perp$ with $wz\ne0$ for every $0\ne z\in Z$. Such a row exists since each nonzero $z$ excludes only a one-dimensional $\mathbb{F}_{2^{h-7}}$-subspace of $p^\perp$ and $7<2^{h-7}$. Write $\lambda=(\lambda',\zeta)$ under a fixed $\mathbb{F}_2$-linear identification of $\mathbb{F}_2^{h-2}$ with $\mathbb{F}_2^5\oplus\mathbb{F}_{2^{h-7}}$. For each $t$ the maps $z\mapsto (B_{\lambda'}(z),\zeta wz)$ give the required $2^{h-2}$ offsets, with the zero map at $\lambda=0$. At each $z\ne0$ the first component modulo $J(z^\perp)$ determines $\lambda'$ and the second determines $\zeta$. By Lemma~\ref{lem:binaryprescription} adding $(JM,0)$ gives a lift for every $M\in\M$. The coset property and injectivity of $J$ distinguish these lifts on each $tf_0(Z)$, and different $t$ give different projections.

Finally take $\mathsf S\in\GL(2,\mathbb{F}_{2^6})$ and $\mathsf P\in\GL(3,\mathbb{F}_2)$ with $\mathsf S f_0=f\mathsf P$. Extend the map $(J(z),0)\mapsto j\mathsf P^{-\tr}z$ to a linear automorphism of $H$. The change of basis preceding Section~\ref{shear} gives~\eqref{prescription} for $j,f$ and preserves the zero offset.
\end{proof}

For each two-dimensional $\mathbb{F}_{q^6}$-subspace $S$ of $Y$ we may apply Proposition~\ref{externalexist} on $H\oplus S$. Since each line $L$ of Type I determines $S=S(L)$ uniquely, the covers $\B_S$ forming $\B_1$ can be chosen independently for distinct $S$. For a single pair $(j,f)$ with $f(Z)$ prescribable, the planes in~\eqref{prescription} with $t=1$ give the family required in Lemma~\ref{criterion}\textup{(ii)}. In the next section we choose disjoint families of prescribed planes in a single $\B_S$ for several pairs with the same support.

\section{Construction of incomplete \texorpdfstring{$q$}{q}-Steiner triple systems}\label{sec:color}\label{sec:single}

In this section, we construct an $S(2,3,h+6d;h)_q$ for $(h,m)\in\{(h_1,m_1),(h_3,m_3)\}$ and each integer $d$ with $m\le d<2m$. We construct spreads from colored flags and arrange for the trades to use disjoint families of planes from a single external cover whenever several pairs $(j,f)$ have the same support. By omitting selected exchanges, we also obtain multisets of planes with prescribed line multiplicities in $H$ for the construction of the initial systems.

Take $H=\mathbb{F}_q^h$ and consider pairs of linear injections $j:Z\to H$ and $f:Z\to\mathbb{F}_{q^{6d}}$. For $\B_4$ in~\eqref{initial} we must choose a spread $\SSS_p$ of $A_p$ for each point $\mathbb{F}_q p$ of $\mathbb{F}_{q^{6d}}$. The pairs must give every line of $\SSS_p$ exactly once as $j(z^\perp)$ with $\mathbb{F}_q f(z)=\mathbb{F}_q p$.

We use the bounds
\begin{equation}\label{hbound}
6m\ge h+11,\qquad h\le 6(q^2+q+1)+12.
\end{equation}
For $q=2,3,4,5,7,8$, the pairs $(6m_1-h_1,6m_3-h_3)$ are $(17,15)$, $(29,27)$, $(29,39)$, $(11,15)$, $(11,21)$ and $(23,27)$. Since $w_i\equiv h_i\pmod6$, it follows from~\eqref{eq:h} that $w_i-h_i-12m_i\in\{0,6\}$. For $q\ge7$ we have $3(q^2+q+1)+6\le h\le3(q^2+q+1)+17$. Hence $6m-h\ge(10(q^2+q+1)-6-3h)/2\ge(q^2+q-56)/2$, which suffices for $q\ge9$. In particular $6m\ge h+24+4(q^2+q+1)/q$ for $q\ge23$.

\subsection{Spreads from colored flags}\label{sec:flags}\label{layers}

Set $h_0=4\lfloor(h-1)/4\rfloor$. Fix an $h_0$-subspace $A_0$ in $H$. Unless $(q,h)=(3,27)$ or $(2,15)$, we have $h_0=h-1$ and take $A_p=A_0$ for all $p\ne0$. In the two exceptional cases $h_0=h-3$. We shall choose $A_p$ containing $A_0$ and extend each spread of $A_0$ used at $p$ to a spread of $A_p$. We color the points of $\mathbb{F}_{q^{6d}}$ and assign to each color a spread of $A_0$. Since $(q+1)(q^2+q+1)$ divides $(q^6-1)/(q-1)$, the cyclic group $\mathbb{F}_{q^{6d}}^*/\mathbb{F}_q^*$ has a subgroup $G$ of index $(q+1)(q^2+q+1)$. Put
\[
 \Gamma=(\mathbb{F}_{q^{6d}}^*/\mathbb{F}_q^*)/G,\qquad \gamma:\mathbb{F}_{q^{6d}}^*\longrightarrow\Gamma,\quad x\longmapsto (x\mathbb{F}_q^*)G.
\]
Assign the color $\gamma(x)$ to $\mathbb{F}_q x$. The group $G$ acts regularly on each color class.

A flag in a $4$-space consists of a line $U$ and a plane $T$ with $U\le T$. Fix an isomorphism $j:Z\to T$ for each plane $T$. Its lines are $j(z^\perp)$ for $z\in\mathcal Z$. There are $P=\prod_{j=0}^{q^2+q}(|\Gamma|-j)$ ordered lists of this length with distinct colors.

\Needspace{7\baselineskip}
\begin{Lemma}\label{spreads}
On a fixed $4$-space one can color the flags so that each plane $T$ gives a list of the form
\[
        \big(i_z,j(z^\perp)\big)_{z\in\mathcal Z},
        \qquad i_z\in\Gamma,\quad j:Z\longrightarrow T\ \text{an isomorphism}.
\]
For each color $i\in\Gamma$ the lines paired with it in all the lists form a spread without repetition. A uniformly random permutation of the colors makes the ordered color vector of each fixed $T$ uniform on the $P$ vectors with distinct entries.
\end{Lemma}
\begin{proof}
Choose a $1$-parallelism of $\PG(3,q)$~\cite{den}. Split the colors into $q^2+q+1$ sets of size $q+1$, one per spread. At a line $U$, assign the colors of its spread bijectively to the $q+1$ planes through $U$. This gives every color once on every line of its spread. The lines of a plane are in distinct spreads since any two intersect. The $q^2+q+1$ entries for that plane therefore have distinct colors. Now apply a common permutation of the colors to all flags of the $4$-subspace. Under the uniform choice of this permutation each ordered vector with distinct colors occurs with probability $1/P$.
\end{proof}

Write $A_0$ as an ordered direct sum of $4$-subspaces. For $n=0,4,\ldots,h_0-4$ let $Y_n$ be the sum of the first $n/4$ summands and $W$ the next summand. The \emph{ordinary layer} indexed by $n$ consists of the points represented by $(y,x,0)$ with $y\in Y_n$ and $0\ne x\in W$. These layers partition the points of $A_0$. For each $n$ choose a decomposition of $Y_n$ into two subspaces, the first denoted by $V_n$ and the second of dimension $\delta_n=n-\dim V_n$. For $q\ge5$ and $n\ge20$ take $V_n=\mathbb{F}_{q^3}^5$. In all other cases with $q\ge3$ take $V_n=0$. For $q=2$ the entries in the table give the pairs $(\dim V_n,\delta_n)$.
\[
\begin{array}{c|ccc}
  n&0&4&8\\\hline
 h=13 &(0,0)&(0,4)&(3,5)\\
 h=15 &(0,0)&(0,4)&(8,0)
\end{array}
\]
If $\delta_n>0$, then $\delta_n\ge4$. In this case take the second summand to be $\mathbb{F}_{q^{\delta_n}}$ and fix a linear injection $\rho:W\to\mathbb{F}_{q^{\delta_n}}$. A zero summand contributes no coordinate and no free parameter.

For $V_n=\mathbb{F}_{q^3}^5$ we need an evaluation map that is bijective at every nonzero vector of $Z$. Put
\[
 U_\Sigma=\{\alpha\in \mathbb{F}_{q^3}^5:\textstyle\sum_{i=1}^5\alpha_i=0\}.
\]
Use the isomorphism $p$ and its coefficient column $\mathbf p$ from the proof of Lemma~\ref{lem:cubicprescription}. Since $q^2+q+1\ge31$, we can select five rows after the first eight in~\eqref{eq:cubicrows}. Denote their defining forms locally by $\ell_1,\ldots,\ell_5$. For $\alpha\in U_\Sigma$ define $L_\alpha:Z\to \mathbb{F}_{q^3}^5$ by
\[
 L_\alpha(z)_i=\alpha_i(\mathbf p\times\ell_i)^{\tr}z .
\]
For $z\ne0$ the factor $(\mathbf p\times\ell_i)^{\tr}z$ vanishes precisely when $\mathbb{F}_q z=\mathbb{F}_q\ell_i$. Indeed the coordinates of $\mathbf p$ are independent over $\mathbb{F}_q$, so $\mathbf p^{\tr}(\ell_i\times z)=0$ implies $\ell_i\times z=0$. At most one coordinate of $\alpha$ is lost at $z$, and the zero sum determines that coordinate. Consequently $\{L_\alpha(z):\alpha\in U_\Sigma\}$ is a hyperplane of $\mathbb{F}_{q^3}^5$ over $\mathbb{F}_{q^3}$. There are at most $q^2+q+1<q^3$ such hyperplanes, one per point of $Z$. Choose $e\in \mathbb{F}_{q^3}^5$ outside their union and put
\[
            \Psi(z)(\alpha,\beta)=L_\alpha(z)+\beta p(z)e,\qquad \beta\in \mathbb{F}_{q^3} .
\]
The map $\Psi(z)$ is $\mathbb{F}_{q^3}$-linear in $(\alpha,\beta)$ and depends linearly on $z$ over $\mathbb{F}_q$. For $z\ne0$, the choice of $e$ and $p(z)\ne0$ give a bijection from $U_\Sigma\oplus \mathbb{F}_{q^3}$ onto $\mathbb{F}_{q^3}^5$.

For $q=2$ the only nonzero first summand occurs at $n=8$. Use coordinates in $\mathbb{F}_{2^3}$ for $h=13$ and in $\mathbb{F}_{2^8}$ for $h=15$. Choose a linear injection $p$ from $Z$ into this coordinate field. In the first component use $\alpha p(z)$ with $\alpha$ ranging over the same field. For every $z\ne0$, multiplication by $p(z)$ is bijective. There is no parameter $\beta$ in this case.

For each $u'\in\mathbb{F}_{q^{\delta_n}}$ when $\delta_n>0$, choose a coloring from Lemma~\ref{spreads} on $W$. If $\delta_n=0$ choose a single coloring. Use the same isomorphism $j_T:Z\to T$ for a given plane $T\le W$ in every coloring. For a fixed $T$ and $u=(\alpha,\beta,u')$ use the embedding
\begin{equation}\label{eq:js}
 j_u(z)=j_{\alpha,\beta,u'}(z)=
   \big(\Psi(z)(\alpha,\beta),\,u'\rho(j_Tz),\,j_Tz,\,0\big).
\end{equation}
For $q=2$ and $n=8$ replace the first component by $\alpha p(z)$. We omit all zero summands and their parameters. When all three parameters are absent put $u=0$. Each flag $j_T(z^\perp)\le T$ gives its color to every corresponding line $j_u(z^\perp)$.

\begin{Lemma}\label{lem:layerspread}
For each $i\in\Gamma$ the lines $j_u(z^\perp)$ of color $i$ in~\eqref{eq:js}, taken over all ordinary layers, form a spread of $A_0$ without repetition.
\end{Lemma}
\begin{proof}
Let $\mathbb{F}_q(v,a,x,0)$ be a point in layer $n$. If $\delta_n>0$, the coordinates determine $u'=a/\rho(x)$. By Lemma~\ref{spreads} the color $i$ determines a unique line through $\mathbb{F}_q x$ in $W$ and a unique plane $T$ to which this line is assigned. There is a unique $z\in\mathcal Z$ for which the line is $j_T(z^\perp)$. Since $0\ne j_T^{-1}x\in z^\perp$, the equation $\Psi(j_T^{-1}x)(\alpha,\beta)=v$ determines $(\alpha,\beta)$ when $V_n=\mathbb{F}_{q^3}^5$. For $q=2$ and $n=8$ the equation $\alpha p(j_T^{-1}x)=v$ determines $\alpha$. If $V_n=0$ there is no further choice. Scaling the representative leaves all parameters unchanged. Every point of $j_u(z^\perp)$ lies in layer $n$, so no other layer contributes a line through the given point.
\end{proof}

\subsection{Simultaneous lifts on a common support}\label{sec:simcubic}

For each ordinary layer fix $T,\beta,u'$ in~\eqref{eq:js} and let $\alpha$ vary. The resulting embeddings $j_u$ form one family. If $\alpha$ is absent the family consists of a single embedding. When $A_0$ has codimension two in $A_p$, the lines covering the points of $A_p$ outside $A_0$ form the \emph{additional layer}. We describe the embeddings for this layer in the two exceptional cases.

For $(q,h)=(3,27)$ use $H=H_*\oplus\mathbb{F}_{3^2}^9$ and the maps $J,J_x,h_{gi}$ of Section~\ref{sec:quad}. Here $J:Z\to H_*$ denotes the nonzero component of the injection into $H_1$ and $J_x$ takes values in $\mathbb{F}_{3^2}^9$. Since $\dim H_*=9$ and $\dim J(Z)=3$, we may choose coordinates with $H_*=J(Z)\oplus \mathbb{F}_{3^6}$ and $A_0=\mathbb{F}_{3^6}\oplus \mathbb{F}_{3^2}^9$. Fix a linear injection $\rho_*:Z\to \mathbb{F}_{3^6}$. For $\tau\in \mathbb{F}_{3^6}$ and $y\in \mathbb{F}_{3^2}^3$ take the embeddings
\[
 z\longmapsto \big(J(z)+\tau\rho_*(z),\ J_x(z)+(y_g h_{gi}(z))_{g,i}\big),
               \qquad x\in \mathbb{F}_{3^2}^{3\times3},\quad \textstyle\sum_i x_{gi}=0\ (g\in \mathbb{F}_3).
\]
Fixing $\tau,y$ and varying $x$ gives one family of $3^{12}$ embeddings. As $\tau,y,x$ run through all their values, the images of $z_0^\perp$ for a fixed $z_0\in\mathcal Z$ partition the points of $A_0\oplus J(z_0^\perp)$ outside $A_0$. To see this, fix a nonzero $z\in z_0^\perp$. The values at $z$ fill $J(z)+A_0$ exactly once. The first component determines $\tau$, and the second family on nine rows in Section~\ref{sec:quad} gives a unique pair $(x,y)$ for every choice of the last component.

For $(q,h)=(2,15)$ write $H=Z\oplus\mathbb{F}_{2^4}\oplus\mathbb{F}_{2^8}$ with $A_0=\mathbb{F}_{2^4}\oplus\mathbb{F}_{2^8}$. Fix linear injections $b:Z\to\mathbb{F}_{2^4}$ and $p_0:Z\to\mathbb{F}_{2^8}$. For each $\tau\in\mathbb{F}_{2^4}$ take the family
\[
            y\longmapsto(y,\tau b(y),\alpha p_0(y)),
                           \qquad \alpha\in \mathbb{F}_{2^8}.
\]
For $z_0\in\mathcal Z$ the images of $z_0^\perp$ over all $\tau,\alpha$ partition the points of $z_0^\perp\oplus A_0$ outside $A_0$. Indeed the nonzero first component $y\in z_0^\perp$ determines $\tau$ and $\alpha$ from the other two components. We may choose $p_0$ separately for each $\tau$.

\begin{Lemma}\label{lem:simultaneous}
Let $S$ be a two-dimensional $\mathbb{F}_{q^6}$-space and let $f:Z\to S$ be a linear injection with prescribable image. Fix one of the families of embeddings $j:Z\to H$ described above and an embedding $j_*$ in this family. Let $t$ run through representatives of $\mathbb{F}_{q^6}^*/\mathbb{F}_q^*$ including~$1$.

There is an external cover on $H\oplus S$ containing the planes in~\eqref{prescription} for every $j$ in the family, with $b_{t,\lambda}$ replaced by $b_{j,t,\lambda}$. For each $j$ and $t$ the offsets $b_{j,t,\lambda}$ satisfy the coset condition of Proposition~\ref{externalexist}. All these planes are distinct as $j,t,\lambda,M$ vary. We may take $b_{j_*,1,0}=0$.
\end{Lemma}
\begin{proof}
For a single embedding the assertion follows from Proposition~\ref{externalexist}. Suppose first that $q\ge3$. On each distinguished occurrence of $tf(Z)$ we shall use a common space of coset representatives for all the embeddings and then translate the families of lifts to make them disjoint.

In an ordinary layer with $V_n=\mathbb{F}_{q^3}^5$ use the five rows and the maps $L_\alpha,\Psi$ of Section~\ref{layers}. For fixed $\beta,u'$ the terms $\beta p(z)e$ and $u'\rho(j_Tz)$ are linear functions of $j_Tz$. Subtract them from the corresponding components by a change of coordinates on $H$. Identify $j_T$ with $J$ in the proof of Lemma~\ref{lem:cubicprescription} and $V_n$ with the five selected rows. The two images are disjoint, so this identification extends to all of $H$. In these coordinates the embeddings are $J_\alpha=J+L_\alpha$. For $Mz=\mathbf t\times z$ we have
\[
          L_\alpha(Mz)_i=\alpha_i\big(p(\mathbf t)\ell_i(z)-\ell_i(\mathbf t)p(z)\big).
\]
These rows satisfy the homogeneous line equations. Their contribution to the supplementary equation in~\eqref{eq:cubicrows} is $p(\mathbf t)\sum_i\alpha_i=0$, since the five weights are one. It follows that $J_\alpha M$ satisfies all the homogeneous equations. Also $\Phi J_\alpha=\Phi J$ since $\Phi$ uses only the first seven rows. In the proof of Lemma~\ref{lem:cubicprescription}, applying $\Phi$ still determines $B$ and $p(z)u$ with $u\in\ker\Phi$ still supplies the unique remaining choice. The same space $\B_0$ of maps giving the coset representatives works for every $\alpha$.

For $(q,h)=(3,27)$ fix $\tau,y$ in the additional layer and remove their two terms by subtracting a linear function of the $J(Z)$-component. This gives the $3^{12}$ embeddings $(J,J_x)$. By Section~\ref{sec:quad} the maps $(J,J_x)M$ with $M\in\M$ satisfy the homogeneous equations. For the coset representatives take the direct product of the seven-dimensional space of maps into $H_*$ and the first family on nine rows. To see that this common $25$-space works for each $x$, prescribe a coset modulo $(J,J_x)(z^\perp)$ at $z\ne0$. Its projection modulo $J(z^\perp)$ determines the seven parameters. There is then a unique vector of $z^\perp$ accounting for the difference in the first component, since $J$ is injective. After subtracting its image under $(J,J_x)$ the last nine entries are prescribed, and they determine a unique member of the first family.

We now choose the translations. Use $H_1$ and $\nu$ from Section~\ref{sec:lineextension} and put $a=\dim H_1$. In either case denote the common $(a-2)$-space of coset representatives by $\B_0$. Let $\mathcal L$ consist of the maps $Z\to H_1$ satisfying the homogeneous equations on the distinguished occurrence. By Lemmas~\ref{lem:cubicprescription} and~\ref{lem:quadraticprescription}, condition \textup{(i)} of Lemma~\ref{lem:prescribedcriterion} holds in both cases. Restriction to any line is a bijection from $\mathcal L$ to the maps on that line satisfying~\eqref{rselect} with right side zero. The left hand side of~\eqref{rselect} is onto $\mathbb{F}_{q^\nu}$ since the row is surjective and $p_L(x_L)\ne0$. Consequently $\dim_{\mathbb{F}_q}\mathcal L=2a-\nu$.

For an embedding $j$ write $\mathcal U_j=\{jM:M\in\M\}$. The maps required for $j$ form $\B_0+\mathcal U_j$ before translation. This sum is direct. Indeed, if a map in $\B_0$ equals $jM$, its value at any fixed nonzero $z$ lies in $j(z^\perp)$, forcing the map in $\B_0$ to be zero by the coset property. Then $M=0$. Choose a shift $s_j\in\mathcal L$ for each embedding, beginning with zero for the specified embedding. If the translated families for $j$ and an earlier $j'$ intersect, then
\[
              s_j\in s_{j'}+\B_0+\mathcal U_j+\mathcal U_{j'} .
\]
This excludes at most $q^{a-2+3+3}=q^{a+4}$ shifts per earlier embedding. In either case there are at most $q^{12}$ embeddings. Since $a\ge27$ and $\nu\le3$, we have
\[
                    q^{12}q^{a+4}<q^{2a-\nu}=|\mathcal L|.
\]
We can therefore choose the shifts successively. Adding $s_j$ translates the values at each $z$ by a fixed vector and preserves the coset property. The other summands of $H$ are unchanged. This argument applies on each distinguished scalar copy, and different copies project onto distinct planes. Taking the first shift to be zero for $j_*$ gives $b_{j_*,1,0}=0$ on the principal copy.

\phantomsection\label{bin:layers}Suppose now that $q=2$. We have $h_0=12$ for both $h=13$ and $h=15$. Use $H=H_1\oplus \mathbb{F}_{2^{h-7}}$ with $H_1=\mathbb{F}_2^7$ and take $J,B_{\lambda'}:Z\to H_1$ from Lemma~\ref{lem:binaryprescription}. Fix a row $p\in \mathbb{F}_{2^{h-7}}^3$ inducing an injection $z\mapsto pz$ on $Z$. For $\alpha\in \mathbb{F}_{2^{h-7}}$ put
\[
             J_\alpha(z)=(J(z),\alpha pz).
\]
Choose $w\in p^\perp$ inducing an injection on $Z$ as in the proof of Proposition~\ref{externalexist} and a row $s$ of $p^\perp$ outside $\bigcup_{M\in\M}(pM+\mathbb{F}_{2^{h-7}} w)$. Indeed $pMp^{\tr}=0$ and these eight cosets do not exhaust the two-dimensional $\mathbb{F}_{2^{h-7}}$-space $p^\perp$. Fix $\alpha_*\in \mathbb{F}_{2^{h-7}}$. For $\lambda=(\lambda',\zeta)\in \mathbb{F}_2^5\oplus \mathbb{F}_{2^{h-7}}$ and $M\in\M$ append to $B_{\lambda'}+JM$ the row
\begin{equation}\label{binrow}
            \zeta w+(\alpha-\alpha_*)s+\alpha pM.
\end{equation}
This satisfies the supplementary condition in $\mathbb{F}_{2^{h-7}}$. At a nonzero $z$ the first component modulo $J(z^\perp)$ recovers $\lambda'$. Subtracting the unique vector of $J_\alpha(z^\perp)$ with the required first component then determines $\zeta$ since $wz\ne0$. It follows that $\lambda$ parametrizes the cosets bijectively at every $z\ne0$. The offset vanishes for $\alpha=\alpha_*$ and $\lambda=0$. The entire map determines $\lambda',M$ in the first component. Its last row modulo $\mathbb{F}_{2^{h-7}} w$ determines $\alpha$, since $s+pM\notin \mathbb{F}_{2^{h-7}} w$, and then $\zeta$. This proves disjointness. Under the change of basis $\mathsf S f_0=f\mathsf P$ in the proof of Proposition~\ref{externalexist}, the embedding in the input coordinates of $f$ is $J_\alpha\mathsf P^{\tr}$, up to a common linear change on $H$. Given a prescribed row $p$ inducing an injection on $Z$, start with $p\mathsf P^{-\tr}$ in the last component and in the definition of its perpendicular space. This gives the desired row $p$ in the input coordinates of $f$.

Apply~\eqref{binrow} in layer $n=8$ of Section~\ref{layers}. For $h=13$ use the subfield $\mathbb{F}_{2^3}\subset\mathbb{F}_{2^6}$ for the values of $p$ and $\alpha$. For $h=15$ use all of $\mathbb{F}_{2^8}$. For fixed $T,u'$ the image at $\alpha=0$ meets $V_8$ only in zero. A change of coordinates on $H$ therefore carries this embedding to $J$ and the first summand $V_8$ into the last summand of $H$, with the indicated field coordinates. For the additional family with $h=15$ subtract $\tau b(y)$ from the second component and apply~\eqref{binrow} with $p_0$ in the last component. In both cases take $\alpha_*$ to be the parameter of $j_*$.
\end{proof}

\subsection{Color lists and inequivalent supports for the ordinary layers}\label{sec:distribution}

For fixed $n,u',T$ let $i_z$ be the color of the flag $j_T(z^\perp)\le T$ in Section~\ref{layers}. By Lemma~\ref{lem:simultaneous} we may use the same map $f$ for all $\alpha$ in~\eqref{eq:js} with $\beta$ fixed. For each tuple $(n,u',T,\beta)$ we therefore need a linear injection $f:Z\to\mathbb{F}_{q^{6d}}$ with prescribable image and $\gamma(f(z))=i_z$ for every $z\in\mathcal Z$. When $\beta$ is absent we need only one such map for $(n,u',T)$.

Two supports are equivalent if one is a nonzero scalar multiple of the other in $\mathbb{F}_{q^{6d}}$. We require inequivalent supports for distinct tuples $(n,u',T,\beta)$ even when the color lists coincide. For $(q,h)=(3,27)$ we reserve the support orbits for the additional layer before choosing those for the ordinary layers.

In the next lemma $\Gamma$ may be any quotient of $\mathbb{F}_{q^{6d}}^*/\mathbb{F}_q^*$ and $\gamma$ the corresponding color map. We can then apply the same estimate to the additional ternary layer. Put
\[
 Q_0=q^{6d}-q^{12},\qquad P_0=|\Gamma|^{q^2+q},\qquad B=(q^2+q-1)q^{3d}+q^{12}.
\]
Let $\Omega$ consist of the elements of $\mathbb{F}_{q^{6d}}$ of degree greater than two over $\mathbb{F}_{q^6}$. The excluded elements all lie in $\mathbb{F}_{q^{12}}$ in an algebraic closure of $\mathbb{F}_{q^{6d}}$, so $|\Omega|\ge Q_0$. Fix an $\mathbb{F}_q$-linear isomorphism $x:Z\to \mathbb{F}_{q^3}$ with $x(e_1)=1$ and denote the images of the ordered elements of $\mathcal Z$ by $x_1,\ldots,x_{q^2+q+1}$. For $t\in\Omega$ put
\begin{equation}\label{tmap}
          f_t(z)=x(z)^q-tx(z),\qquad S_t=\mathbb{F}_{q^6}+\mathbb{F}_{q^6} t.
\end{equation}
In the ordered $\mathbb{F}_{q^6}$-basis $(-t,1)$ of $S_t$ the map $f_t:Z\to \mathbb{F}_{q^{6d}}$ has coordinates $(x(z),x(z)^q)$. Its image is prescribable and its support is $S_t$. Divide each entry of $(\gamma(f_t(z)))_{z\in\mathcal Z}$ by the first entry $\gamma(1-t)$ and write $v(t)$ for the resulting normalized list. There are $P_0$ lists with first entry one if repetitions are allowed. For each normalized list $v$ put $n_v=|\{t\in\Omega:v(t)=v\}|$ and $\mu=|\Omega|/P_0$.

\begin{Lemma}\label{lem:listdistribution}
For the normalized lists defined above we have
\begin{equation}\label{weil}
                    \sum_v(n_v-\mu)^2\le B^2 .
\end{equation}
For every $t\in\Omega$ the stabilizer of $S_t$ under multiplication by $\mathbb{F}_{q^{6d}}^*$ is $\mathbb{F}_{q^6}^*$. Fewer than $q^{18}$ parameters $t\in\Omega$ give supports in any one scalar orbit.
\end{Lemma}
\begin{proof}
To prove~\eqref{weil} substitute $y=1/(1-t)$, which permutes $\Omega$. At position $i$ we have
\[
             \frac{x_i^q-tx_i}{1-t}=x_i+(x_i^q-x_i)y.
\]
Except at the first position these factors are nonconstant with distinct roots. Indeed their roots are $1/(1-x_i^{q-1})$ and the representatives $x_i$ belong to different points of $\mathbb{F}_{q^3}$ over $\mathbb{F}_q$.

Identify the normalized lists with $\Gamma^{q^2+q}$ by deleting the first entry. Fix a character of $\Gamma$ of order $|\Gamma|$ and write $\chi$ for its composition with $\gamma$. Extend $\chi$ to $\mathbb{F}_{q^{6d}}$ by $\chi(0)=0$. For any nontrivial character $\psi$ of $\Gamma^{q^2+q}$ the sum $\sum_v n_v\psi(v)$ has the form
\[
 \sum_{y\in\Omega}\chi\left(\prod_{i=2}^{q^2+q+1}\big(x_i+(x_i^q-x_i)y\big)^{j_i}\right),
 \qquad 0\le j_i<|\Gamma| ,
\]
where the $j_i$ are integers and some $j_i$ is nonzero. The product has at most $q^2+q$ distinct roots. At least one root has multiplicity strictly between zero and $|\Gamma|$, so the product cannot be a constant times a $|\Gamma|$th power. Factoring out the leading coefficient does not change the absolute value of the sum. The multiplicative character bound of Weil~\cite[Theorem~5.41]{ln} gives an absolute value at most $(q^2+q-1)q^{3d}$ for the sum over $\mathbb{F}_{q^{6d}}$. Omitting the complement of $\Omega$ costs at most $q^{12}$. For the trivial character $\sum_v(n_v-\mu)=0$. Character orthogonality therefore gives
\[
 \sum_v(n_v-\mu)^2=\frac{1}{P_0}\sum_{\psi\ne1}\left|\sum_v n_v\psi(v)\right|^2
 \le\frac{P_0-1}{P_0}B^2 .
\]

The stabilizer of $S_t$ in $\mathbb{F}_{q^{6d}}^*$ is $\mathbb{F}_{q^6}^*$. Together with zero it is a subfield over which $S_t$ is a vector space. If larger than $\mathbb{F}_{q^6}$, it would equal $S_t$ and have degree two, contrary to $t\in\Omega$. Two supports are scalar multiples exactly when their parameters differ by a fractional linear transformation over $\mathbb{F}_{q^6}$, by a change of ordered basis. Indeed, if $S_{t'}=aS_t$, then $1=a(ct+d')$ and $t'=a(bt+e)$ for two independent pairs of coefficients over $\mathbb{F}_{q^6}$. Conversely, if $t'=(bt+e)/(ct+d')$ with $bd'-ce\ne0$, then $(ct+d')S_{t'}=S_t$. The fractional linear transformations form the projective linear group $\operatorname{PGL}(2,\mathbb{F}_{q^6})$. Each support orbit therefore accounts for at most $|\operatorname{PGL}(2,\mathbb{F}_{q^6})|=q^6(q^{12}-1)<q^{18}$ parameters.
\end{proof}

In the action of $\operatorname{PGL}(3,\mathbb{F}_q)$ on the points of $Z$ the stabilizer $\mathcal H$ of $\mathbb{F}_q e_1$ has order $s_0=|\GL(3,\mathbb{F}_q)|/(q^3-1)=(q^3-q)(q^3-q^2)$. For $\sigma\in\mathcal H$ and a normalized list $v$ put $(\sigma v)_i=v_{\sigma^{-1}(i)}$. The action is free on lists with distinct entries since a projectivity preserving such a list fixes every point. By precomposing $f_t$ with changes of coordinates on $Z$ we can realize every normalized list in the orbit $\mathcal H v(t)$ on $S_t$. The first color stays fixed since $\gamma$ is trivial on $\mathbb{F}_q^*$.

\phantomsection\label{sec:ordinary}We return to the color group $\Gamma$ of Section~\ref{layers}. In the following lemma we choose the flag colorings and the maps $f$ together.

\begin{Lemma}\label{color}
Let $q\ge3$. One can choose the colorings in Lemma~\ref{spreads} and a linear injection $f:Z\to\mathbb{F}_{q^{6d}}$ for each tuple $(n,u',T,\beta)$ so that $f(Z)$ is prescribable and $\gamma(f(z))=i_z$ for all $z\in\mathcal Z$. The supports are pairwise inequivalent. One flag color may be prescribed for each pair $(n,u')$. When $(q,h)=(3,27)$ we may exclude $3^{12}$ support orbits in advance.
\end{Lemma}
\begin{proof}
Discard $t\in\Omega$ if at least $q^9$ transformations $g\in\operatorname{PGL}(2,\mathbb{F}_{q^6})\setminus\operatorname{PGL}(2,\mathbb{F}_{q^3})$ satisfy $v(g(t))\in\mathcal H v(t)$. Fix a remaining $t$. Any parameter in the same support orbit and the same list orbit can be written as $g(t)$ for some $g\in\operatorname{PGL}(2,\mathbb{F}_{q^6})$. There are fewer than $q^9$ possible transformations outside $\operatorname{PGL}(2,\mathbb{F}_{q^3})$ by the rule for discarding $t$, and $|\operatorname{PGL}(2,\mathbb{F}_{q^3})|=q^3(q^6-1)<q^9$. Each support orbit thus accounts for fewer than $2q^9$ remaining parameters in any one list orbit. We claim that the number discarded is at most
\begin{equation}\label{bad}
 B_1=q^9s_0\big(q^{6d}/|\Gamma|^{q^2+q-2}+2(q^2+q+1)q^{3d}+q^{12}\big).
\end{equation}

Fix $g$ outside $\operatorname{PGL}(2,\mathbb{F}_{q^3})$ and $\sigma\in\mathcal H$. We bound the number of $t$ with $v(t)=\sigma v(g(t))$. Write $g(t)=(at+b)/(ct+d')$ with $a,b,c,d'\in \mathbb{F}_{q^6}$ and $ad'-bc\ne0$. Compare the factors
\[
       x_i^q-tx_i,\qquad (ct+d')x_{\sigma^{-1}(i)}^q-(at+b)x_{\sigma^{-1}(i)}
                \quad(1\le i\le q^2+q+1).
\]
Clearing the denominator multiplies every entry on the right by the same color. At most two of the roots $x_i^{q-1}$ on the left occur on the right. Otherwise $g$ maps three distinct points of $\PG(1,q^3)$ to points of this subline. A projectivity over $\mathbb{F}_{q^3}$ with the same three images exists and is unique even over $\mathbb{F}_{q^6}$, contrary to our choice of $g$.

Choose $q^2+q-1$ positions whose left roots are absent on the right. At these positions the ratios of the two colors must all be equal, since the normalized lists coincide. Divide each ratio by a fixed one of them. We now have $q^2+q-2$ equations in $\Gamma$. With $\chi$ as in the proof of Lemma~\ref{lem:listdistribution} use for each equation the identity $\mathbf 1_{\gamma(w)=1}=|\Gamma|^{-1}\sum_{j=0}^{|\Gamma|-1}\chi(w)^j$ for $w\in \mathbb{F}_{q^{6d}}^*$. In the product of the expansions the trivial term contributes at most $q^{6d}/|\Gamma|^{q^2+q-2}$. In each other term a left root outside the reference position occurs with exponent nonzero modulo $|\Gamma|$, since it occurs in just one comparison. None of the factors vanishes on $\Omega$. We may therefore reduce all exponents modulo $|\Gamma|$ before applying the character bound as in~\eqref{weil}. There are at most $2(q^2+q+1)$ distinct roots and each nontrivial sum has absolute value at most $2(q^2+q+1)q^{3d}+q^{12}$.

Averaging these bounds gives at most $q^{6d}/|\Gamma|^{q^2+q-2}+2(q^2+q+1)q^{3d}+q^{12}$ parameters per pair $(g,\sigma)$. There are fewer than $q^{18}s_0$ pairs, and each discarded $t$ has been counted at least $q^9$ times. This proves~\eqref{bad}.

Process the pairs $(n,u')$ successively, with $n=0,4,\ldots,h_0-4$ and $u'$ as in Section~\ref{layers}. Set $b_n=3$ if $V_n=\mathbb{F}_{q^3}^5$ and $b_n=0$ otherwise. Each pair gives $(q+1)(q^2+1)$ lists, one for each plane of $W$. Each list requires $q^{b_n}$ supports, one per value of $\beta$ when present. A step therefore requires at most $R_0=(q+1)(q^2+1)\max_n q^{b_n}$ supports. The total number of support orbits used or excluded in advance is at most
\[
 N=(q+1)(q^2+1)\sum_n q^{\delta_n+b_n}+
 \begin{cases}3^{12}&\text{if }(q,h)=(3,27),\\0&\text{otherwise}.\end{cases}
\]
Here $q^{\delta_n}$ counts the choices of $u'$ in layer $n$. At a given step remove the earlier support orbits and those excluded in advance, in addition to the parameters discarded in~\eqref{bad}. We lose at most $Nq^{18}+B_1$ parameters in total.

Call a normalized list with distinct entries deficient if its $\mathcal H$-orbit has fewer than $2R_0q^9$ available parameters. Let $\A$ be the set of deficient lists and put $a=|\A|$. This set is a union of orbits of length $s_0$. For $a>0$ fewer than $2aR_0q^9/s_0$ available parameters give lists in $\A$. On the other hand, by~\eqref{weil} and the Cauchy--Schwarz inequality,
\[
     \sum_{v\in\A} n_v
     \ge a\mu-\sqrt{a\sum_{v\in\A}(n_v-\mu)^2}
     \ge aQ_0/P_0-B\sqrt a .
\]
Consequently $aQ_0/P_0-B\sqrt a-Nq^{18}-B_1<2aR_0q^9/s_0$. Put $a_0=P/((q+1)(q^2+1)|\Gamma|)$. We obtain $a<a_0$ provided
\begin{equation}\label{eq:colorsum}
 \frac{P_0}{Q_0}\left(\frac B{\sqrt{a_0}}+\frac{Nq^{18}+B_1}{a_0}+\frac{2R_0q^9}{s_0}\right)<1,
\end{equation}
since $a\ge a_0$ would give the reverse inequality upon dividing the bounds by $aQ_0/P_0$.

By Lemma~\ref{spreads} each ordered list is uniform on the $P$ vectors with distinct entries. There are exactly $|\Gamma|$ choices of its first color for any prescribed normalization. The expected number of deficient lists is therefore $(q+1)(q^2+1)a|\Gamma|/P<1$, so a single permutation of the colors avoids all of them. Each chosen list orbit now has at least $2R_0q^9$ available parameters. Since each support orbit contributes fewer than $2q^9$ of these, we can choose the at most $R_0$ supports successively without using any orbit twice. Precompose the maps with changes of basis on $Z$ to put the entries in order and rescale to restore their first colors. Each resulting support is a scalar multiple of some $S_t$ in~\eqref{tmap}. Multiplying all maps in the step by a common scalar and all flag colors by its color prescribes any one flag color without changing the support orbits.

It remains to verify~\eqref{eq:colorsum}. The factors $1/Q_0$, $q^{3d}/Q_0$ and $q^{6d}/Q_0$ all decrease as $d$ increases. It suffices to take $d=m$. For $3\le q<23$ we bound the three terms, including the factor $P_0/Q_0$, by verifying
\[
 \frac{B^2P_0^2}{a_0Q_0^2}<\left(\frac{41}{100}\right)^2,\qquad
 \frac{(Nq^{18}+B_1)P_0}{a_0Q_0}<\frac{8}{100},\qquad
 \frac{2R_0q^9P_0}{s_0Q_0}<\frac{26}{100}.
\]
For each of $q=3,4,5,7,8,9,11,13,16,17,19$ substitute both pairs from Section~\ref{sec:params} and sum over $n=0,4,\ldots,h_0-4$ in $N$. All three inequalities hold for each of the $22$ pairs (see~\cite{zenodo}).

For $q\ge23$ put $U_0=|\Gamma|^{q^2+q+1}/P$. Using $-\log(1-x)\le x/(1-x)$ and $|\Gamma|-(q^2+q+1)=q(q^2+q+1)$ gives
\[
 \log U_0\le\sum_{j=0}^{q^2+q}\frac{j}{|\Gamma|-j}\le\frac{q+1}{2}.
\]
Since $|\Gamma|/q^3=(1+1/q)(1+1/q+1/q^2)$, we have $P_0\le q^{3(q^2+q+1)}\exp(3(q^2+q+1)/q)$ and $U_0P_0\le q^{(3+4/q)(q^2+q+1)}$. Also $a_0=P_0/((q+1)(q^2+1)U_0)$. For $n<20$ we have $\delta_n+b_n=n$. For $n\ge20$ we have $\delta_n+b_n=n-12$ by Section~\ref{layers}. As $h_0=h-1$, summing the two geometric progressions gives
\[
            N\le (q+1)(q^2+1)\frac{q^{16}+q^{h-17}}{1-q^{-4}}\le2(q+1)(q^2+1)q^{h-17}.
\]
We have $Q_0>q^{6d}/2$, $B\le(q^2+q+1)q^{3d}$, $(q+1)(q^2+1)<q^4$ and $R_0<q^7$. By~\eqref{hbound} and the subsequent estimate, $6m\ge h+24+4(q^2+q+1)/q$ and $h\ge3(q^2+q+1)+6$. Thus $U_0P_0/q^{6d}\le q^{-30}$. The first and third terms on the left of~\eqref{eq:colorsum} are bounded by
\[
 2\sqrt{(q+1)(q^2+1)(q^2+q+1)^2U_0P_0/q^{6d}}\le 2q^{-7},\qquad 4q^{16}P_0/q^{6d}\le4q^{-8}.
\]
Using $s_0<q^6$, $|\Gamma|>q^3$ and $U_0\le q^{(q^2+q+1)/q}$, the middle term is at most
\[
 4q^{h+9-6d}U_0+2q^{19+(q^2+q+1)/q}
 \big(q^{-3(q^2+q-2)}+2(q^2+q+1)q^{-3d}+q^{12-6d}\big).
\]
The first summand is at most $4q^{-15}$. Since $6d\ge3(q^2+q+1)+30$ and $q^2+q+1\ge553$, each term in parentheses is at most $q^{-(q^2+q+2)}$. Using $q\ge23$, the entire middle term is less than $q^{-10}$. This proves~\eqref{eq:colorsum}.
\end{proof}

\subsection{The remaining supports and the exchanges}\label{sec:perform}

It remains to choose the supports for the additional ternary layer and for the binary systems. When $(q,h)=(3,27)$ or $(2,15)$ the additional colors determine the hyperplanes $A_p$.

\phantomsection\label{sec:ter27}
\begin{Lemma}\label{lem:ternarysupports}
For $(q,h)=(3,27)$ color the points of $\mathbb{F}_{3^{6d}}$ by the cosets of the subgroup $G'$ of index $13$ in $\mathbb{F}_{3^{6d}}^*/\mathbb{F}_3^*$. For each pair $(\tau,y)$ in the additional layer of Section~\ref{sec:simcubic} one can choose a linear injection $f:Z\to\mathbb{F}_{3^{6d}}$ with prescribable image. The supports are pairwise inequivalent and the maps give the same ordered list $(i'_z)_{z\in\mathcal Z}$ of $13$ distinct colors.
\end{Lemma}
\begin{proof}
There are $3^{12}$ pairs $(\tau,y)$. Apply Lemma~\ref{lem:listdistribution} with the quotient by $G^\prime$ as the color group. A list of $13$ distinct colors is a permutation of the colors, and $12!$ such permutations have first entry one. Here $P_0=13^{12}$ and $B=11\cdot3^{3d}+3^{12}$ in Lemma~\ref{lem:listdistribution}. By Cauchy--Schwarz the mean parameter count on the $12!$ normalized permutations is at least $Q_0/13^{12}-B/\sqrt{12!}$. These permutations split into $\mathcal H$-orbits of length $s_0=432$. Some orbit attains at least this mean per permutation and hence contributes at least
\[
 432(Q_0/13^{12}-B/\sqrt{12!})>3^{30}
\]
parameters. Indeed, at $d=9$ we have $Q_0=3^{54}-3^{12}$ and $B=11\cdot3^{27}+3^{12}$. With $X=Q_0/13^{12}-3^{30}/432$, direct substitution gives $X>0$ and $12!X^2>B^2$. The inequality persists for $d\ge9$ since $B/Q_0$ and $1/Q_0$ decrease. Each support orbit accounts for fewer than $3^{18}$ parameters. Choose $3^{12}$ inequivalent supports from this list orbit. Precompose the chosen maps and rescale so that they give the same ordered permutation $(i'_z)$.
\end{proof}

For $(q,h)=(3,27)$ reserve these $3^{12}$ support orbits before applying Lemma~\ref{color}. All points of $\mathbb{F}_{3^2}p$ have the same additional color since $13\mid(3^{6d}-1)/(3^2-1)$. At each point $\mathbb{F}_3 p$ of additional color $i'_z$ take $A_p=A_0\oplus J(z^\perp)$. By Section~\ref{sec:simcubic} the images of $z^\perp$ under the additional embeddings form a partition of the points of $A_p$ outside $A_0$. Together with the ordinary spread of $A_0$ of color $\gamma(p)$ they form a spread of $A_p$.

\phantomsection\label{bin:colors}For $q=2$ use the ordinary colors of Section~\ref{layers}. If $h=15$, use also the cosets of the subgroup of index seven in $\mathbb{F}_{2^{6d}}^*/\mathbb{F}_2^*$ as additional colors. Index these colors by $z\in\mathcal Z$ and put $A_p=z^\perp\oplus A_0$ when $\mathbb{F}_2 p$ has additional color $z$. This choice is constant on $\mathbb{F}_{2^2}p$ since $7\mid(2^{6d}-1)/3$.

\begin{Lemma}\label{lem:binarysupports}
Let $q=2$, $h\in\{13,15\}$ and $5\le d\le9$. The flag colorings and the maps $f$ for the ordinary layers can be chosen as in Section~\ref{sec:distribution} with pairwise inequivalent supports. For $h=15$ one can also choose a map $f$ with prescribable image for each $\tau$ in the additional layer so that $f(z)$ has additional color $z$ for all $z\in\mathcal Z$. All the supports remain pairwise inequivalent. One flag color in layer $n=0$ may be prescribed.
\end{Lemma}
\begin{proof}
In the ordinary layers $n=0,4,8$ each plane of the $4$-space needs one map for each $u'$. This gives $1+16+32=49$ maps per plane for $h=13$ and $1+16+1=18$ for $h=15$. The additional layer for $h=15$ requires $16$ more maps. Write vectors as binary masks with the first coordinate least significant and order $\mathcal Z$ by increasing mask. For the $4$-subspace use the lexicographically first $1$-parallelism, ordering each subspace by its sorted nonzero points and sorting each family. Number its spreads $0,\ldots,6$. For a line in spread $i$ number the planes on it by increasing normal, starting at zero. Assign the flag in plane $b$ the color $3i+b$, then interchange colors zero and one throughout. Use the first ordered basis of each plane for $j_T$. This fixes the fifteen lists of Lemma~\ref{spreads}. The additional list in dimension fifteen assigns color $a-1$ modulo seven to the point with mask $a\in\{1,\ldots,7\}$.

Represent $\mathbb{F}_{2^{6d}}$ as $\mathbb{F}_2[X]/(P_d)$, where the coefficient of $X^i$ in $P_d$ is bit $i$ of $2^{6d}+\eta_d$ (bit zero is least significant) and $(\eta_5,\ldots,\eta_9)=(83,119,63,183,125)$. Write $\xi$ for the image of $X$. It has order $2^{6d}-1$, checked by powering for the prime divisors of $2^{6d}-1$. Use $1,\omega,\omega^2$ as the images of $e_1,e_2,e_3$ under $x$ in~\eqref{tmap}, where $\omega=\xi^{(2^{6d}-1)/7}$. Read the color of $a\in \mathbb{F}_{2^{6d}}^*$ as the unique residue $j$ modulo $m'$ such that $a^{(2^{6d}-1)/m'}=\xi^{j(2^{6d}-1)/m'}$, with $m'=21$ for the ordinary colors and $m'=7$ for the additional colors.

For each $d$ the parameter table in~\cite{zenodo} gives $49$ parameters for each of the $15$ planes in order of increasing normal and $64$ for the additional family. Use the $49$ ordinary entries per plane for $h=13$. For $h=15$ use the first $18$ per plane and the first $16$ additional entries. For each listed parameter $t$ put $t_i=t^{64^i}$ for $0\le i\le3$ and check that $t_0,\ldots,t_3$ are distinct. Form the seven colors of $f_t$. Check that a change of input in $\GL(3,\mathbb{F}_2)$ followed by addition of a common residue gives the desired ordered list. Multiply by the corresponding power of $\xi$ to implement the addition. Finally, for each $d$, we verify that the $15\cdot49+64=799$ parameters listed in the table yield pairwise distinct values of
\[
    \frac{(t_0+t_1)(t_2+t_3)}{(t_0+t_2)(t_1+t_3)}.
\]
If two supports lie in the same scalar orbit, then a single fractional linear transformation over $\mathbb{F}_{2^6}$ maps the four conjugates of one parameter to the corresponding conjugates of the other. Since such a transformation leaves the above expression unchanged, the selected supports lie in pairwise distinct scalar orbits.

Multiplying all maps by the same nonzero scalar shifts all ordinary colors by a common residue and all additional colors by a possibly different residue. By choosing this scalar appropriately and translating the flag colors and the indices of the additional colors accordingly, we can prescribe the color of any one flag in the layer $n=0$.
\end{proof}

For $h=15$ the images of $z^\perp$ in the additional binary layer complete the ordinary spread of $A_0$ to a spread of $A_p$ at every point of additional color $z$. We can now construct the incomplete systems and retain the planes needed in Section~\ref{sec:twice}.

\begin{Proposition}\label{module}
Let $(h,m)$ be a pair in Section~\ref{sec:params}, let $m\le d<2m$ and put $H=\mathbb{F}_q^h$. There exists an $S(2,3,h+6d;h)_q$ on $H\oplus \mathbb{F}_{q^{6d}}$ with hole $H$.

Moreover, in one ordinary layer (the initial layer $n=0$ if $q=2$) fix a plane $T\le W$ and a position $z_0\in\mathcal Z$. For each parameter tuple $u$ in~\eqref{eq:js} prescribe a nonzero $p_u\in \mathbb{F}_{q^{6d}}$. Suppose that the $\mathbb{F}_{q^6}p_u$ are pairwise distinct and that $\gamma(p_u)$ depends only on $u'$, so that the color is constant if $u'$ is absent. There is a multiset of planes with line incidence vector
\[
           \alllines{H\oplus \mathbb{F}_{q^{6d}}}-\alllines H+\sum_u\bd j_u(Z),
\]
where the sum runs over the parameter tuples of the chosen layer. For every $u$ there is a linear injection $f_u^+:Z\to \mathbb{F}_{q^{6d}}$ such that this multiset contains the following planes, one for each line of $j_u(Z)$,
\begin{equation}\label{eq:retain}
      O(f_u^+(z),j_u(z^\perp),0+j_u(z^\perp))
                  \qquad(z\in\mathcal Z),
      \qquad f_u^+(z_0)=p_u .
\end{equation}
\end{Proposition}
\begin{proof}
When the additional prescription is required, prescribe the color $\gamma(p_u)$ at the flag corresponding to $T,z_0$ for each $u'$ in the chosen layer. For $(q,h)=(3,27)$ choose the additional supports by Lemma~\ref{lem:ternarysupports} before applying Lemma~\ref{color}. For all ordinary layers take the maps $f$ given by Lemma~\ref{color} when $q\ge3$ and by Lemma~\ref{lem:binarysupports} when $q=2$. In the latter case take the additional maps from the same lemma if $h=15$. For an ordinary layer and each $g\in G$ let $\widetilde g\in \mathbb{F}_{q^{6d}}^*$ represent $g$ and use $(j_u,\widetilde g f)$ for all $\alpha$. We choose the representatives separately for each $f$. Use $G'$ and the corresponding pairs for the additional ternary family and the subgroup of index seven for the additional binary family. Lemma~\ref{lem:layerspread} and the additional layers give the spreads $\SSS_p$ for $\B_4$. By the uniqueness of the flag and the regular action on each color class, each line of $\SSS_p$ occurs exactly once at $\mathbb{F}_q p$, as required by Lemma~\ref{criterion}\textup{(i)}.

If $p_u$ is prescribed, the regular action of $G$ on its color class gives a unique $g\in G$ with $\mathbb{F}_q\widetilde g f(z_0)=\mathbb{F}_q p_u$. Mark this pair for each $u$ in the second assertion. For the first assertion no pair is marked. We claim that at most one pair is marked on each support. Distinct tuples $(n,u',T,\beta)$ use inequivalent supports. Every chosen support is a scalar multiple of some $S_t$ in~\eqref{tmap}. If two translates $\widetilde g f$ and $\widetilde{g'}f$ have the same support, then $g'/g$ belongs to $\mathbb{F}_{q^6}^*/\mathbb{F}_q^*$ by Lemma~\ref{lem:listdistribution}. In particular, their values at $z_0$ span the same $1$-subspace over $\mathbb{F}_{q^6}$. The claim follows since the $\mathbb{F}_{q^6}p_u$ are pairwise distinct.

On each support used by a list choose one translated map as the principal copy, giving priority to the marked pair if present. For a marked pair choose the representative so that $f_u^+=\widetilde g f$ satisfies $f_u^+(z_0)=p_u$. If $g_0$ gives the principal copy, the translates on this support give distinct classes $g/g_0\in \mathbb{F}_{q^6}^*/\mathbb{F}_q^*$. Extend the set of ratios $\widetilde g/\widetilde{g_0}$ to a full set of representatives of $\mathbb{F}_{q^6}^*/\mathbb{F}_q^*$. On this support $S$ choose the external cover $\B_S$ by Lemma~\ref{lem:simultaneous}, taking the marked embedding as $j_*$ if present. This gives zero offset at $\lambda=0$ for every marked pair.

For every remaining two-dimensional $\mathbb{F}_{q^6}$-subspace $S$ take $\B_S$ from Proposition~\ref{externalexist}. Let $\B_1=\bigcup_S\B_S$ and let $\B_1'$ consist of the planes in~\eqref{eq:tradegraphs} for the chosen pairs and all $\lambda$. Since the maps $f$ chosen before translation have pairwise inequivalent supports, Lemma~\ref{lem:simultaneous} gives the disjoint families required in Lemma~\ref{criterion}\textup{(ii)}. By Lemma~\ref{criterion} replacing $\B_1'\cup\B_4$ by $\B_{14}$ gives the required $S(2,3,h+6d;h)_q$.

For the second assertion omit only the exchange at $\lambda=0$ for each marked pair. Since the offset is zero, the planes in~\eqref{eq:retain} and the corresponding planes of $\B_1'$ are retained. By Lemma~\ref{criterion} each omission adds $\bd j_u(Z)$ to the incidence vector.
\end{proof}

\section{A recursive construction and proof of Theorem~\ref{main1}}\label{sec:rec}\label{sec:combine}

In this section, we use vector space partitions over $\mathbb{F}_{q^6}$ to give a recursive construction of $q$-Steiner triple systems. For $a\ge d\ge1$, we show that every $\st{h+6a}$ is isomorphic to a subsystem of an $\st{h+6a+6d}$ provided that an $S(2,3,h+6d;h)_q$ and an external cover on $\mathbb{F}_q^h\oplus\mathbb{F}_{q^6}^{\,2}$ exist. For $q=2$, we fill the $13$-dimensional holes to obtain systems in dimensions $43,49,55,61,67$ and then increase the dimension by $30$ at each step to obtain an $\bt v$ for every $v\equiv1\pmod6$ with $v\ge43$.

Let $V=H\oplus Y$ with $Y$ a vector space over $\mathbb{F}_{q^6}$. Here $h=\dim_{\mathbb{F}_q} H$ may be any nonnegative integer. A \emph{vector space partition} of $Y$ over $\mathbb{F}_{q^6}$ is a collection $\mathcal D$ of nonzero $\mathbb{F}_{q^6}$-subspaces of $Y$ such that each nonzero vector of $Y$ belongs to exactly one member~\cite{hkk}.

For distinct members $D,D'$ of $\mathcal D$ we have $(H\oplus D)\cap(H\oplus D')=H$. For each line $L$ of $V$ and each $D\in\mathcal D$ we have $L\le H\oplus D$ if and only if $S(L)\le D$. If $L\nleq H$ and $S(L)$ is contained in no member of $\mathcal D$, then $S(L)$ has dimension two over $\mathbb{F}_{q^6}$.

\begin{Construction}\label{glue}
Let $\mathcal D$ be a vector space partition of $Y$ over $\mathbb{F}_{q^6}$. Suppose that an external cover on $H\oplus \mathbb{F}_{q^6}^{\,2}$ exists. For each $D\in\mathcal D$, let $\B_D$ be a multiset of planes of $H\oplus D$ such that
\[
\bd\B_D=\alllines{H\oplus D}-\alllines H+\mathbf j_D,
\]
where $\mathbf j_D$ is an integral vector supported on the lines of $H$. Then there exists a multiset $\B$ of planes of $H\oplus Y$ such that
\begin{equation}\label{eq:combine}
\bd\B=\alllines{H\oplus Y}-\alllines H+\sum_{D\in\mathcal D}\mathbf j_D.
\end{equation}
\end{Construction}

\begin{proof}
Let $\mathcal U$ consist of the $2$-subspaces of $Y$ over $\mathbb{F}_{q^6}$ contained in no member of $\mathcal D$. For $S\in\mathcal U$ let $\B_S$ be the external cover on $H\oplus S$ obtained by an $\mathbb{F}_{q^6}$-linear change of coordinates in the second summand. Take the multiset sum
\[
\B=\sum_{D\in\mathcal D}\B_D+\sum_{S\in\mathcal U}\B_S.
\]
A line $L\le H$ receives exactly the multiplicity given by $\sum_{D\in\mathcal D}\mathbf j_D$. For $L\nleq H$, either $S(L)$ is contained in a unique member $D$ or $S(L)\in\mathcal U$. In the latter case $L$ is of Type I. In the first case only $\B_D$ covers $L$ and in the second only $\B_{S(L)}$ does. In both cases the multiplicity is one.
\end{proof}

In the recursive step we take $\mathbf j_D=\alllines H$ for one member and $\mathbf j_D=0$ for all others. Allowing nonzero contributions from several members will be useful when we construct the initial systems.

We call a $q$-Steiner triple system on a subspace a \emph{subsystem} if all its blocks are blocks of the larger system.

\begin{Construction}\label{extend}
Let $h\ge0$ and $a\ge d\ge1$ be integers. Suppose that there exist
\begin{enumerate}
\item[\normalfont (i)] an $\st{h+6a}$,
\item[\normalfont (ii)] an $S(2,3,h+6d;h)_q$,
\item[\normalfont (iii)] an external cover on $\mathbb{F}_q^h\oplus \mathbb{F}_{q^6}^{\,2}$.
\end{enumerate}
Then every $\st{h+6a}$ is isomorphic to a subsystem of some $\st{h+6a+6d}$.
\end{Construction}

\begin{proof}
Let $H=\mathbb{F}_q^h$. Since $a\ge d$, there exists an $\mathbb{F}_{q^6}$-linear injection $\iota:\mathbb{F}_{q^{6d}}\to\mathbb{F}_{q^{6a}}$. We use the standard construction of a vector space partition by field multiplication (see~\cite[Lemma~3]{hkk}). In $\mathbb{F}_{q^{6d}}\oplus\mathbb{F}_{q^{6a}}$, put
\begin{equation}\label{graphpart}
D_\infty=0\oplus\mathbb{F}_{q^{6a}},\qquad D_s=\{(x,s\iota(x)):x\in\mathbb{F}_{q^{6d}}\}\quad(s\in\mathbb{F}_{q^{6a}}).
\end{equation}
Each $D_s$ has dimension $d$ over $\mathbb{F}_{q^6}$. Every nonzero vector $(x,y)$ with $x=0$ belongs to $D_\infty$, while if $x\ne0$, it belongs to the unique $D_s$ with $s=y/\iota(x)$. Thus~\eqref{graphpart} gives a vector space partition of $\mathbb{F}_{q^{6d}}\oplus\mathbb{F}_{q^{6a}}$ over $\mathbb{F}_{q^6}$.

Place the given $\st{h+6a}$ on $H\oplus D_\infty$. For each $s\in\mathbb{F}_{q^{6a}}$, there exists an incomplete system on $H\oplus D_s$ with hole $H$ by~(ii). Applying Construction~\ref{glue} to the partition~\eqref{graphpart}, with $\mathbf j_{D_\infty}=\alllines H$ and $\mathbf j_{D_s}=0$ for every $s\in\mathbb{F}_{q^{6a}}$, gives an $\st{h+6a+6d}$ on $H\oplus\mathbb{F}_{q^{6d}}\oplus\mathbb{F}_{q^{6a}}$. Moreover, every plane of the resulting system outside the given $\st{h+6a}$ meets $H\oplus D_\infty$ in at most a point. Hence the given $\st{h+6a}$ is a subsystem of the resulting $\st{h+6a+6d}$.
\end{proof}

\begin{Corollary}\label{progression}
Let $h,m$ be positive integers. Suppose that there exist
\begin{enumerate}
\item[\normalfont (i)] an external cover on $\mathbb{F}_q^h\oplus \mathbb{F}_{q^6}^{\,2}$,
\item[\normalfont (ii)] an $S(2,3,h+6m;h)_q$,
\item[\normalfont (iii)] an $\st{h+12m+6j}$ for each integer $j$ with $0\le j<m$.
\end{enumerate}
Then there exists an $\st{h+12m+6n}$ for every integer $n\ge0$.
\end{Corollary}

\begin{proof}
Write $n=\ell m+j$, where $\ell\ge0$ and $0\le j<m$. Starting with the $\st{h+12m+6j}$ in~(iii), we repeatedly apply Construction~\ref{extend} with $d=m$ and $a=(s+2)m+j$ for $s=0,\ldots,\ell-1$. Since $a\ge m=d$ at each step, the construction applies and increases the dimension by $6m$. After $\ell$ steps, the dimension is $h+12m+6j+6\ell m=h+12m+6n$, as required.
\end{proof}

\begin{proof}[Proof of Theorem~\ref{main1}]
For $q=2$ and $i=1$, equations~\eqref{table:h} and~\eqref{eq:h} give $h=13$ and $m=5$. By Proposition~\ref{module} there exists an $S(2,3,13+6d;13)_2$ for $5\le d\le9$. By Construction~\ref{fill} the $\bt{13}$ of Braun et al.~\cite{braun} fills the hole and gives an $\bt v$ for $v\in\{43,49,55,61,67\}$.  
Every integer $v\equiv1\pmod6$ with $v\ge43$ has the form $43+6j+30n$ with $0\le j<5$ and $n\ge0$. Starting with the system in dimension $43+6j$, apply Construction~\ref{extend} $n$ times with $d=5$ and $a=5+j+5s$ for $0\le s<n$. At each step $a\ge d$, and Propositions~\ref{module} and~\ref{externalexist} supply the incomplete system and the external cover. This gives the required $\bt v$.
\end{proof}

\section{Proof of Theorem~\ref{main2}}\label{sec:twice}

In this section, we construct the initial systems for $v\equiv3\pmod6$ when $q=2$ and for both admissible residue classes when $q>2$. We express $\alllines H$ as the difference of the line incidence vectors of two multisets of planes, realize the positive terms by omitting selected exchanges and use a matching to remove the excess by further exchanges. The recursive construction then gives an $\st v$ for every prime power $q$ and every $v\equiv1,3\pmod6$ with $v\ge10(q^2+q+1)$.

For $i\in\{1,3\}$ put $v_i=h_i+12m_i$. We need an $\st{v_i+6j}$ for each $0\le j<m_i$. Theorem~\ref{main1} supplies these systems for $(q,i)=(2,1)$. Table~\ref{tab:initial} lists the remaining pairs $(v_0,m)=(v_i,m_i)$.

\begin{table}[H]
\centering
\caption{$\st v$ with $v=v_0+6j$, $0\le j<m$.}
\label{tab:initial}
\setlength{\tabcolsep}{5pt}
\renewcommand{\arraystretch}{1.10}
\begin{tabular}{@{}cccc@{}}
\hline
$q$ & $v_0$ & $m$ & Reference\\
\midrule
$2$ & $75$ & $5$ & Proposition~\ref{second}\\
\midrule
$3$ & $133,135$ & $9$ & Proposition~\ref{seeds}\\
$4$ & $205$ & $13$ & Proposition~\ref{seeds}\\
$4$ & $213$ & $14$ & Proposition~\ref{seeds}\\
$5$ & $309,313$ & $18$ & Proposition~\ref{seeds}\\
\midrule
$q\ge7,\ q\equiv1\pmod3$ &
$\begin{gathered}10(q^2+q+1)-5\\10(q^2+q+1)+3\end{gathered}$ &
$\left\lfloor\dfrac{v_0-3(q^2+q+1)-6}{12}\right\rfloor$ &
Proposition~\ref{seeds}\\
\midrule
$q\ge7,\ q\equiv0,2\pmod3$ &
$\begin{gathered}10(q^2+q+1)-1\\10(q^2+q+1)+3\end{gathered}$ &
$\left\lfloor\dfrac{v_0-3(q^2+q+1)-6}{12}\right\rfloor$ &
Proposition~\ref{seeds}\\
\hline
\end{tabular}
\end{table}

Applying Construction~\ref{glue} with an incomplete system on each $H\oplus D$ leaves precisely the lines of $H$ uncovered. To cover these lines without assuming the existence of an $\st h$, we write $\alllines H$ as the difference of the line incidence vectors of two multisets of planes of $H$. Omitting certain exchanges in Proposition~\ref{module} gives the positive terms. We use a matching to remove the excess by further exchanges.

We identify a spread with its line incidence vector and extend $\bd$ by linearity to integral sums of planes.

\begin{Lemma}\label{multispread}
Let $q\ge3$ and let $a\ge15$ be odd. In $A=\mathbb{F}_q^6$ one can choose $(q^a-1)/(q-1)$ spreads $\SSS_i$, with repetitions allowed, and a multiset $\mathcal N$ of planes such that
\[
                 \bd\mathcal N=q^4\sum_{i=1}^{(q^a-1)/(q-1)}\SSS_i-\alllines A .
\]
\end{Lemma}
\begin{proof}
Let $\P$ be the set of all planes of $A$. Each line of $A$ lies in $(q^4-1)/(q-1)=(q+1)(q^2+1)$ planes, so $\bd\P=(q+1)(q^2+1)\alllines A$. We first construct an integral sum $\R$ of planes with $\bd\R=(q+1)\alllines A$ and only one negative coefficient.

Write $A=X\oplus Y$ with $X$ and $Y$ copies of $\mathbb{F}_{q^3}$. Take $q+1$ copies of each plane $\{(u y+w y^q,y):y\in \mathbb{F}_{q^3}\}$ with $u,w\in \mathbb{F}_{q^3}$. They cover every line projecting onto a line in $Y$ exactly $q+1$ times, since the values of $u y+w y^q$ on two independent vectors determine $u,w$ uniquely. For each point $\mathbb{F}_q y$ of $Y$ fix a representative $y$ and take
\[
                 (U\oplus0)+\langle(x,y)\rangle_{\mathbb{F}_q},\qquad
                 U\in\qbin X2,\quad x+U\in X/U.
\]
A line projecting onto $\mathbb{F}_q y$ meets $X$ in a point. There are $q+1$ choices of $U$ through this point and for each choice the line determines the coset $x+U$. Each line in $X$ occurs $q(q^2+q+1)$ times, since there are $q^2+q+1$ points in $Y$ and $q$ cosets of the line in $X$. Subtracting $q^3+q^2-1$ copies of $X$ gives $\R$.

Identify $A$ with $\mathbb{F}_{q^6}$ as an $\mathbb{F}_q$-space. Take $\SSS=\mathscr S_2$ and let $\mathcal T$ be one determinant class of planes as in Lemma~\ref{weight}. Then $\bd\mathcal T=q^2(\alllines A-\SSS)$. For every $\mathbb{F}_q$-linear automorphism $g$ of $A$ we have the same identity with $g\mathcal T$ and $g\SSS$. We need $(q^a-1)/(q-1)$ such images in which no plane occurs too often. Set $N=|\P|=\qbin63$. The average of the indicator vectors of $g\mathcal T$ in $\mathbb Q^{\P}$ has constant entry $p$ by transitivity on planes. By transitivity on lines, the average of $g\SSS$ has constant entry $(q-1)/(q^5-1)$ since each point is on $(q^5-1)/(q-1)$ lines and on one spread line. Averaging the incidence identity now gives
\[
                     p=\frac{q^2}{(q+1)(q^2+1)}\left(1-\frac{q-1}{q^5-1}\right).
\]

This average is a rational convex combination of at most $N$ of the indicator vectors of $g\mathcal T$. Indeed, if more than $N$ positive weights remain, take a nonzero rational linear dependence among the corresponding vectors. The coefficients of the dependence sum to zero since all vectors have the same positive coordinate sum. Subtract a multiple of the dependence from the weights until one weight becomes zero and no weight is negative. Repeat until at most $N$ weights remain.

Multiply the weights by $(q^a-1)/(q-1)$ and append zeros to obtain $N$ numbers. Their fractional parts sum to an integer $j$. Round up the $j$ numbers with largest fractional parts and round down the others. This preserves the sum $(q^a-1)/(q-1)$. The $j$ largest fractional parts have sum at least $j^2/N$, so the increase in any coordinate of the weighted sum of the indicator vectors is at most $j-j^2/N\le N/4$. This gives $(q^a-1)/(q-1)$ pairs $(\mathcal T_i,\SSS_i)$ in which each plane occurs in at most $p(q^a-1)/(q-1)+N/4$ of the families $\mathcal T_i$.

Since $a$ is odd, $q^4(q^a-1)/(q-1)-1$ is divisible by $q+1$. Choose integers $\ell,t$ satisfying
\[
 q^4\frac{q^a-1}{q-1}-1=(q+1)(q^2+1)\ell+(q+1)t,\qquad 0\le t\le q^2.
\]
Take
\[
              \mathcal N=\ell\P+t\R-q^2\sum_{i=1}^{(q^a-1)/(q-1)}\mathcal T_i .
\]
Using the incidence vectors of $\P$, $\R$ and $\mathcal T_i$, we obtain
\begin{align*}
 \bd\mathcal N
 &=\big((q+1)(q^2+1)\ell+(q+1)t\big)\alllines A
    -q^4\sum_i(\alllines A-\SSS_i)\\
 &=q^4\sum_i\SSS_i-\alllines A .
\end{align*}

It remains to check that every coefficient of $\mathcal N$ is nonnegative. Each plane has coefficient at least
\[
 \ell-t(q^3+q^2-1)-q^2\left(\frac{q^a-1}{q-1}p+\frac N4\right)
 >\frac{q^4(q^a-1)}{(q+1)(q^2+1)(q^5-1)}-\frac{q^2N}{4}-2q^5-1 .
\]
Indeed $1+(q+1)t<(q+1)(q^2+1)$, so $\ell>q^4(q^a-1)/(q^4-1)-1$, and $q^3+q^2-1<2q^3$. Since $a\ge15$ and $q\ge3$, we have $(q^a-1)/(q^5-1)\ge q^{10}$, $(q+1)(q^2+1)<3q^3/2$ and
\[
       N<\frac{q^9}{(1-q^{-1})(1-q^{-2})(1-q^{-3})}<2q^9.
\]
The lower bound is therefore greater than $q^{11}/6-2q^5-1>0$. This proves the lemma.
\end{proof}

{\emergencystretch=1em We now construct the two multisets of planes in $H$ and match their line occurrences. Lemma~\ref{multispread} is needed only for increments of six dimensions.\par}

\begin{Lemma}\label{first}
Let $H$ be an $h$-dimensional space over $\mathbb{F}_q$ with $h\ge15$ and $h\equiv1,3\pmod6$. If $q=2$, assume $h=15$. There exist two multisets $\P^+$ and $\P^-$ of planes of $H$ such that
\begin{equation}\label{signed2}
  \bd\P^+-\bd\P^-=\alllines H,
  \qquad |\P^+|<q^{2h-5},\quad |\P^-|<q^{2h-7}.
\end{equation}
Each line occurrence on a negative plane can be matched to an occurrence of the same line on a positive plane, with each positive plane occurrence used in at most one match.
\end{Lemma}
\begin{proof}
Start with the partial dimensions $3,7,15$ and append $19$ if $h\equiv1\pmod6$. In either case continue by adding six until reaching $h$. Write $H$ as an ordered direct sum with these partial dimensions and denote its partial sum of dimension $b$ by $H_b$. All projections below are along the remaining summands. Assign a line of $H$ to the first $b$ for which its projection onto $H_b$ is a line.

For each $b$ we construct multisets $\P_b^+,\P_b^-$ of planes in $H_b$. Put $\P_3^+=\{H_3\}$ and $\P_3^-=\varnothing$. At a later stage write $H_b=H_{b-t}\oplus A_b$, where $b-t$ precedes $b$. We must account in $H_b$ for precisely the lines whose projection onto $H_{b-t}$ has dimension at most one. For each point $\mathbb{F}_q y$ of $H_{b-t}$ fix a representative $y$ and a spread $\SSS_y$ of $A_b$. Let $\P_b^+$ consist of the planes
\[
        (0\oplus U)+\langle(y,x)\rangle_{\mathbb{F}_q},\qquad
                     U\in\SSS_y,\quad x+U\in A_b/U .
\]
Every line projecting onto $\mathbb{F}_q y$ occurs exactly once. Its intersection with $A_b$ determines $U$ and a vector projecting to $y$ determines $x+U$. Each positive plane has just one line in $A_b$. The excess on $A_b$ is therefore
\[
                   q^{t-2}\sum_{\mathbb{F}_q y}\SSS_y-\alllines{A_b} .
\]
We choose the spreads so that this excess is the line incidence vector of a multiset $\P_b^-$ of planes in $A_b$.

For $(b,t)=(7,4),(15,8)$ use each spread of a $1$-parallelism of $\PG(t-1,q)$ on $A_b$ once~\cite{den,beu}. There are $(q^{t-1}-1)/(q-1)=(q^{b-t}-1)/(q-1)$ spreads. The excess is $(q^{t-2}-1)\alllines{A_b}$, supplied by $q-1$ copies of every plane of $A_b$ since each line lies in $(q^{t-2}-1)/(q-1)$ planes.

For $(b,t)=(19,4)$ use each spread of a parallelism $\frac{q^{15}-1}{q^3-1}$ times. The excess is $(q^2\frac{q^{15}-1}{q^3-1}-1)\alllines{A_b}$. Since $\frac{q^{15}-1}{q^3-1}=1+q^3+q^6+q^9+q^{12}\equiv1\pmod{q+1}$, the coefficient is divisible by the number $q+1$ of planes on each line of $A_b$. If $t=6$, then $q\ge3$ and $b-t$ is odd and at least $15$. Apply Lemma~\ref{multispread} with $a=b-t$.

On each line of $A_b$ there is now one more positive than negative occurrence. Match each negative occurrence on this line to a different positive occurrence. Since a positive plane has only one line in $A_b$, no positive plane occurrence is used twice.

It remains to lift these local choices to $H$. For each plane occurrence $T$ in $\P_b^+$ or $\P_b^-$ take a family of maps $g:T\to \mathbb{F}_q^{h-b}$ whose restrictions to every line $L\le T$ run through $\Hom_{\mathbb{F}_q}(L,\mathbb{F}_q^{h-b})$ exactly once. The zero map suffices for $b=h$. Otherwise $h-b\ge4$. Identify $\mathbb{F}_q^{h-b}$ with $\mathbb{F}_{q^{h-b}}$ and take $g(x)=u j(x)+w j(x)^q$ for a fixed linear injection $j:T\to\mathbb{F}_{q^{h-b}}$ and all $u,w$ in this field. For any basis $x,y$ of $L$ the determinant $j(x)j(y)^q-j(x)^qj(y)$ is nonzero.

Replace $T$ by the planes $\{(x,g(x)):x\in T\}$ with the same sign. A line assigned to $b$ is uniquely determined by its projection $L$ in $H_b$ and a linear map on $L$ to the remaining summands. Conversely, every line of a plane lifted at stage $b$ is assigned to $b$. Indeed the plane projects injectively onto $H_b$ and for $b>3$ its projection onto $H_{b-t}$ has dimension at most one. The restriction property now gives signed multiplicity one for every line of $H$. Lift each match by pairing the planes with equal restrictions to the matched line. The bijection on restrictions preserves the matching for any choice of the indicated families.

By the matching we have $(q^2+q+1)|\P^-|\le|\P^+|$. Counting lines in~\eqref{signed2} gives $(q^2+q+1)(|\P^+|-|\P^-|)=\qbin h2$. It follows that
\[
 |\P^+|\le \frac{\qbin h2}{q^2+q}
           <\frac{q^{2h-6}}{(1-q^{-2})^2}<q^{2h-5}.
\]
The matching inequality now gives $|\P^-|<q^{2h-7}$.
\end{proof}

For each negative plane occurrence $N$ in Lemma~\ref{first} choose an isomorphism $\varphi:Z\to N$. For each $z\in\mathcal Z$ let $T$ be the positive occurrence matched to $N$ along $\varphi(z^\perp)$. Extend $\varphi|_{z^\perp}$ to an isomorphism from $Z$ onto $T$. Since each positive occurrence is used at most once, the choices are compatible. Parametrize the remaining positive occurrences arbitrarily.

Partition $\P^+$ and $\P^-$ separately into groups of occurrences. Write $j_u^+:Z\to H$ and $j_u^-:Z\to H$ for the embeddings in a positive and a negative group, with $u$ ranging over the index set of the group. We will assign each positive group to a distinct member $D_s$ of~\eqref{graphpart}. For each negative occurrence the matched positive groups must supply the $q^2+q+1$ planes in~\eqref{old} with zero offset.

\begin{Lemma}\label{lem:matchedgroups}
Let $(h,m)$ be as in Section~\ref{sec:params} with $(q,h)\ne(2,13)$ and let $m\le d_1\le d_2<2m$ be integers. Suppose that the occurrences in Lemma~\ref{first} can be grouped and parametrized as follows.
\begin{enumerate}[label=\textup{(\roman*)},leftmargin=2em,itemsep=2pt,topsep=4pt]
\item For each negative group and each $z\in\mathcal Z$ there is a matched positive group with the same index set such that $j_u^-$ and $j_u^+$ agree on $z^\perp$ for every $u$. All these positive groups are distinct as the negative group and $z$ vary.
\item For each positive group a change of coordinates on $H$ takes the embeddings $j_u^+$ to the full family~\eqref{eq:js} for one plane $T$ in an ordinary layer of Proposition~\ref{module}, with $n=0$ if $q=2$. For the coloring in Section~\ref{layers} with $d=d_1$, each index set admits a choice of elements $x_u\in\mathbb{F}_{q^{6d_1}}^*$ of one color with the $\mathbb{F}_{q^6}x_u$ pairwise distinct.
\end{enumerate}
If the number $R$ of positive groups satisfies
\begin{equation}\label{eq:batchbound}
                R\le(1-q^{-3})q^{6d_2},
\end{equation}
then there exists an $\st{h+6(d_1+d_2)}$.
\end{Lemma}
\begin{proof}
Put $Y=\mathbb{F}_{q^{6d_1}}\oplus \mathbb{F}_{q^{6d_2}}$. Fix an $\mathbb{F}_{q^6}$-linear injection $\iota:\mathbb{F}_{q^{6d_1}}\to \mathbb{F}_{q^{6d_2}}$ and partition $Y$ by~\eqref{graphpart} with $d=d_1$ and $a=d_2$. We identify $D_s$ with $\mathbb{F}_{q^{6d_1}}$ by its first coordinate. We may use Proposition~\ref{module} on each $H\oplus D_s$ and on $H\oplus D_\infty$, since both $d_1$ and $d_2$ are in its range.

Put $\Xi=\{x^{q-1}:x\in\mathbb{F}_{q^3}^*\}$, a group of order $q^2+q+1$. We assign a distinct $D_s$ to each positive group. For each negative group the slopes of its matched positive groups will form a set $c+\sigma\Xi$. We require these sets to be disjoint and the affine lines $c+\mathbb{F}_{q^6}\sigma$ to be distinct.

Write $\mathbb{F}_{q^{6d_2}}=\mathbb{F}_{q^6}\oplus W'$ over $\mathbb{F}_{q^6}$. Take representatives $a'$ for the additive cosets of $\mathbb{F}_{q^3}$ in $\mathbb{F}_{q^6}$ and $\tau$ for $\mathbb{F}_{q^3}^*/\Xi$. Choose distinct $b_{a',\tau}\in W'$ for the $q^3(q-1)$ pairs, possible since $d_2\ge2$. For each pair and each $w_0\in W'$ take
\[
 c+\sigma\Xi,\qquad c=(a',w_0),\quad
 \sigma=(\tau,\tau b_{a',\tau}).
\]
The first coordinate of a slope in $c+\sigma\Xi$ determines $a'$, then $\tau$ and the element of $\Xi$. The second coordinate determines $w_0$. The sets $c+\sigma\Xi$ are therefore disjoint. The direction $\mathbb{F}_{q^6}\sigma$ determines $(a',\tau)$, and different $w_0$ for the same pair give distinct parallel lines. By \textup{(i)} there are at most $R/(q^2+q+1)$ negative groups. There are enough sets since
\[
 (q^2+q+1)q^3(q-1)|W'|=(1-q^{-3})q^{6d_2}\ge R.
\]

Assign one such set to each negative group without repetition. For a negative group and all its matched positive groups use the same choice of the elements $x_u$ in \textup{(ii)}. Fix a linear isomorphism $p:Z\to\mathbb{F}_{q^3}$. For the group matched at $z$ take $s=c+\sigma p(z)^{q-1}$. As $z$ runs through $\mathcal Z$ these slopes run through $c+\sigma\Xi$ exactly once. Since $R\le q^{6d_2}$, we can assign the unmatched positive groups injectively to unused slopes.

For each index $u$ of the negative group with parameters $c,\sigma$ define $f_u^-:Z\to Y$ and its support $S_u$ by
\begin{align*}
 f_u^-(y)&=\big(x_u p(y),\iota(x_u)(c p(y)+\sigma p(y)^q)\big),\\
 S_u&=\mathbb{F}_{q^6}(x_u,\iota(x_u)c)+
                \mathbb{F}_{q^6}(0,\iota(x_u)\sigma).
\end{align*}
In the displayed basis of $S_u$ the coordinates of $f_u^-(y)$ are $p(y),p(y)^q$. The image $f_u^-(Z)$ is prescribable and spans $S_u$ over $\mathbb{F}_{q^6}$. Since $S_u$ meets $D_\infty$ nontrivially and contains a vector outside $D_\infty$, no member of the partition contains $S_u$. For $(x,y)\in S_u$ with $x\ne0$ the slopes $y/\iota(x)$ fill the affine line $c+\mathbb{F}_{q^6}\sigma$. This line determines the negative group, and the first projection $\mathbb{F}_{q^6}x_u$ determines $u$ within the group. In particular, all the supports $S_u$ are distinct.

For the positive group matched at $z$ apply Proposition~\ref{module} on $H\oplus D_s$ with $z_0=z$ and $p_u=x_u p(z)$ under the first projection. Multiplication by $p(z)$ preserves the distinctness of the $\mathbb{F}_{q^6}x_u$ and shifts all colors by the same element. Undo the change of coordinates in \textup{(ii)}. Since $s\iota(x_u p(z))=\iota(x_u)(c p(z)+\sigma p(z)^q)$, condition \textup{(i)} and~\eqref{eq:retain} give the retained plane
\begin{equation}\label{eq:actual}
       O(f_u^-(z),j_u^-(z^\perp),0+j_u^-(z^\perp)).
\end{equation}
For each unmatched positive group use $p_u=x_u$ at any fixed position. On every unused member, including $D_\infty$, take an incomplete system with hole $H$.

Apply Construction~\ref{glue}. On $H\oplus S_u$ use Proposition~\ref{externalexist} with the prescription $(j_u^-,f_u^-)$. For the remaining external covers no prescription is needed. The contribution on $H$ from the modified incomplete systems is $\bd\P^+$. By~\eqref{eq:combine} and~\eqref{signed2} the resulting multiset $\B$ satisfies
\[
 \bd\B=\alllines{H\oplus Y}-\alllines H+\bd\P^+
        =\alllines{H\oplus Y}+\bd\P^- .
\]
For each negative occurrence the $q^2+q+1$ planes in~\eqref{eq:actual} and the $q^3$ planes in~\eqref{prescription} with $t=1$ and $\lambda=0$ are the inputs of the exchange in Section~\ref{sec:exchange}. No retained plane is used twice by \textup{(i)} and the distinctness of the $\mathbb{F}_{q^6}x_u$. The other inputs project onto planes and have distinct supports for different negative occurrences. By Lemma~\ref{trade} each exchange decreases the line incidence vector by $\alllines{j_u^-(Z)}$. The exchanges together subtract $\bd\P^-$. Every line now occurs once, giving the required system.
\end{proof}

\subsection{Existence of input systems}\label{sec:realize}\label{sec:batch}\label{sec:initial}

We verify the hypotheses of Lemma~\ref{lem:matchedgroups} for the entries in Table~\ref{tab:initial}. For $q=2$ each group consists of a single plane occurrence. For $q>2$ we group the lifts of each occurrence at a given partial dimension.

\begin{Proposition}\label{second}
There exists an $\bt v$ for each $v\in\{75,81,87,93,99\}$.
\end{Proposition}
\begin{proof}
Let $v=75+6j$ with $0\le j<5$. By~\eqref{table:h} and~\eqref{eq:h} we have $h=15$ and $m=5$. Take $d_1=5$ and $d_2=5+j$. Then $m\le d_1\le d_2<2m$ and $h+6(d_1+d_2)=v$.

Put each plane occurrence of Lemma~\ref{first} in a group by itself. The matching and the choice of parametrizations give \textup{(i)} of Lemma~\ref{lem:matchedgroups}. For \textup{(ii)} identify each positive plane separately with a parametrized plane in layer $n=0$. The only parameter is $u=0$, so take $x_0=1$. By~\eqref{signed2},
\[
 R=|\P^+|<2^{25}<(1-2^{-3})2^{30}\le(1-2^{-3})2^{6d_2}.
\]
The bound~\eqref{eq:batchbound} holds, so Lemma~\ref{lem:matchedgroups} gives the required $\bt v$.
\end{proof}

\begin{Proposition}\label{seeds}
Let $q>2$ be a prime power. For each pair $(v_0,m)$ listed for $q$ in Table~\ref{tab:initial} and each integer $0\le j<m$, there exists an $\st{v_0+6j}$.
\end{Proposition}
\begin{proof}
Let $v=v_0+6j$, $h=v_0-12m$ and $H=\mathbb{F}_q^h$. We construct the system on
\[
 V=H\oplus\mathbb{F}_{q^{6m}}\oplus\mathbb{F}_{q^{6(m+j)}}.
\]
We first check that $(h,m)=(h_i,m_i)$ in Section~\ref{sec:params}, where $i\in\{1,3\}$ and $v_0\equiv i\pmod6$. For $q=3,4,5$ this follows from~\eqref{table:h} and~\eqref{eq:h}. For $q\ge7$ we have
\[
 10(q^2+q+1)\equiv
 \begin{cases}
  6\pmod{12},&\text{if }q\equiv1\pmod3,\\
 10\pmod{12},&\text{if }q\equiv0,2\pmod3.
 \end{cases}
\]
It follows from Table~\ref{tab:initial} that $v_0\equiv1\pmod4$ and $w_i-v_0\in\{0,6\}$. The formula for $m$ gives
\[
 3(q^2+q+1)+6\le h=v_0-12m<3(q^2+q+1)+18.
\]
Since $h\equiv v_0\pmod{12}$, we have $h=h_i$ by the definition of $h_i$. Also $m_i=\lfloor(w_i-h)/12\rfloor=m$ by~\eqref{eq:h}.

Take $d_1=m$ and $d_2=m+j$ in Lemma~\ref{lem:matchedgroups}. We choose the lifts in the proof of Lemma~\ref{first} so that each positive group has the form~\eqref{eq:js} after a change of coordinates.

Fix a partial dimension $b$. Before lifting, parametrize the occurrences in $\P_b^+$ and $\P_b^-$ compatibly with the matching as described before Lemma~\ref{lem:matchedgroups}.

Write $h-b=a_b+e_b$, where
\[
 e_b=
 \begin{cases}
 4,&\text{if }b=3\text{ and }h\equiv3\pmod4,\\
 6,&\text{if }h-b\equiv2\pmod4,\\
 0,&\text{otherwise}.
 \end{cases}
\]
Since $h-b$ is a sum of increments of sizes $4$, $6$ and $8$, $a_b$ is a nonnegative multiple of four. Also $a_b\le h-7$ since either $b\ge7$ or $b=3$ and $e_3\ge4$. It follows that $a_b+4\le h_0=4\lfloor(h-1)/4\rfloor$. We may therefore use the ordinary layer $n=a_b$ and the next $4$-space $W$ of Section~\ref{layers}.

Omitting zero summands and their parameters, identify the complement of $H_b$ in $H$ with
\[
 Y_n\oplus\mathbb{F}_{q^{e_b}}
   =V_n\oplus\mathbb{F}_{q^{\delta_n}}\oplus\mathbb{F}_{q^{e_b}},
\]
where $V_n=\mathbb{F}_{q^3}^5$ if $q\ge5$ and $n\ge20$, and $V_n=0$ otherwise. Fix a plane $T\le W$ and use the isomorphism $j_T:Z\to T$ and, when $\delta_n>0$, the injection $\rho:W\to\mathbb{F}_{q^{\delta_n}}$ from Section~\ref{layers}. If $e_b>0$ fix a linear injection $\eta:Z\to\mathbb{F}_{q^{e_b}}$.

Suppose that $V_n=\mathbb{F}_{q^3}^5$. Choose an $\mathbb{F}_{q^3}$-basis of $U_\Sigma\oplus\mathbb{F}_{q^3}$ and regard the five columns of $\Psi$ in Section~\ref{layers} as elements of $\Hom_{\mathbb{F}_q}(Z,V_n)$. For any basis $y_1,y_2$ of a line of $Z$, the evaluations of these columns at $(y_1,y_2)$ are linearly independent over $\mathbb{F}_{q^3}$ in $V_n^2$ since $\Psi(y_1)$ is bijective.

Append five columns, denoted collectively by $\Psi'$, one at a time, preserving independence on every line. Indeed, the evaluation map
\[
 \Hom_{\mathbb{F}_q}(Z,V_n)\longrightarrow V_n^2,\qquad
 g\longmapsto\big(g(y_1),g(y_2)\big)
\]
is surjective. As long as fewer than ten columns have been chosen, the columns whose evaluations belong to the span of the preceding evaluations form a proper $\mathbb{F}_{q^3}$-subspace. Since $q^2+q+1<q^3$, the $q^2+q+1$ such subspaces cannot cover $\Hom_{\mathbb{F}_q}(Z,V_n)$. The ten columns so obtained give a basis of $V_n^2$ upon evaluation at a basis of any line of $Z$.

For each positive or negative plane occurrence parametrized by $\varphi:Z\to H_b$ take all lifts $\{(\varphi(z),g(z)):z\in Z\}$ with
\begin{equation}\label{eq:batchmaps}
\begin{split}
 g(z)=\big(&\Psi(z)(\alpha,\beta)+\Psi'(z)w,\\
            &u'\rho(j_Tz)+w'\rho(j_Tz)^q,\quad
              u_e\eta(z)+w_e\eta(z)^q\big).
\end{split}
\end{equation}
Here $(\alpha,\beta)\in U_\Sigma\oplus\mathbb{F}_{q^3}$, $w\in\mathbb{F}_{q^3}^5$, $u',w'\in\mathbb{F}_{q^{\delta_n}}$ and $u_e,w_e\in\mathbb{F}_{q^{e_b}}$ whenever the corresponding summands are present. For $b=h$ only the zero map occurs. The choice of the columns gives all restrictions to each line exactly once in the first component. The other two components have the same property by the determinant calculation in Lemma~\ref{first}. The maps in~\eqref{eq:batchmaps} therefore satisfy the restriction property required in the proof of that lemma.

Use the same maps for all occurrences at stage $b$. If two occurrences are matched at $z$, their parametrizations agree on $z^\perp$. Their lifts with identical parameters in~\eqref{eq:batchmaps} therefore agree on $z^\perp$ as well. Match these lifts. Fix $w,w',u_e,w_e$ and vary $u=(\alpha,\beta,u')$ to obtain a group of $q^{a_b}$ occurrences. Each negative group is matched to $q^2+q+1$ distinct positive groups with the same fixed parameters. No positive group is used twice. This proves \textup{(i)} of Lemma~\ref{lem:matchedgroups}.

In each positive group the fixed terms of~\eqref{eq:batchmaps} are linear in $\varphi(z)$. Extend them to $H_b$ and subtract them by a linear change of coordinates. Send $\varphi(z)$ to $j_Tz$ and identify the first $a_b$ coordinates of the complement of $H_b$ with $Y_n$. Since $T\cap Y_n=0$, this identification extends to an automorphism of $H$ and gives~\eqref{eq:js}.

Choose one nonzero representative of each one-dimensional $\mathbb{F}_{q^6}$-subspace of $\mathbb{F}_{q^{6m}}$. Since $|\Gamma|=(q+1)(q^2+q+1)<q^4$, some color occurs at least
\[
 \frac{q^{6m}-1}{|\Gamma|(q^6-1)}
 >q^{6m-10}\ge q^{h+1}>q^{a_b}
\]
times by~\eqref{hbound}. This gives the $q^{a_b}$ elements $x_u$ required in \textup{(ii)} of Lemma~\ref{lem:matchedgroups}.

It remains to verify~\eqref{eq:batchbound}. Put $M_b=|\P_b^+|$. For each positive occurrence in $\P_b^+$ there are $q^{a_b}$ choices of $(w,w')$ and $q^{2e_b}$ choices of $(u_e,w_e)$. The number of positive groups is therefore
\begin{equation}\label{eq:groups}
 R=\sum_b M_bq^{a_b+2e_b}=\sum_b M_bq^{h-b+e_b}.
\end{equation}
We have $M_3=1$. For $b>3$ let $b-t$ be the preceding partial dimension. Counting the points of $H_{b-t}$, the lines in each spread of $A_b$ and the cosets of each line in $A_b$ gives
\[
 M_b=\frac{q^{b-t}-1}{q-1}\,q^{t-2}\frac{q^t-1}{q^2-1}
 \le\frac{q^{b+t-5}}{(1-q^{-1})(1-q^{-2})}<3q^{b+t-5}.
\]
After division by $q^{h+9}$ the term of~\eqref{eq:groups} for $b=3$ is $q^{e_3-12}\le q^{-6}$. For $b>3$ the term is less than $3q^{t+e_b-14}\le3q^{t-8}$. The sequence of partial dimensions has one increment of size eight, at most two of size four and at most $h/6$ of size six. By~\eqref{hbound} and $q^2+q+1\le13q^2/9$ we obtain
\[
 \frac R{q^{h+9}}<
 q^{-6}+3\left(1+2q^{-4}+\frac{h}{6q^2}\right)<14.
\]
For $q\ge4$ use $6m\ge h+11$ and $14<(1-q^{-3})q^2$. For $q=3$ use $6m=54\ge h+13$ and $14<(1-3^{-3})3^4$. In both cases
\[
 R<(1-q^{-3})q^{6m}\le(1-q^{-3})q^{6(m+j)}.
\]
Since $m\le m+j<2m$ and $h+6m+6(m+j)=v_0+6j$, Lemma~\ref{lem:matchedgroups} gives the required system.
\end{proof}

\subsection{Completion of the proof}\label{range}

Fix $i\in\{1,3\}$ and put $(h,m)=(h_i,m_i)$. Proposition~\ref{externalexist} gives the external cover in Corollary~\ref{progression}\textup{(i)} and Proposition~\ref{module} with $d=m$ gives the incomplete system in \textup{(ii)}. For $(q,i)=(2,1)$ we have $v_1=73$, so Theorem~\ref{main1} supplies the systems in \textup{(iii)}. In all other cases Propositions~\ref{second} and~\ref{seeds} supply the systems in Table~\ref{tab:initial}. Since $v_i=h+12m$, Corollary~\ref{progression} gives
\begin{equation}\label{eq:finalprogressions}
        \st{v_i+6n}\qquad (i\in\{1,3\},\ n\ge0).
\end{equation}
Let $v\ge10(q^2+q+1)$ be admissible and choose $i\in\{1,3\}$ with $v\equiv i\pmod6$. By~\eqref{eq:h} we have $v_i=h_i+12m_i\le w_i\le v$. Since $v_i\equiv h_i\equiv v\pmod6$, the result follows from~\eqref{eq:finalprogressions}.\qed

\section{Concluding remarks}\label{sec:con}

In this paper, we have established the existence of an $\st{v}$ for every prime power $q$ and every admissible $v\ge10(q^2+q+1)$, with an improved bound of $43$ for $q=2$ and $v\equiv1\pmod6$.

We remark that, for $q=2$, further modifications of our constructions, together with additional computer-assisted verifications, establish the existence of an $\bt v$ for every $v\ge31$ with $v\equiv1\pmod6$ and every $v\ge45$ with $v\equiv3\pmod6$. These refinements require a substantial amount of additional technical work, and we leave their details to a separate account.

Subspace designs are closely related to network coding. In particular, the set of blocks of any $q$-Steiner triple system is an optimal constant-dimension code with minimum subspace distance at least $4$. For further details, we refer the reader to the book~\cite{gpsv}.

\par\medskip
\par\medskip
\par\medskip
\noindent\textbf{Declaration of AI use.} The authors directed the development of the proof with assistance from ChatGPT and independently verified its validity. ChatGPT also supported proofreading. The authors retain full responsibility for the content and correctness of the manuscript. 

\begingroup

\renewcommand{\refname}{References}

\endgroup
\end{document}